\documentclass[10pt,a4paper]{article}
\usepackage{amsfonts,amssymb,amsmath,amsthm,mathtools}
\usepackage{aliascnt}
\usepackage{enumitem}
\usepackage{needspace}
\usepackage[margin=25mm]{geometry}
\usepackage[english]{babel}
\usepackage[T1]{fontenc}
\usepackage{lmodern}
\usepackage{microtype}
\usepackage[bookmarksnumbered=true,bookmarksopen=false]{hyperref}
\usepackage[nameinlink,capitalize]{cleveref}
\usepackage{url}
\hypersetup{
  colorlinks=true,
  linkcolor=blue,
  citecolor=blue,
  urlcolor=blue,
  pdftitle={Uniform-in-time propagation of chaos for the three-dimensional repulsive Vlasov-Poisson-Fokker-Planck system},
  pdfauthor={Ning Jiang, Zhengyang Qiao, Juntao Wu, Jiangwei Zhang},
  pdfsubject={Uniform-in-time quantitative mean-field limit for the three-dimensional repulsive Coulomb system},
  pdfkeywords={Vlasov-Poisson-Fokker-Planck, Coulomb interaction, uniform-in-time propagation of chaos, total variation, BBGKY hierarchy, self-similar variables},
  pdfdisplaydoctitle=true
}
\numberwithin{equation}{section}

\newcommand{\R}{\mathbb R}

\newcommand{\Pp}{\mathbb P}
\newcommand{\E}{\mathbb E}
\newcommand{\ind}{\mathbf 1}
\newcommand{\TV}{\mathrm{TV}}

\newtheoremstyle{plainnormalnote}%
  {3pt}%
  {3pt}%
  {\itshape}%
  {0pt}%
  {\bfseries}%
  {.}%
  {.5em}%
  {\thmname{#1}\thmnumber{ #2}\thmnote{ \normalfont(#3)}}%
\theoremstyle{plainnormalnote}
\newtheorem{theorem}{Theorem}[section]
\newaliascnt{corollary}{theorem}

\aliascntresetthe{corollary}
\newaliascnt{proposition}{theorem}
\newtheorem{proposition}[proposition]{Proposition}
\aliascntresetthe{proposition}
\newaliascnt{lemma}{theorem}
\newtheorem{lemma}[lemma]{Lemma}
\aliascntresetthe{lemma}
\theoremstyle{definition}

\newaliascnt{assumption}{theorem}

\aliascntresetthe{assumption}
\newtheoremstyle{boldremark}%
  {3pt}%
  {3pt}%
  {\normalfont}%
  {0pt}%
  {\bfseries}%
  {.}%
  {.5em}%
  {\thmname{#1}\thmnumber{ #2}\thmnote{ \normalfont(#3)}}%
\theoremstyle{boldremark}
\newtheorem{remark}{Remark}[section]
\theoremstyle{plainnormalnote}

\crefname{theorem}{Theorem}{Theorems}
\Crefname{theorem}{Theorem}{Theorems}
\crefname{proposition}{Proposition}{Propositions}
\Crefname{proposition}{Proposition}{Propositions}
\crefname{lemma}{Lemma}{Lemmas}
\Crefname{lemma}{Lemma}{Lemmas}
\crefname{corollary}{Corollary}{Corollaries}
\Crefname{corollary}{Corollary}{Corollaries}
\crefname{definition}{Definition}{Definitions}
\Crefname{definition}{Definition}{Definitions}
\crefname{assumption}{Assumption}{Assumptions}
\Crefname{assumption}{Assumption}{Assumptions}
\crefname{remark}{Remark}{Remarks}
\Crefname{remark}{Remark}{Remarks}
\crefname{equation}{equation}{equations}
\Crefname{equation}{Equation}{Equations}

\DeclareMathOperator{\supp}{supp}

\begin{document}

\title{\texorpdfstring{\Large\bfseries
Uniform-in-time propagation of chaos for the three-dimensional repulsive Vlasov--Poisson--Fokker--Planck system}
{Uniform-in-time propagation of chaos for the three-dimensional repulsive Vlasov-Poisson-Fokker-Planck system}}
\author{Ning Jiang$^\mathrm{a}$,\quad Zhengyang Qiao$^\mathrm{b}$,\quad Juntao Wu$^\mathrm{a}$\thanks{Corresponding author: \texttt{00036371@whu.edu.cn}.},\quad Jiangwei Zhang$^\mathrm{c}$\\
	{\small\itshape $^\mathrm{a}$ School of Mathematics and Statistics, Wuhan University, Wuhan, Hubei 430072, P. R. China}\\
	{\small\itshape $^\mathrm{b}$ College of Intelligence Science and Technology, National University of Defense Technology,}\\
	{\small\itshape Changsha 410073, P. R. China}\\
	{\small\itshape $^\mathrm{c}$ Institute of Applied Physics and Computational Mathematics, Beijing 100088, P. R. China}}
\date{}

\maketitle

\begin{abstract}
We prove uniform-in-time propagation of chaos for the three-dimensional repulsive Vlasov--Poisson--Fokker--Planck system with the unregularized Coulomb interaction. For independent initial states with a common smooth, compactly supported density, we obtain an almost first-order convergence rate in total variation. The proof combines a two-particle approximation and weighted estimates for the BBGKY hierarchy in self-similar variables. We also establish a sharp relative entropy inequality for exchangeable laws, which yields the linear dependence of the total variation bound on the number of observed particles.
\end{abstract}

\medskip
\noindent\textbf{Keywords:} Vlasov--Poisson--Fokker--Planck equation,
Coulomb interaction, uniform-in-time propagation of chaos, total variation,
BBGKY hierarchy, relative entropy

\medskip
\noindent\textbf{MSC 2020:} Primary 35Q83, 35Q84. Secondary 60H10, 82C22.

\section{Introduction}\label{sec:intro}

We consider $N$ particles in $\R^3$ interacting through the repulsive
Coulomb force and driven by independent Brownian motions in velocity.
We compare the joint law of $k$ particles with the $k$-fold product of
the limiting law. For smooth, compactly supported product data and
each fixed $0<\alpha<1$, the total variation distance tends to zero
as $N\to\infty$, uniformly in $t\ge0$ and $1\le k\le N^{1-\alpha}$.

For $1\le i\le N$, the particles satisfy the stochastic Newton equations
\begin{equation}\label{eq:particles}
 \left\{
 \begin{aligned}
  \mathrm{d}X_i(t)&=V_i(t)\,\mathrm{d}t,\\
  \mathrm{d}V_i(t)&=\frac1N\sum_{j\ne i}K(X_i(t)-X_j(t))\,\mathrm{d}t
  +\sqrt{2\sigma}\,\mathrm{d}B_i(t).
 \end{aligned}
 \right.
\end{equation}
Here $\sigma>0$. The initial states $(X_i(0),V_i(0))=(X_i^0,V_i^0)$
are independent with common density $f_0$ on $\R^6$. The $B_i$ are
independent standard Brownian motions in $\R^3$, independent of
the initial states.
Set $c_3=1/(4\pi)$ and $\phi(x)=c_3/|x|$ for $x\ne0$,
with $\phi(0)=+\infty$. The force is
\begin{equation}\label{eq:kernel}
 K(x)=-\nabla\phi(x)=c_3\frac{x}{|x|^3},
 \qquad x\in\R^3\setminus\{0\}.
\end{equation}

The limiting density solves the Vlasov--Poisson--Fokker--Planck equation
\begin{equation}\label{eq:VPFP}
 \partial_t f+v\cdot\nabla_x f+E_f\cdot\nabla_v f=\sigma\Delta_v f,
 \qquad f|_{t=0}=f_0.
\end{equation}
We write the spatial density as
\[
 \rho_f(t,x)=\int_{\R^3} f(t,x,v)\,\mathrm{d}v
\]
and set $E_f=K*\rho_f$, where the convolution is taken in $x$.
Since $-\Delta\phi=\delta_0$, the potential $\Phi_f=\phi*\rho_f$
satisfies $-\Delta_x\Phi_f=\rho_f$ and $E_f=-\nabla_x\Phi_f$.

Propagation of chaos goes back to Kac \cite{Kac1956} in kinetic theory
and to McKean \cite{McKean1967} in the study of nonlinear diffusions.
For the connection with convergence of empirical measures, see
Sznitman \cite{Sznitman1991}. For regular interactions,
Braun and Hepp \cite{BraunHepp1977} and Dobrushin \cite{Dobrushin1979}
derived the Vlasov equation by comparing particle trajectories with
characteristics of the limiting equation. Singular interactions require
additional control of close encounters.
Hauray and Jabin \cite{HaurayJabin2007,HaurayJabin2015} treated weakly
singular forces. In three dimensions, their result in
\cite{HaurayJabin2015} applies under suitable regularity assumptions
to forces of order $|x|^{-\alpha}$ with $\alpha<1$.
For the Coulomb force in \eqref{eq:kernel},
Lazarovici and Pickl \cite{LazaroviciPickl2017} obtained the
mean-field limit with a cutoff at scale $N^{-1/3+\varepsilon}$.
Feistl-Held and Pickl \cite{FeistlHeldPickl2026} reduced this scale
to $N^{-5/12+\varepsilon}$ for arbitrarily small $\varepsilon>0$.

For second-order systems with bounded forces, Jabin and Wang
\cite{JabinWang2016} proved propagation of chaos by the relative
entropy method. Hauray and Salem \cite{HauraySalem2019} derived the
Vlasov--Poisson--Fokker--Planck equation in one space dimension.
For the three-dimensional Coulomb force with an $N$-dependent
regularization, see Carrillo, Choi and Salem \cite{CarrilloChoiSalem2019}
and Huang, Liu and Pickl \cite{HuangLiuPickl2020}. In this regularized
setting, Chen, Jung, Pickl and Wang \cite{ChenJungPicklWang2026}
combined trajectory and relative entropy estimates to prove convergence
of the marginals in $L^1$.

For the unregularized Coulomb interaction, Bresch, Jabin and Soler
\cite[Theorem~2 and Corollary~4]{BJS2025} proved short-time convergence
on the two-dimensional torus. They used velocity diffusion to propagate
bounds on the marginals with exponential weights depending on the
particle energy. The quantitative estimate in
\cite[Theorem~3]{BJS2025} requires a square-integrable force.
The three-dimensional Coulomb force is not locally in $L^2$.
Moreover, positive exponential moments of the interaction energy
are infinite even for smooth, compactly supported product data. Indeed,
the density of the initial relative position is continuous and strictly
positive at the origin, while $e^{\lambda c_3/|x|}$ is not locally
integrable for any $\lambda>0$.

Bresch, Duerinckx and Jabin \cite{BreschDuerinckxJabin2024} introduced
a duality method for square-integrable forces. By exploiting kinetic
regularization in the dual hierarchy, Duerinckx and Jabin
\cite{DuerinckxJabin2026} treated the two-dimensional Coulomb
interaction, including the case without diffusion, and characterized
the fluctuations of the empirical measure. Nam and Nguyen \cite{NamNguyen2026}
combined weighted duality with a Morawetz-type estimate to cover
strictly sub-Coulomb interactions in three dimensions.

For the three-dimensional repulsive Coulomb interaction with velocity
diffusion, Feng and Wang \cite{FengWang2026} combined the weighted
hierarchy estimates of \cite{BJS2025} with a modulated Gibbs measure.
They proved short-time weak convergence of the marginals for entropy
solutions of the particle equation.

For product initial data satisfying weighted Sobolev and moment
conditions, Jiang and Wu \cite{JiangWu2026} obtained a short-time
total variation bound of order $C_b^kN^{-b}$ for every $0<b<1/3$.
For weighted $C^m$ data with $m\ge3$, they subsequently proved
quantitative convergence on every finite time interval
\cite[Theorem~1.3]{JiangWuFiniteTime}. The initial density there has
Gaussian decay in velocity and polynomial decay of order greater than
three in space. On $[0,T]$ their bound is $C_T^kN^{-\gamma_T}$, where
both $C_T$ and $\gamma_T>0$ depend on $T$.

For smooth, compactly supported initial data, Theorem~\ref{main:linear}
gives the bound $C_\varepsilon kN^{-1+\varepsilon}$ for every
$0<\varepsilon<1$, uniformly on $[0,\infty)$.

For kinetic equations with friction, confinement and a weak Lipschitz
interaction, Bolley, Guillin and Malrieu
\cite[Theorem~1.2]{BolleyGuillinMalrieu2010} proved a uniform-in-time
coupling estimate. In the absence of friction and confinement, we use
the dispersion generated by kinetic transport and velocity diffusion.
For the large-time behavior of \eqref{eq:VPFP}, we refer to Carrillo,
Soler and V\'azquez \cite{CarrilloSolerVazquez1996}, Carpio
\cite{Carpio1998}, Kagei \cite{Kagei2001} and Ono and Strauss
\cite{OnoStrauss2000}. Under a Besov smallness condition, Hao,
R\"ockner and Zhang \cite[Theorem~5.2 and Remark~5.3]{HRZ2026}
obtained decay estimates for the density and the field. For moment
estimates via compensated integrability, see Jingpeng Wu \cite{Wu2026}.

Our proof builds on the way Jiang and Wu modify the initial law and
decompose the force. We use the decay of $|K|*\rho_f$ to obtain
time-integrable coefficients in the rescaled hierarchy. To treat the
singular interactions among the observed particles, we evolve each
pair under its mutual force. In the resulting error terms, the force
and the two-particle correction involve distinct pairs. We can therefore
integrate the force in a particle coordinate on which the correction
does not depend. The resulting bound on the one-particle flux controls
the relative entropy of the modified law with respect to a product
measure. A sharp inequality for exchangeable laws then yields the factor
$k/N$ in the estimate of marginal correlations.

The dependence on $k$ has also been studied for first-order
diffusions. Lacker \cite{Lacker2023} proved an entropy bound of order
$(k/N)^2$ on finite time intervals for a class of such systems.
Lacker and Le~Flem \cite{LackerLeFlem2023} obtained the same bound
uniformly in time under additional assumptions. Pinsker's inequality
then gives a total variation bound of order $k/N$.
Arnese and Lacker \cite[Theorem~2.2]{ArneseLacker2026} bounded the
average total correlation of the $k$-coordinate marginals of a joint
law. The total correlation of a law is its relative entropy with respect
to the product of its one-coordinate marginals. Let $\rho$ be a strictly
positive $C^2$ density on $\R^N$ with $-\nabla^2\log\rho\ge aI$ and
$-\partial_{ii}\log\rho\le b$ for every $i$, where $0<a\le b$.
For $2\le k\le N$, their upper bound is the total correlation of $\rho$
multiplied by $bk(k-1)/(aN(N-1))$.
Theorem~\ref{ent:univ} gives a sharp total variation bound for
exchangeable laws on an arbitrary measurable space without a curvature
assumption. Theorem~\ref{app:result} bounds the total correlation of
the Coulomb particle system uniformly in time.

\section{Main results}\label{subsec:main-result}

Throughout the paper we assume
\begin{equation}\label{eq:initial-data}
 0\le f_0\in C_c^\infty(\R^6)
 \quad\text{and}\quad
 \int_{\R^6}f_0\,\mathrm{d}x\,\mathrm{d}v=1.
\end{equation}
Under \eqref{eq:initial-data}, equation \eqref{eq:VPFP} has a unique
global classical solution of unit mass, continuous in $L^1(\R^6)$
up to $t=0$. We refer to \cite{Bouchut1993} and
\cite[Theorem~1.1 and Remark~1.1]{HuangLiuPickl2020}.

We denote by $F_N(t)$ the law of \eqref{eq:particles} with initial law
$f_0^{\otimes N}$. On the open set of distinct particle positions,
$F_N$ satisfies the forward Kolmogorov equation
\[
 \partial_t F_N+\sum_{i=1}^N v_i\cdot\nabla_{x_i}F_N
 +\frac1N\sum_{i=1}^N\sum_{j\ne i}K(x_i-x_j)\cdot\nabla_{v_i}F_N
 =\sigma\sum_{i=1}^N\Delta_{v_i}F_N
\]
in the sense of distributions. For $1\le k\le N$, let
$\pi_{N,k}(z_1,\ldots,z_N)=(z_1,\ldots,z_k)$, where $z_i=(x_i,v_i)$.
We write $F_{N,k}=(\pi_{N,k})_\#F_N$ for the $k$-particle marginal.
For a probability density $h$ we set
$h^{\otimes k}(z_1,\ldots,z_k)=\prod_{i=1}^k h(z_i)$.
We identify a density with the corresponding measure and use the norm
\[
 \|\mu-\nu\|_{\TV}
 =\sup_{|\psi|\le1}\left|\int\psi\,\mathrm{d}(\mu-\nu)\right|,
\]
where the supremum is taken over measurable functions.
This norm equals the $L^1$ distance for densities and is bounded by
two for probability measures. We use the relative entropy
$H(P\mid Q)=\int\log(\mathrm{d}P/\mathrm{d}Q)\,\mathrm{d}P$ if $P\ll Q$,
and set $H(P\mid Q)=+\infty$ otherwise.

\begin{theorem}[Uniform-in-time propagation of chaos]\label{main:linear}
Assume \eqref{eq:initial-data}. Then the particle system
\eqref{eq:particles} with initial law $f_0^{\otimes N}$ admits a
pathwise unique global strong solution without collisions.
For every $0<\varepsilon<1$ there exists a constant
$C_\varepsilon=C(\varepsilon,f_0,\sigma)$ such that for all $N\ge1$
and $1\le k\le N$ we have
\begin{equation}\label{main:all}
 \sup_{t\ge0}\|F_{N,k}(t)-f(t)^{\otimes k}\|_{\TV}
 \le C_\varepsilon\frac{k}{N^{1-\varepsilon}}.
\end{equation}
For the product of the one-particle marginals we also have
\begin{equation}\label{main:product}
 \sup_{t\ge0}\|F_{N,k}(t)-F_{N,1}(t)^{\otimes k}\|_{\TV}
 \le C_\varepsilon\frac{k-1}{N^{1-\varepsilon}}.
\end{equation}
\end{theorem}

\begin{theorem}[Relative entropy with respect to two product measures]\label{app:result}
Assume \eqref{eq:initial-data}. For every $0<\varepsilon<1$ there exists
a constant $C_\varepsilon=C(\varepsilon,f_0,\sigma)$ such that for all
$N\ge1$ and $1\le k\le N$ we have
\begin{equation}\label{main:entropy-correlations}
 \sup_{t\ge0}H\big(F_{N,k}(t)\mid F_{N,1}(t)^{\otimes k}\big)
 \le C_\varepsilon(k-1)N^{-1+\varepsilon}.
\end{equation}
With the limiting solution as reference, for every $t>0$ we have
\begin{equation}\label{main:entropy-limit}
 H\big(F_{N,k}(t)\mid f(t)^{\otimes k}\big)
 \le C_\varepsilon(1+t^{-3})kN^{-1+\varepsilon}.
\end{equation}
\end{theorem}
\begin{remark}
The bound in \eqref{main:entropy-correlations} is uniform for $t\ge0$,
while \eqref{main:entropy-limit} is uniform on $[t_0,\infty)$ for each
$t_0>0$. Independence gives $H(F_{N,k}(0)\mid f_0^{\otimes k})=0$,
but the factor $1+t^{-3}$ in \eqref{main:entropy-limit} diverges as
$t\downarrow0$.
\end{remark}

The next theorem applies to any exchangeable law. It bounds marginal
correlations in total variation in terms of relative entropy with
respect to a product measure. The factor $k/N$ comes from subtracting
the constant and one-coordinate terms of an averaged test function.

\Needspace{12\baselineskip}
\begin{theorem}[Entropy and marginal correlations]\label{ent:univ}
Let $P_N$ be an exchangeable probability measure on the $N$th Cartesian
power of a measurable space, and let $P_k$ be its $k$-coordinate marginal.
There is a universal constant $C>0$ such that for every probability
measure $m$ on that space and every $1\le k\le N$ we have
\begin{equation}\label{main:projection}
 \|P_k-P_1^{\otimes k}\|_{\TV}
 \le C\frac{k}{N}\Big(\sqrt{H(P_N\mid m^{\otimes N})}
 +H(P_N\mid m^{\otimes N})\Big).
\end{equation}
In particular, taking $m=P_1$, we have the more precise estimate
\begin{equation}\label{main:projection-p1}
 \begin{aligned}
 \|P_k-P_1^{\otimes k}\|_{\TV}
 &\le\left(\frac{2k(k-1)}{N(N-1)}H(P_N\mid P_1^{\otimes N})\right)^{1/2}\\
 &\quad+C\frac{k}{N}H(P_N\mid P_1^{\otimes N}),\quad 2\le k\le N.
 \end{aligned}
\end{equation}
For $k=1$ the left-hand side is zero.
Conversely, for every $2\le k\le N$ and every prescribed entropy bound
$r>0$, there exists an exchangeable law $P_N$ on $\{-1,1\}^N$ with
$H(P_N\mid P_1^{\otimes N})\le r$ such that
\begin{equation}\label{main:projection-sharp}
 \|P_k-P_1^{\otimes k}\|_{\TV}
 \ge\frac1{256}\min\left\{1,\frac{k}{N}(\sqrt r+r)\right\}.
\end{equation}
\end{theorem}

The bounds \eqref{main:projection-p1} and \eqref{main:projection-sharp},
together with the upper bound $2$ on total variation, determine the
dependence on $k$, $N$ and $r$ up to universal constants.
For $k=2$ and fixed $N$, the coefficient of the square-root term in
\eqref{main:projection-p1} is optimal in the small-entropy limit.

\begin{remark}\label{ent:reference-rem}
Under the hypotheses of Theorem~\ref{ent:univ}, if
$H(P_N\mid m^{\otimes N})<\infty$, then
\begin{equation}\label{ent:product-chain}
 H(P_N\mid m^{\otimes N})
 =H(P_N\mid P_1^{\otimes N})+NH(P_1\mid m).
\end{equation}
By nonnegativity of relative entropy, \eqref{main:projection-p1}
and \eqref{ent:product-chain} imply \eqref{main:projection}. The latter
also holds when $H(P_N\mid m^{\otimes N})=\infty$.
For any probability measure $m$, the triangle inequality and the bound
$\|P_1^{\otimes k}-m^{\otimes k}\|_{\TV}\le k\|P_1-m\|_{\TV}$ give
\begin{equation}\label{main:projection-note}
 \begin{aligned}
 \|P_k-m^{\otimes k}\|_{\TV}
 \le C\frac{k}{N}\Big(\sqrt{H(P_N\mid P_1^{\otimes N})}
 +H(P_N\mid P_1^{\otimes N})\Big)+k\|P_1-m\|_{\TV}.
 \end{aligned}
\end{equation}
\end{remark}

\subsection*{Outline of the proof}

Sections~\ref{sec:similarity}--\ref{marks:section} give the estimates
for the mean field and the modified particle system. We prove
Theorem~\ref{ent:univ} in Section~\ref{ent:proj} and use it to obtain
the total variation bounds of Theorem~\ref{main:linear} in
Section~\ref{sec:tv-proof}. Section~\ref{app:entropy} proves the
relative entropy bounds of Theorem~\ref{app:result}.

\medskip\noindent\emph{Step 1. Uniform estimates in self-similar variables.}
With $\tau=\log(1+t)$, the change of variables \eqref{cc:change}
transforms the free dynamics into a kinetic Ornstein--Uhlenbeck process
with invariant density $M$. The interaction acquires the factor
$a(\tau)=e^{-5\tau/2}$. In Section~\ref{ldr:section} we use positivity
of the interaction stress and compensated integrability \cite{Serre2019}
to bound the rescaled spatial density in $L^{11/9}$. A kinetic heat
kernel estimate then gives
\[
 \big\||K|*\rho_f(t)\big\|_\infty\le C(1+t)^{-3}.
\]
In particular,
\begin{equation}\label{eq:field-budget}
 Q_E:=\int_0^\infty\|E_f(t)\|_{L^\infty(\R^3)}^2\,\mathrm{d}t<\infty.
\end{equation}
The finiteness of $Q_E$ makes the weighted estimates uniform in time.

\medskip\noindent\emph{Step 2. A hierarchy for the modified system.}
We reweight the initial product density and normalize it.
The smooth weight equals one on a set of probability at least $1-C/N$
under the product law (Lemma~\ref{cc:initial-conditioning}).
In Section~\ref{subsec:modified-geometric-bounds} we regularize the
force at scale $h$ and split it at radius $\delta$. We truncate the
empirical far field at a time-dependent threshold.
For the modified marginals $Q_{k,h}$ and the near-field Gibbs weights
$R_{k,\delta,h}$, Lemma~\ref{cc:geometric-bound} gives
\[
 \sup_{s\ge0}\|Q_{k,h}(s)\|_{p,R_{k,\delta,h}(s)}\le C_p^k,
 \qquad p>3.
\]
In the inequalities for the $p$th powers of these norms, the
near-field projection from level $k+1$ to level $k$ contributes
$\delta^{p-3}$ times a time-integrable coefficient. We can therefore
choose $\delta$ independently of $N$ and $h$.

\medskip\noindent\emph{Step 3. The two-particle approximation.}
Let $g_s$ denote the rescaled limiting density. In the weighted
energy estimate, a direct comparison with $g_s^{\otimes k}$ produces
the square of the regularized force $K_h$ between observed particles.
To obtain estimates uniform in $h$, we retain the mutual force in the
evolution of each pair. This gives the approximation $A_k$ in
\eqref{pair:app}. For the generator $\mathcal A_{k,s}^*$ in
\eqref{op:pair-generator}, Lemma~\ref{pair:cross-lemma} yields
\[
 (\partial_s-\mathcal A_{k,s}^*)A_k
 =S_k+\sum_{i=1}^k\nabla_{u_i}\cdot J_{i,k}.
\]
Each residual term involves two distinct pairs $e$ and $f$.
Integrating the force on $f$ over a coordinate in $f\setminus e$
leaves the error on $e$ unchanged. For $T=\log(eN)$ and every $\xi>0$,
the mixed estimate of Lemma~\ref{pair:energy-lemma} gives
\[
 \sup_{s\le T}\|F(s)\|_{2,R_{k,h}(s)}^2\le C_\xi^k N^{-3+\xi},
 \qquad F=S_k\ \text{or}\ J_{i,k},
\]
where $R_{k,h}$ is the full Gibbs weight. Lemma~\ref{pair:projection-lemma}
uses the same mixed estimate to control the time-integrated near-field
projection of $A_{k+1}-A_kg_s(z_{k+1})$.

\medskip\noindent\emph{Step 4. Comparison of the three hierarchies.}
We integrate the linear part of the far-field fluctuation over the
unobserved particles before taking absolute values. We bound the
remainder by a constant times the square of the fluctuation.
Along with $Q_{k,h}-A_k$, we estimate
the integrals of $D_k(\varphi)Q_{N,h}$ and $D_k(\varphi)^2Q_{N,h}$
over the last $N-k$ particle variables. Here $D_k(\varphi)$ is the
centered empirical average in \eqref{marks:centered-empirical}, and
the integrals are defined in \eqref{op:marked-projection}.
Put $\gamma=1-\varepsilon$ and choose $3<q<\min\{6,3/\gamma\}$ and
$0<\nu<3/q-\gamma$, so that $\beta=3/q-\nu>\gamma$.
We first fix the splitting radius $\delta$ and then choose the
weights in the sum of the three inequalities. Time integrability of the
coefficients and the factor $\delta^{q-3}$ allow us to apply
Lemma~\ref{cc:comparison} to this sum. In particular,
Proposition~\ref{pair:marked-comparison} gives
\[
 \sup_{s\le T}\|Q_{1,h}(s)-g_s\|_{q,M}+\left(\int_0^T a(s)\|\mathcal V_s-E_{g_s}Q_{1,h}(s)\|_{q,M}^2\,
 \mathrm{d}s\right)^{1/2}\le CN^{-\beta},
\]
where $\mathcal V_s$ is the integral of $F_1 Q_{N,h}(s)$ over the
last $N-1$ particle variables, with $F_1$ as in \eqref{op:modified-force}.
The uniform bounds of Steps~1 and~2 control the flux for $s>T$.
Since $\int_T^\infty a(s)\,\mathrm{d}s=(2/5)(eN)^{-5/2}$, the
integrated flux estimate extends to $[0,\infty)$. The equation for
the first marginal then gives the uniform bound on
$\|Q_{1,h}(s)-g_s\|_{2,M}$ in \eqref{ent:margin}.

\medskip\noindent\emph{Step 5. Relative entropy of the modified law.}
Since $g_0$ may vanish, we use the positive reference density
$m_s=(Ng_s+M)/(N+1)$. In Proposition~\ref{ent:projected-entropy}
the interaction term reduces to the integral of
$-Na(s)(\mathcal V_s-E_{g_s}Q_{1,h}(s))\cdot\nabla_u\log m_s$.
We bound this integral by the flux estimate and
Lemma~\ref{ent:scorelem}. Estimate \eqref{ent:margin} controls the
term arising from the residual in the equation for $m_s$.
Substitution into \eqref{ent:identity} gives
\[
 \sup_{s\ge0}H(Q_{N,h}(s)\mid m_s^{\otimes N})
 \le C(1+N^{1-\beta}\sqrt{\log(eN)})\le C_\gamma N^{1-\gamma}.
\]

\medskip\noindent\emph{Step 6. Marginal correlations and coupling.}
By \eqref{main:projection} with reference $m=m_s$,
\[
 \|Q_{k,h}(s)-Q_{1,h}(s)^{\otimes k}\|_{\TV}
 \le C_\varepsilon kN^{-1+\varepsilon}.
\]
The one-coordinate terms cancel because $Q_{N,h}$ and
$Q_{1,h}^{\otimes N}$ have the same one-particle marginal. The moment
estimate \eqref{ent:moment} for the remainder yields the factor $k/N$
in \eqref{main:projection}. Entropy subadditivity and Pinsker's
inequality alone give a bound of order $(kN^{-1+\varepsilon})^{1/2}$.
By \eqref{ent:margin}, replacing $Q_{1,h}$ by $g_s$ in the product
costs at most $C_\varepsilon kN^{-\beta}$. The coupling estimate
\eqref{ent:bad-coupling} uses a single exceptional event for all
marginals on $[0,L]$. To obtain the total variation bounds, we let
$h\downarrow0$ at fixed $N,L$ and then let $L\to\infty$.

In Section~\ref{app:entropy} we use Gaussian domination of a weighted
particle law and bounds on the initial interaction energy to estimate
the contribution of the exceptional event to the relative entropy.
We then pass to the marginals and compare the two reference measures
in Theorem~\ref{app:result}.

\section{Self-similar variables and weighted estimates}\label{sec:similarity}

\subsection{Global particle dynamics}

\begin{proposition}\label{cc:singular-dynamics}
Under \eqref{eq:initial-data}, the system \eqref{eq:particles} with
initial law $f_0^{\otimes N}$ has a pathwise unique global strong
solution. For $N\ge2$, almost surely the minimum distance between distinct
particles is positive on each compact time interval.
\end{proposition}

\begin{proof}
The initial positions are almost surely distinct. Since the coefficients
are locally Lipschitz off the collision set, it suffices to exclude
explosion and collisions. Consider the energy
\[
 \mathcal H(t)=1+\tfrac12\sum_{i=1}^N |V_i(t)|^2+\frac1N\sum_{i<j}\phi(X_i(t)-X_j(t))
\]
and $\tau_R=\inf\{t\ge0:\mathcal H(t)\ge R\}$ for $R>1$.
By \eqref{eq:initial-data} and $\phi\in L^1_{\rm loc}(\R^3)$ we have
$\E\mathcal H(0)<\infty$. For $t<\tau_R$ we have
$|V_i(t)|\le\sqrt{2R}$ and $|X_i(t)|\le |X_i^0|+t\sqrt{2R}$.
For $i\ne j$ the potential energy also gives
 $|X_i(t)-X_j(t)|\ge c_3/(NR)$.
Hence $\tau_R$ increases to the maximal lifetime. By the oddness of
$K=-\nabla\phi$ we have
\[
 \frac{\mathrm d}{\mathrm{d}t}\frac1N\sum_{i<j}\phi(X_i-X_j)
 =-\frac1N\sum_{i<j}(V_i-V_j)\cdot K(X_i-X_j)
 =-\frac1N\sum_i\sum_{j\ne i}V_i\cdot K(X_i-X_j).
\]
Applying It\^o's formula to the kinetic energy and adding the two identities gives
\[
 \mathcal H(t\wedge\tau_R)=\mathcal H(0)+3\sigma N(t\wedge\tau_R)
  +\sqrt{2\sigma}\sum_i\int_0^{t\wedge\tau_R}V_i\cdot\mathrm{d}B_i.
\]
The stopped stochastic integral has quadratic variation at most
$4\sigma Rt$, so it is a square-integrable martingale on every finite
interval. On $\{\tau_R\le t\}$ the stopped energy is at least $R$,
even when $\mathcal H(0)\ge R$. Thus
\[
 R\Pp(\tau_R\le t)\le\E\mathcal H(t\wedge\tau_R)
 \le\E\mathcal H(0)+3\sigma Nt.
\]
For each finite $t$, the right-hand side is independent of $R$.
Hence $\Pp(\lim_{R\to\infty}\tau_R\le t)=0$. The solution is global,
and the bound on the pair distances on each stopped interval excludes
collisions on compact time intervals.
\end{proof}

\subsection{Self-similar variables and the Gaussian semigroup}
\label{subsec:similarity-semigroup}

We set $\tau=\log(1+t)$ and define
\begin{equation}\label{cc:change}
 y=(1+t)^{-3/2}x \quad\text{and}\quad
 u=(1+t)^{-1/2}v-\frac32y.
\end{equation}
With $I_d$ denoting the identity matrix of order $d$, we have
\[
 \det\frac{\partial(x,v)}{\partial(y,u)}
 =\det\begin{pmatrix}
 e^{3\tau/2}I_3&0\\
   \tfrac32e^{\tau/2}I_3&e^{\tau/2}I_3
  \end{pmatrix}
 =e^{6\tau}.
\]
Thus the density
\begin{equation}\label{cc:g}
 g(\tau,y,u)
 =(1+t)^6f\left(t,(1+t)^{3/2}y,
 (1+t)^{1/2}\left(u+\frac32y\right)\right)
\end{equation}
has unit mass and initial value $g_0(y,u)=f_0(y,u+3y/2)$.

For each Brownian motion in \eqref{eq:particles} we set
\begin{equation*}
 W_i(\tau)=\int_0^{e^\tau-1}(1+s)^{-1/2}\,\mathrm{d}B_i(s).
\end{equation*}
With $t=e^\tau-1$, we have
\[
 \langle W_i^\ell,W_j^m\rangle_\tau
 =\delta_{ij}\delta_{\ell m}\int_0^t\frac{\mathrm{d}s}{1+s}
 =\delta_{ij}\delta_{\ell m}\tau.
\]
By L\'evy's characterization, the $W_i$ are independent standard
Brownian motions. We write $(Y_i,U_i)$ for the image of $(X_i,V_i)$
under \eqref{cc:change} and set $a(\tau)=e^{-5\tau/2}$.
Since $\mathrm{d}t=e^\tau\,\mathrm{d}\tau$, we have
$\mathrm{d}Y_i=(e^{-\tau/2}V_i-\tfrac32Y_i)\,\mathrm{d}\tau=U_i\,\mathrm{d}\tau$.
Using $K(e^{3\tau/2}y)=e^{-3\tau}K(y)$ in \eqref{eq:particles}, we obtain
\[
 \mathrm{d}(e^{-\tau/2}V_i)
 =-\tfrac12\bigl(U_i+\tfrac32Y_i\bigr)\,\mathrm{d}\tau
 +\frac{e^{-5\tau/2}}N\sum_{j\ne i}K(Y_i-Y_j)\,\mathrm{d}\tau
 +\sqrt{2\sigma}\,\mathrm{d}W_i.
\]
Subtracting $\tfrac32\,\mathrm{d}Y_i$, we arrive at
\begin{equation}\label{cc:rescaled-particles}
 \left\{
 \begin{aligned}
 \mathrm{d}Y_i&=U_i\,\mathrm{d}\tau,\\
 \mathrm{d}U_i&=\left(-2U_i-\frac34Y_i
 +\frac{a(\tau)}N\sum_{j\ne i}K(Y_i-Y_j)\right)\,\mathrm{d}\tau+\sqrt{2\sigma}\,\mathrm{d}W_i.
 \end{aligned}
 \right.
\end{equation}
For the free dynamics in the self-similar variables we define the
backward generator and its formal adjoint with respect to Lebesgue measure by
\begin{align}
 \mathcal L_0\psi
 &=u\cdot\nabla_y\psi-\left(2u+\frac34y\right)\cdot\nabla_u\psi +\sigma\Delta_u\psi,\label{op:ou-backward}\\
 \mathcal L_0^*h
 &=-u\cdot\nabla_yh
  +\nabla_u\cdot\left(\left(2u+\frac34y\right)h\right)
  +\sigma\Delta_uh.\label{cc:ou}
\end{align}
Applying \eqref{cc:change} to \eqref{eq:VPFP}, we obtain
\begin{equation}\label{cc:rescaled-pde}
 \left\{
 \begin{aligned}
 &\partial_\tau g=\mathcal L_0^*g-a\nabla_u\cdot(E_gg),\\
 &g|_{\tau=0}=g_0.
 \end{aligned}
 \right.
\end{equation}
Here $\rho_g=\int_{\R^3}g\,\mathrm{d}u$ and $E_g=K*\rho_g$.

Set $\vartheta=\sigma/2$ and $\kappa=3/4$. We define
\[
M_y(y)=\left(\frac{3}{4\pi\sigma}\right)^{3/2}
\exp\left(-\frac{3|y|^2}{4\sigma}\right),\qquad M_u(u)=(2\pi\vartheta)^{-3/2}e^{-|u|^2/(2\vartheta)}
\]
and write
\[
 M(y,u)=M_y(y)M_u(u)
 =\frac{3^{3/2}}{(2\pi\sigma)^3}
 \exp\left[-\frac{|u|^2+\frac34|y|^2}{\sigma}\right].
\]
Since $2uM+\sigma\nabla_uM=0$, we deduce from \eqref{cc:ou} that
\[
 \mathcal L_0^*M=-u\cdot\nabla_yM+\kappa y\cdot\nabla_u M
 =\frac{2\kappa}{\sigma}(u\cdot y-y\cdot u)M=0.
\]

For the linear and quadratic terms in $a$ we use
\begin{equation}\label{cc:budgets}
 \int_0^\infty a(\tau)^p\,\mathrm{d}\tau
 =\int_0^\infty e^{-5p\tau/2}\,\mathrm{d}\tau=\frac{2}{5p}
 \qquad(p=1,2).
\end{equation}
Integrating \eqref{cc:g} in $u$, we obtain
\begin{equation}\label{cc:density-scaling}
 \rho_g(\tau,y)
  =(1+t)^{9/2}\rho_f\bigl(t,(1+t)^{3/2}y\bigr).
\end{equation}
By the homogeneity of $K$ and \eqref{cc:density-scaling} we have
\begin{equation}\label{cc:force-scaling}
 E_g(\tau,y)
  =(1+t)^3E_f\bigl(t,(1+t)^{3/2}y\bigr).
\end{equation}
Using $\mathrm{d}\tau=\mathrm{d}t/(1+t)$ in \eqref{cc:force-scaling}, we deduce
\begin{equation}\label{cc:field-budget}
 \int_0^\infty a(\tau)^2\|E_g(\tau)\|_\infty^2\,\mathrm{d}\tau
 =\int_0^\infty\|E_f(t)\|_\infty^2\,\mathrm{d}t=Q_E.
\end{equation}

\medskip\noindent\emph{Finite-time regularity.}
We fix $0<T<\infty$. Since $f_0$ satisfies \eqref{eq:initial-data},
for every integer $m\ge1$ and every $m_0>6$ we obtain from
\cite[Remark~1.1, (16)--(17)]{HuangLiuPickl2020}
\begin{equation}\label{eq:local-smooth-data}
 \sup_{0\le t\le T}\big\|(1+|v|^2)^{m_0/2}f(t)\big\|_
 {W^{m,1}(\R^6)\cap W^{m,\infty}(\R^6)}<\infty.
\end{equation}
We write $B_R$ for the open ball of radius $R$ centered at the origin
and $\ind_A$ for the indicator of a set $A$.
For every spatial multi-index $\beta$ we have
$\|\partial_x^\beta\rho_f\|_1\le\|\partial_x^\beta f\|_1$ and
\[
 \|\partial_x^\beta\rho_f\|_\infty
 \le\|(1+|v|^2)^{m_0/2}\partial_x^\beta f\|_\infty
 \int_{\R^3}(1+|v|^2)^{-m_0/2}\,\mathrm{d}v.
\]
Splitting the convolution with $K$ at radius one, we get
\begin{equation*}
 \|\partial_x^\beta E_f\|_\infty
 \le\|K\ind_{B_1}\|_1\|\partial_x^\beta\rho_f\|_\infty
  +\|K\ind_{B_1^c}\|_\infty\|\partial_x^\beta\rho_f\|_1.
\end{equation*}
Using \eqref{eq:local-smooth-data} and \eqref{cc:force-scaling}, we obtain
\begin{equation}\label{eq:local-field-derivatives}
 \sup_{0\le\tau\le S}\|\partial_y^\beta E_g(\tau)\|_\infty<\infty
 \qquad(S<\infty).
\end{equation}

For $j\ge1$, integrating \eqref{eq:VPFP} in velocity and applying
\eqref{eq:local-smooth-data} with $m=j+1$ gives
\[
 \partial_t\rho_f=-\nabla_x\cdot\int_{\R^3}vf\,\mathrm{d}v
 \in L^\infty(0,T;W^{j,1}\cap W^{j,\infty}).
\]
Applying the preceding convolution estimate to $\rho_f(t)-\rho_f(s)$ gives
\[
 \|E_f(t)-E_f(s)\|_{W^{j,\infty}}
 \le C\|\rho_f(t)-\rho_f(s)\|_{W^{j,1}\cap W^{j,\infty}}
 \le C_{T,j}|t-s|.
\]
Since $E_f$ is bounded in $W^{j+1,\infty}$, we may use continuous
representatives for its derivatives through order $j$. In particular,
\eqref{eq:local-smooth-data} yields
\begin{equation}\label{eq:local-field}
 E_f\in C([0,T];C_b^1(\R^3)).
\end{equation}
By \eqref{cc:force-scaling}, all spatial derivatives of $E_g$ are
jointly continuous in time and space.

Using \eqref{eq:VPFP}, \eqref{eq:local-smooth-data} and \eqref{eq:local-field},
we obtain
\[
 \|\partial_t f\|_1\le
 \||v|\nabla_x f\|_1+\|E_f\|_\infty\|\nabla_v f\|_1
 +\sigma\|\Delta_v f\|_1\le C_T.
\]
Thus $f\in C([0,T];L^1(\R^6))$. The pushforward operators induced by
\eqref{cc:change} are isometries of $L^1$. For a fixed test density
in $C_c^\infty$, continuity of its pushforward in $L^1$ follows by
dominated convergence on compact time intervals. Density and the
isometry property give $g\in C([0,S];L^1(\R^6))$ for every $S<\infty$.

Let $P_N(\tau)$ be the law of \eqref{cc:rescaled-particles} with
initial density $g_0^{\otimes N}$, and let $P_{N,k}(\tau)$ denote its
$k$-particle marginal.
The map in \eqref{cc:change} and its $k$-fold product are bimeasurable
bijections. Pushforward by either map preserves relative entropy,
since the Radon--Nikodym derivative is composed with the inverse map.
It also preserves total variation by duality. In particular,
\begin{equation}\label{cc:TV-invariance}
 \|P_{N,k}(\tau)-g(\tau)^{\otimes k}\|_{\TV}
 =\|F_{N,k}(t)-f(t)^{\otimes k}\|_{\TV}.
\end{equation}
We write $z=(y,u)$, $z_i=(y_i,u_i)$ and $Z_k=(z_1,\ldots,z_k)$.
Unless a domain is specified, we integrate over all phase variables of the integrand,
with $\mathrm{d}z=\mathrm{d}y\,\mathrm{d}u$ for one particle and $\mathrm{d}Z_k=\prod_{i=1}^k \mathrm{d}z_i$ for
$k$ particles. We use the pairing
$\langle\psi,H\rangle=\int\psi H$. For a measure $H$, this means
$\int\psi\,\mathrm{d}H$.

For any integrable phase density $h$, we write
$\rho_h(y)=\int_{\R^3}h(y,u)\,\mathrm{d}u$.
The drift matrix in \eqref{cc:ou} is
\[
 \mathsf B=\begin{pmatrix}
 0&I_3\\ -\frac34I_3&-2I_3
 \end{pmatrix}.
\]
We set $\mathsf D^{\mathsf T}=(0,I_3)$ and write $\Sigma=\operatorname{diag}((\vartheta/\kappa)I_3,\vartheta I_3)$
for the covariance of $M$. For initial state $z'$ and a standard Brownian
motion $W$ in $\R^3$, the free process is
\[
 e^{r\mathsf B}z'
    +\sqrt{2\sigma}\int_0^r e^{(r-s)\mathsf B}\mathsf D\,\mathrm{d}W_s.
\]
Using $\mathsf B\Sigma+\Sigma\mathsf B^{\mathsf T}
=-2\sigma\mathsf D\mathsf D^{\mathsf T}$, we compute its covariance
\begin{align*}
 \mathsf Q_r=2\sigma\int_0^r
 e^{s\mathsf B}\mathsf D\mathsf D^{\mathsf T}e^{s\mathsf B^{\mathsf T}}\,\mathrm{d}s
 =-\int_0^r\frac{\mathrm d}{\mathrm{d}s}
 (e^{s\mathsf B}\Sigma e^{s\mathsf B^{\mathsf T}})\,\mathrm{d}s
 =\Sigma-e^{r\mathsf B}\Sigma e^{r\mathsf B^{\mathsf T}}.
\end{align*}
For $r>0$ the matrix $\mathsf Q_r$ is positive definite. Indeed,
$\zeta^{\mathsf T}\mathsf Q_r\zeta=0$ implies
$\mathsf D^{\mathsf T}e^{s\mathsf B^{\mathsf T}}\zeta=0$ for $0\le s\le r$.
Evaluating this identity and its derivative at zero gives
$\zeta=0$. Thus the free transition density is
\begin{equation}\label{op:free-kernel}
 p_r(z,z')=\frac{\exp\!\left[-\frac12
 (z-e^{r\mathsf B}z')^{\mathsf T}\mathsf Q_r^{-1}
 (z-e^{r\mathsf B}z')\right]}{(2\pi)^3(\det\mathsf Q_r)^{1/2}}.
\end{equation}
The free forward evolution of a density $H$ is
$\int p_r(z,z')H(z')\,\mathrm{d}z'$. In particular, if $z'$ has law $M$
and is independent of $W$, then the free process has law $M$ at every time.

\subsection{Smooth forces and Gaussian bounds on finite intervals}
\label{subsec:auxiliary-densities}

We record the flow estimates, Gaussian bounds and uniqueness of
the forward evolution used below. All bounds in this subsection
concern fixed finite time intervals.

On $[0,S]$ consider the diffusion with drift
\[
 b_i(\tau,Z_k)=
 \left(u_i,-2u_i-\tfrac34y_i+F_i(\tau,y_1,\ldots,y_k)\right)
\]
and independent velocity noises $\sqrt{2\sigma}\,\mathrm{d}W_i$.
We assume that the prescribed force $F=(F_1,\ldots,F_k)$ is
continuous in time and smooth in space, and that the force and all its
spatial derivatives are bounded on $[0,S]$.
The bounds may depend on $k$ and the regularization.
The spatial derivatives of $F$ are jointly continuous in time and
space. Indeed, the derivative bounds imply joint continuity of $F$
and uniform convergence of spatial difference quotients to its
first derivatives. Iteration gives the assertion at every order.
Writing $b=(b_1,\ldots,b_k)$, we define the backward and forward
operators on test functions $\psi$ and densities $H$ by
\begin{align}
 \mathcal L_{b,\tau}\psi
 &=b(\tau,Z_k)\cdot\nabla_{Z_k}\psi
 +\sigma\sum_{i=1}^k\Delta_{u_i}\psi,\label{op:generic-backward}\\
 \mathcal L_{b,\tau}^*H
 &=-\nabla_{Z_k}\cdot(b(\tau,Z_k)H)
 +\sigma\sum_{i=1}^k\Delta_{u_i}H.\label{op:generic-forward}
\end{align}
Since $b$ is globally Lipschitz in $Z_k$ and has linear growth, the
diffusion admits a unique strong solution. Let $\Phi_{\tau,s}(Z)$
be its value at $\tau$ when started from $Z$ at time $s$.
For a finite signed measure $H$ we define $S(\tau,s)H$ by requiring
that every bounded measurable test $\psi$ satisfy
\begin{equation}\label{op:general-evolution}
 \int\psi\,\mathrm d[S(\tau,s)H]
 =\int S(\tau,s)^*\psi(Z)\,\mathrm{d}H(Z),\qquad
 S(\tau,s)^*\psi(Z)=\E[\psi(\Phi_{\tau,s}(Z))].
\end{equation}
Since $\|S(\tau,s)^*\psi\|_\infty\le\|\psi\|_\infty$, \eqref{op:general-evolution} gives contraction in total variation.

\medskip\noindent\emph{Flow regularity.}
For each continuous realization of the noise, subtracting the additive
noise reduces the flow equation to an ordinary differential equation
with a globally Lipschitz, time-dependent vector field. More precisely, with
$\mathcal W_\tau=\sqrt{2\sigma}(0,W_1(\tau),\ldots,0,W_k(\tau))$, we have
for $0\le s\le\tau\le S$
\[
 \Phi_{\tau,s}(Z)=Z+\mathcal W_\tau-\mathcal W_s
 +\int_s^\tau b(r,\Phi_{r,s}(Z))\,\mathrm{d}r.
\]
Differentiating in $Z$, we obtain
\[
 D\Phi_{\tau,s}=I_{6k}
 +\int_s^\tau (D_Z b)(r,\Phi_{r,s})D\Phi_{r,s}\,\mathrm{d}r.
\]
Thus $\|D\Phi_{\tau,s}\|_\infty\le
\exp(\int_s^\tau\|D_Z b(r)\|_\infty\,\mathrm{d}r)$.
For instance, the second derivative satisfies
\begin{align*}
 D^2\Phi_{\tau,s}
 =\int_s^\tau (D_Zb)(r,\Phi_{r,s})D^2\Phi_{r,s}\,\mathrm{d}r+\int_s^\tau (D_Z^2b)(r,\Phi_{r,s})
 [D\Phi_{r,s},D\Phi_{r,s}]\,\mathrm{d}r.
\end{align*}
The second integral is bounded uniformly in $Z$ by the estimate
on the first derivative. At each higher order the only term containing the highest flow
derivative is linear in that derivative, with coefficient $D_Zb$.
All other terms involve bounded derivatives of $b$ and lower derivatives
of the flow. The inverse flow satisfies the same integral equation
with terminal data and integration backward in time. Induction and
Gronwall's inequality therefore give
\[
 \sup_{0\le s\le\tau\le S}
 \bigl(\|D^j\Phi_{\tau,s}\|_\infty+\|D^j\Phi_{\tau,s}^{-1}\|_\infty\bigr)
 \le C_{j,S}\qquad(j\ge1).
\]
Since $\nabla_Z\cdot b=-6k$, Liouville's formula gives
$\det D\Phi_{\tau,s}=e^{-6k(\tau-s)}$.
Conditioning on the noise and changing variables, we find for
$H\in L^1(\R^{6k})$ that
\[
 S(\tau,s)H(Z)=e^{6k(\tau-s)}\E\big[H(\Phi_{\tau,s}^{-1}(Z))\big].
\]

\medskip\noindent\emph{Gaussian bounds.}
Let $H\in C_c^\infty(\R^{6k})$ and
$G(Z)=\tfrac12\sum_i z_i^{\mathsf T}\Sigma^{-1}z_i$.
Write $Z_{\tau,s,0}$ for the vector of free stochastic convolutions.
By variation of constants we have
\[
 \sup_{X\in\supp H}|\Phi_{\tau,s}(X)-Z_{\tau,s,0}|
 \le C_S\left(\sup_{X\in\supp H}|X|+
\int_s^\tau\|F(r)\|_\infty\,\mathrm{d}r\right)\le C_{H,S}.
\]
Each of the $k$ independent Gaussian blocks has covariance
$\mathsf Q_{\tau-s}\le\Sigma$. Diagonalizing the covariance in the
coordinates $\Sigma^{-1/2}z_i$ gives
\[
 \E e^{bG(Z_{\tau,s,0})}\le(1-b)^{-3k}\qquad(0<b<1).
\]
Fix $0<\eta<1$ and $1-\eta<b<1$. If $\Phi_{\tau,s}^{-1}(Z)\in\supp H$,
then $\sqrt{G(Z)}\le\sqrt{G(Z_{\tau,s,0})}+C$ and hence
$(1-\eta)G(Z)\le bG(Z_{\tau,s,0})+C_\eta$.
Differentiating the flow representation, we deduce
\begin{align*}
 e^{(1-\eta)G(Z)}|\partial^\beta S(\tau,s)H(Z)|
 &\le C_{\beta,S}e^{(1-\eta)G(Z)}
\Pp\{\Phi_{\tau,s}^{-1}(Z)\in\supp H\}\\
 &\le C_{\beta,\eta}\E e^{bG(Z_{\tau,s,0})}\le C_{\beta,\eta}.
\end{align*}
Thus we have
\begin{equation}\label{cc:compact-tail}
 |\partial^\beta S(\tau,s)H(Z)|\le C_{\beta,\eta}e^{-(1-\eta)G(Z)}
 \qquad (0\le s\le\tau\le S).
\end{equation}
Here the constants may depend on $S,k,H$ and the force bounds.
The flow and its spatial derivatives are jointly continuous in
$(\tau,s,Z)$. Their bounds justify differentiation inside the
expectation. Estimate \eqref{cc:compact-tail} then gives continuity
of the density and its spatial and velocity derivatives in $L^1$
by dominated convergence. It also permits differentiation under the
marginal integrals.

\medskip\noindent\emph{Backward equation and uniqueness.}
Let $H_s$ solve $\partial_s H_s=\mathcal L_{b,s}^*H_s$ in distributions
on $(0,\tau)$. Assume that $H_s$ is bounded in $L^1$ and continuous
against $C_c^\infty$ tests on $[0,\tau]$. We show that
\begin{equation}\label{cc:variation}
 H_\tau=S(\tau,0)H_0.
\end{equation}
For $\psi\in C_b^\infty(\R^{6k})$ we set
$v_s(Z)=S(\tau,s)^*\psi(Z)=\E[\psi(\Phi_{\tau,s}(Z))]$.
The bounds on the derivatives of the flow imply that $v_s$ and its
first two phase derivatives are bounded and continuous in $(s,Z)$. For $s<s+\epsilon\le\tau$,
the Markov property and It\^o's formula give
\begin{align*}
 v_s(Z)-v_{s+\epsilon}(Z)
 &=\E[v_{s+\epsilon}(\Phi_{s+\epsilon,s}(Z))-v_{s+\epsilon}(Z)]\\
 &=\int_s^{s+\epsilon}\E[(\mathcal L_{b,r} v_{s+\epsilon})(\Phi_{r,s}(Z))]\,\mathrm{d}r.
\end{align*}
For fixed $Z$, the integrand converges to
$(\mathcal L_{b,s}v_s)(Z)$ as $\epsilon\downarrow0$ and
$r\in[s,s+\epsilon]$. Indeed,
$|\mathcal L_{b,r}v_{s+\epsilon}(X)|\le C(1+|X|)$ and
$\sup_{s\le r\le\tau}\E|\Phi_{r,s}(Z)|^2\le C(1+|Z|^2)$
give uniform integrability, while the flow and the phase derivatives
of $v$ are continuous. Dividing by $\epsilon$ gives the right
derivative. The same argument on $[s-\epsilon,s]$ gives the left
derivative. Thus $\partial_s v_s=-\mathcal L_{b,s}v_s$ and $v_\tau=\psi$.

Let $\zeta_L(Z)=\zeta(Z/L)$, where $\zeta\in C_c^\infty(\R^{6k})$
satisfies $\ind_{B_1}\le\zeta\le\ind_{B_2}$. Testing the equation for
$H_s$ against $\zeta_L v_s$ by smooth approximation and using continuity
at the endpoints, we obtain
\[
 \langle\zeta_L\psi,H_\tau\rangle-\langle\zeta_Lv_0,H_0\rangle
 =\int_0^\tau\langle\mathcal L_{b,s}(\zeta_Lv_s)-\zeta_L\mathcal L_{b,s} v_s,H_s\rangle\,\mathrm{d}s.
\]
For $L\ge1$, linear growth of the drift gives
\[
 \left|\mathcal L_{b,s}(\zeta_Lv_s)-\zeta_L\mathcal L_{b,s} v_s\right|
 =\left|v_s\mathcal L_{b,s}\zeta_L+
 2\sigma\sum_i\nabla_{u_i}\zeta_L\cdot\nabla_{u_i}v_s\right|
 \le C_{b,k,S,\psi}\ind_{\{L\le |Z|\le2L\}}.
\]
Letting $L\to\infty$ by dominated convergence, we find
$\langle\psi,H_\tau\rangle=\langle S(\tau,0)^*\psi,H_0\rangle$.
This proves \eqref{cc:variation}.

Conversely, It\^o's formula gives the distributional equation for
$S(s,0)H_0$. If $H_0\in C_c^\infty$, then
\[
 \partial_s\partial_Z^\beta H_s=\partial_Z^\beta(\mathcal L_{b,s}^*H_s)
\]
in distributions. The right-hand side is continuous up to $s=0$ and
satisfies \eqref{cc:compact-tail}, where we use $\eta/2$ for $H_s$
to absorb the linear drift. Hence the time derivatives are classical.

\subsection{Weighted relative energy estimates}
\label{subsec:relative-estimates}

We write $r'=r/(r-1)$ for $r>1$. Unless otherwise stated, constants
may depend on $f_0$, $\sigma$ and the exponents. They are independent
of $N$, $k$ and the regularization parameters. In local estimates we
also allow dependence on the time interval and, under
\eqref{eq:field-budget}, on $Q_E$. When removing cutoffs at infinity,
we fix the particle numbers, regularization parameters and time interval.
Bounds used only in this passage to the limit may depend on these
quantities.

For a scalar or vector function $H$ and a positive weight $R$ we set
\[
 \|H\|_{m,R}=\left(\int |H/R|^m R\right)^{1/m}
 \qquad(1\le m<\infty).
\]
If $R\le W$, then $\|H\|_{m,W}\le\|H\|_{m,R}$.
If $\int R\le1$ and $m\le p$, H\"older's inequality gives
$\|H\|_{m,R}\le\|H\|_{p,R}$.

For a drift $b(\tau,Z_k)$ we abbreviate the operators in
\eqref{op:generic-backward}--\eqref{op:generic-forward} by $\mathcal L$
and $\mathcal L^*$ at time $\tau$. The drift $b$ is the sum of a linear
field and a bounded field locally Lipschitz in the phase variables,
with bounds uniform on compact time intervals. In
\eqref{cc:bounded-drift-estimate} below, $b_i$ denotes an additional
drift in $\R^3$ acting only on the velocity $u_i$.
Let $R$ be a positive, integrable supersolution satisfying
\begin{equation}\label{cc:reference-supersolution}
 (\partial_\tau-\mathcal L^*)R\ge0.
\end{equation}

\begin{lemma}[Weighted relative energy]\label{cc:relative-lemma}
Let $S<\infty$. Assume $H,R$ are continuous up to time zero with $R>0$.
For positive times assume that $H,R$ are $C^1$ in time and the phase
variables and $C^2$ in velocity.
Let $\mathcal A_i$ and $\mathcal S$ belong to
$L^1((0,S)\times\R^{6k})$ and suppose that $H$ satisfies in distributions
\begin{equation}\label{cc:general-relative-equation}
 \partial_\tau H=\mathcal L^*H
 -\sum_{i=1}^k\nabla_{u_i}\cdot\mathcal A_i+\mathcal S.
\end{equation}
Fix $r\ge2$ and assume $\sup_{0\le\tau\le S}\|H(\tau)\|_{r,R(\tau)}<\infty$.
For $0\le s<t\le S$ and finite right-hand side we have
\begin{equation}\label{cc:relative-energy}
 \begin{aligned}
 &\|H(t)\|_{r,R(t)}^r-\|H(s)\|_{r,R(s)}^r\\
 &\quad\le\frac{r(r-1)}{2\sigma}\int_s^t\sum_i
 \int |H|^{r-2}|\mathcal A_i|^2R^{1-r}\,\mathrm{d}\tau +r\int_s^t\!\int |H/R|^{r-1}|\mathcal S|\,\mathrm{d}\tau.
 \end{aligned}
\end{equation}
If $\mathcal S=0$, $\mathcal A_i=b_iH$ and
$\sum_i\|b_i\|_\infty^2\in L^1(0,S)$, then for $0\le\tau\le S$ we have
\begin{equation}\label{cc:bounded-drift-estimate}
 \int |H(\tau)|^rR(\tau)^{1-r}
 \le\left(\int |H(0)|^rR(0)^{1-r}\right)
 \exp\left[\frac{r(r-1)}{2\sigma}
 \sum_{i=1}^k\int_0^\tau\|b_i(s)\|_\infty^2\,\mathrm{d}s\right].
\end{equation}
\end{lemma}

\begin{proof}
\emph{Local convexity identity.}
We first derive the identity for positive $R$, without using
\eqref{cc:reference-supersolution}.
Let $b$ be the drift of $\mathcal L$ and $w=H/R$.
For $\beta\in C^2$ on an open interval containing the range of $w$,
we compute
\[
 \partial_\tau[R\beta(w)]
 =\beta'(w)\partial_\tau H+[\beta(w)-w\beta'(w)]\partial_\tau R.
\]
Since $H=wR$, the transport term satisfies
\[
 \nabla_{Z_k}\cdot[bR\beta(w)]
 =\beta'(w)\nabla_{Z_k}\cdot(bH)
 +[\beta(w)-w\beta'(w)]\nabla_{Z_k}\cdot(bR).
\]
For the diffusion we obtain
\begin{align*}
 \Delta_{u_i}[R\beta(w)]
 &=\beta(w)\Delta_{u_i}R
 +2\beta'(w)\nabla_{u_i}R\cdot\nabla_{u_i}w
 +R\beta'(w)\Delta_{u_i}w+R\beta''(w)|\nabla_{u_i}w|^2\\
 &=\beta'(w)\Delta_{u_i}H+[\beta(w)-w\beta'(w)]\Delta_{u_i}R+R\beta''(w)|\nabla_{u_i}w|^2.
\end{align*}
By \eqref{cc:general-relative-equation},
$\sum_i\nabla_{u_i}\cdot\mathcal A_i\in L^1_{\rm loc}((0,S)\times\R^{6k})$.
For $\zeta\in C_c^\infty(\R^{6k})$ we may therefore integrate by parts
to obtain
\[
 -\int\zeta\beta'(w)\sum_i\nabla_{u_i}\cdot\mathcal A_i
 =\sum_i\int\zeta\beta''(w)\nabla_{u_i}w\cdot\mathcal A_i
   +\sum_i\int\beta'(w)\mathcal A_i\cdot\nabla_{u_i}\zeta.
\]
Indeed, multiplying $\zeta\beta'(w)$ by any time test in $C_c^\infty(0,S)$
and approximating in $C^1$ gives the identity for almost every time.
Combining these formulas, we deduce
\begin{align}
 \frac{\mathrm{d}}{\mathrm{d}\tau}\int \zeta R\beta(w)
 ={}&\int\zeta[\beta(w)-w\beta'(w)](\partial_\tau-\mathcal L^*)R+\int\zeta\beta'(w)\mathcal S\notag\\
 &+\sum_i\int\zeta\beta''(w)
 \big(\nabla_{u_i}w\cdot\mathcal A_i-\sigma R|\nabla_{u_i}w|^2\big)\notag\\
 &+\int R\beta(w)\mathcal L\zeta
 +\sum_i\int\beta'(w)\mathcal A_i\cdot\nabla_{u_i}\zeta.
 \label{cc:convex-identity}
\end{align}

\medskip\noindent\emph{Estimate for a supersolution.}
Take $\beta(w)=|w|^r$, with $|w|^0=1$ for $r=2$.
Since $\beta-w\beta'=-(r-1)|w|^r\le0$, the supersolution property
\eqref{cc:reference-supersolution} makes the first term nonpositive.
For the flux terms Young's inequality gives
\begin{align*}
&\beta''(w)\left(\nabla_{u_i}w\cdot\mathcal A_i-\sigma R|\nabla_{u_i}w|^2\right)\\
&\qquad\le -\frac{\sigma r(r-1)}2 R|w|^{r-2}|\nabla_{u_i}w|^2+\frac{r(r-1)}{2\sigma}|w|^{r-2}\frac{|\mathcal A_i|^2}{R}.
\end{align*}
This yields the flux term in \eqref{cc:relative-energy} on dropping
the dissipation and using $|w|^{r-2}/R=|H|^{r-2}R^{1-r}$. The source
term is bounded by $r|w|^{r-1}|\mathcal S|$.

We take $\zeta=\zeta_L$ in \eqref{cc:convex-identity}, apply the
preceding bounds and integrate over $[s,t]$. To include $s=0$, we
first keep $L$ fixed. On the support of $\zeta_L$, continuity of
$H,R$ and strict positivity of $R$ bound $w$ up to time zero. Hence
the endpoint term converges as $s\downarrow0$. The flux and source
terms in the upper bound are integrable by hypothesis, and the
cutoff terms are locally integrable up to time zero by the same
bound on $w$. Since $|\nabla_{u_i}\zeta_L|\le C/L$ and the drift has
linear growth, we have for $L\ge1$
\[
 \int_s^t\!\int R|w|^r|\mathcal L\zeta_L|\,\mathrm{d}\tau
 \le C_S\int_s^t\!\int_{|Z_k|\ge L}R|w|^r\,\mathrm{d}\tau
 \longrightarrow0.
\]
By Cauchy--Schwarz the other boundary terms satisfy
\begin{align*}
 \int_s^t\!\int
|\beta'(w)\mathcal A_i\cdot\nabla_{u_i}\zeta_L|\,\mathrm{d}\tau\le\frac{Cr}L
 \left(\int_s^t\!\int R|w|^r\,\mathrm{d}\tau\right)^{1/2}
 \left(\int_s^t\!\int |w|^{r-2}\frac{|\mathcal A_i|^2}{R}\,\mathrm{d}\tau\right)^{1/2}
 \longrightarrow0.
\end{align*}
Both factors are finite by assumption. Letting $L\to\infty$ gives
\eqref{cc:relative-energy}.

If $\mathcal S=0$ and $\mathcal A_i=b_iH$, we use
\[
 \int |H|^{r-2}|\mathcal A_i|^2 R^{1-r}
 \le\|b_i(\tau)\|_\infty^2\|H(\tau)\|_{r,R(\tau)}^r
\]
in \eqref{cc:relative-energy}. We obtain \eqref{cc:bounded-drift-estimate}
by Gronwall's inequality.
\end{proof}

\medskip\noindent\emph{Local finiteness.}
To verify the local finiteness assumption in Lemma~\ref{cc:relative-lemma},
it suffices to have
$R\ge c_*M^{\otimes k}$ and $|H|\le C_\eta (M^{\otimes k})^{1-\eta}$ on $[0,S]$
for some $0<\eta<1/r$. Indeed,
$|H|^rR^{1-r}\le C_\eta^r c_*^{1-r}(M^{\otimes k})^{1-r\eta}\in L^1(\R^{6k})$.
For the densities of Section~\ref{subsec:auxiliary-densities}
with smooth compactly supported initial data, the bound on $H$
follows from \eqref{cc:compact-tail}. Integrating out the remaining
variables gives the same bound for each marginal.

\begin{lemma}\label{cc:mean-field-local-lemma}
Assume \eqref{eq:initial-data}.
For every $r\ge2$ and $S<\infty$, we have
\begin{equation}\label{cc:mean-field-lp-local}
 \sup_{0\le\tau\le S}\int g(\tau)^rM^{1-r}
 \le\left(\int g_0^rM^{1-r}\right)
     \exp\left[\frac{r(r-1)}{2\sigma}
  \int_0^S a(\tau)^2\|E_g(\tau)\|_\infty^2\,\mathrm{d}\tau\right].
\end{equation}
For every $\tau\ge0$, the spatial marginal satisfies
\begin{equation}\label{cc:spatial-lp}
 \int\rho_g(\tau,y)^rM_y(y)^{1-r}\,\mathrm{d}y
 \le\int g(\tau)^rM^{1-r}.
\end{equation}
\end{lemma}

\begin{proof}
By \eqref{eq:local-field-derivatives} we may take $k=1$ and
$F_1=aE_g$ in Section~\ref{subsec:auxiliary-densities}.
Applying \eqref{cc:variation} on $[s,\tau]$ gives $S(\tau,s)g(s)=g(\tau)$.
Since $g_0\in C_c^\infty$, estimate \eqref{cc:compact-tail} yields
$\sup_{0\le\tau\le S}\|g(\tau)\|_{r,M}<\infty$.
Also, $\mathcal L_0^*M=0$ and $aE_g$ is bounded on $[0,S]$.
Applying \eqref{cc:bounded-drift-estimate} to \eqref{cc:rescaled-pde}
with $R=M$ and $b_1=aE_g$, we get \eqref{cc:mean-field-lp-local}.
Thus the estimate depends on the field budget rather than the
finite-time constants in the Gaussian bounds.

Since $M=M_y M_u$, Jensen's inequality yields
\[
 \left(\frac{\rho_g(y)}{M_y(y)}\right)^r
 =\left(\int\frac{g(y,u)}{M(y,u)}M_u(u)\,\mathrm{d}u\right)^r
 \le\int\left(\frac{g(y,u)}{M(y,u)}\right)^r M_u(u)\,\mathrm{d}u.
\]
Integrating against $M_y(y)\,\mathrm{d}y$, we obtain \eqref{cc:spatial-lp}.
\end{proof}

For any probability density $n$ on $\R^3$, we split the convolution
at radius one to obtain
\begin{equation}\label{cc:field-Lp}
 \big\||K|*n\big\|_\infty
 \le\|K\ind_{B_1}\|_1\|n\|_\infty+c_3
 =4\pi c_3\|n\|_\infty+c_3.
\end{equation}

\subsection{Gibbs weights and weighted projections}
\label{subsec:gibbs-projections}

Let $\Psi$ be a smooth, bounded, even, nonnegative potential with bounded
first derivatives and put $K_\Psi=-\nabla\Psi$. For $1\le k\le N$ we define
\begin{equation}\label{cc:general-reference}
 R_{N,k}[\Psi]=M^{\otimes k}
 \exp\left[-\frac{2a(\tau)}{\sigma N}\sum_{i<j\le k}\Psi(y_i-y_j)\right].
\end{equation}
The forward operator for the internal interactions is
\begin{equation}\label{cc:general-generator}
 \mathcal L_{N,k,\Psi}^*H=\sum_{i=1}^k\mathcal L_{0,i}^*H
 -\frac aN\sum_{i=1}^k\nabla_{u_i}\cdot
 \left(\sum_{j\le k,\,j\ne i}K_\Psi(y_i-y_j)H\right),
\end{equation}
where $\mathcal L_{0,i}^*$ is \eqref{cc:ou} acting on $z_i$.
Since the ratio $R_{N,k}[\Psi]/M^{\otimes k}$ is independent
of the velocities, we have $\nabla_{u_i}\log R_{N,k}[\Psi]=-2u_i/\sigma$.
By the evenness of $\Psi$ we also have
\[
 \nabla_{y_i}\log R_{N,k}[\Psi]=-\frac3{2\sigma}y_i
 +\frac{2a}{\sigma N}\sum_{j\le k,\,j\ne i}K_\Psi(y_i-y_j).
\]
Substituting in \eqref{cc:general-generator} and using
$\mathcal L_{0,i}^*M^{\otimes k}=0$, we find
\begin{align*}
 \frac{\mathcal L_{N,k,\Psi}^*R_{N,k}[\Psi]}{R_{N,k}[\Psi]}
 &=-\frac{2a}{\sigma N}\sum_{\substack{i,j\le k\\i\ne j}}
 u_i\cdot K_\Psi(y_i-y_j)
 +\frac{2a}{\sigma N}\sum_{\substack{i,j\le k\\i\ne j}}
 K_\Psi(y_i-y_j)\cdot u_i=0.
\end{align*}
Since $a'=-5a/2$ and $\Psi\ge0$, it follows that
\begin{equation}\label{cc:full-reference-sign}
 (\partial_\tau-\mathcal L_{N,k,\Psi}^*)R_{N,k}[\Psi]
 =-\frac{2a'}{\sigma N}\sum_{i<j\le k}\Psi(y_i-y_j)R_{N,k}[\Psi]\ge0.
\end{equation}
For $k<N$, \eqref{cc:general-reference} gives
\[
 R_{N,k+1}[\Psi]=R_{N,k}[\Psi] M(z_{k+1})
 \exp\left(-\frac{2a}{\sigma N}\sum_{i=1}^k\Psi(y_i-y_{k+1})\right).
\]
Since $\Psi\ge0$ and $R_{N,1}[\Psi]=M$, we obtain by induction
\begin{equation}\label{cc:general-reference-order}
 R_{N,k+1}[\Psi]\le R_{N,k}[\Psi]M(z_{k+1})\le M^{\otimes(k+1)}
 \qquad(1\le k<N).
\end{equation}
We also have $R_{N,k}[\Psi_2]\le R_{N,k}[\Psi_1]$ if $0\le\Psi_1\le\Psi_2$.

Fix $r>1$, a positive integer $j$ and a weight $R(Z_k)>0$.
For a scalar or vector kernel $L$ we define
\[
 \mathcal J_LH(Z_k)=\int L(Z_{k+j})H(Z_{k+j})\,\mathrm{d}Z_{k+1:k+j},
\]
where $\mathrm{d}Z_{k+1:k+j}=\prod_{m=k+1}^{k+j}\mathrm{d}z_m$
and $LH$ may denote a scalar contraction.
Applying H\"older's inequality
to $|H|(M^{\otimes j})^{-1/r'}$ and $|L|(M^{\otimes j})^{1/r'}$, we obtain
\begin{equation}\label{cc:Gaussian-projection}
 |\mathcal J_LH|^rR^{1-r}
 \le\left(\int |L|^{r'}M^{\otimes j}\,\mathrm{d}Z_{k+1:k+j}\right)^{r-1}
 \int |H|^r(RM^{\otimes j})^{1-r}\,\mathrm{d}Z_{k+1:k+j}.
\end{equation}
Integrating in $Z_k$ gives
\[
 \|\mathcal J_LH\|_{r,R}^r\le
 \Lambda_{L,r}^{r-1}\|H\|_{r,RM^{\otimes j}}^r,
\]
where $\Lambda_{L,r}=\operatorname*{ess\,sup}_{Z_k}\int |L|^{r'}M^{\otimes j}\,\mathrm{d}Z_{k+1:k+j}$.
For bounded $L$, the prefactor is at most $\|L\|_\infty^r$.

In particular, take $r>3$ and $0<\delta\le1$. Suppose that $|L|$ is
bounded by $|K(y_i-y_l)|\ind_{\{|y_i-y_l|\le2\delta\}}$ for two distinct
indices, at least one of which is integrated out. Integrating first
in that variable and using $2r'<3$ gives
\[
 \Lambda_{L,r}\le 4\pi c_3^{r'}\|M_y\|_\infty
\int_0^{2\delta} s^{2-2r'}\,\mathrm{d}s
 \le C_r\delta^{3-2r'}.
\]
Since $(3-2r')(r-1)=r-3$, it follows that
\begin{equation}\label{pair:projection}
 \|\mathcal J_L H\|_{r,R}^r\le
 C_r\delta^{r-3}\|H\|_{r,RM^{\otimes j}}^r.
\end{equation}
For $r=3$ the radial integral diverges logarithmically.

\subsection{Comparison for a finite hierarchy}

We use the following comparison lemma for the weighted bounds on
the modified marginals and for the weighted sum of the three
hierarchies. Only the coefficient of $k\ell Y_{k+1}$ must be small.

\begin{lemma}\label{cc:comparison}
Let $d,\ell,a$ be nonnegative integrable functions on $[0,S]$.
Let $Y_1,\ldots,Y_N$ be nonnegative, locally bounded measurable
functions with $Y_{N+1}=Y_{N+2}=0$. Assume that for $D\ge1$ and
$C_*,z,A\ge0$ we have
\[
 Y_k(\tau)\le C_*D^k z+\int_0^\tau\left(kdY_k+k\ell Y_{k+1}
+A a\sum_{j=0}^2Y_{k+j}\right)\mathrm{d}s
 \quad (1\le k\le N).
\]
If $D\exp(\int_0^S d)\int_0^S\ell\le1/2$, then with
$r_*=2D\exp(\int_0^S d)$ we have
\[
 Y_k(\tau)\le C_* z r_*^k
    \exp\left(A(1+r_*+r_*^2)\int_0^\tau a(s)\,\mathrm{d}s\right).
\]
\end{lemma}

\begin{proof}
We put $D_0(\tau)=\int_0^\tau d(s)\,\mathrm{d}s$ and set
\[
 r(\tau)=\frac{D e^{D_0(\tau)}}{1-D\int_0^\tau \ell(s)e^{D_0(s)}\,\mathrm{d}s}.
\]
The smallness assumption gives
\[
 D\int_0^\tau\ell(s)e^{D_0(s)}\,\mathrm{d}s
 \le D e^{D_0(S)}\int_0^S\ell(s)\,\mathrm{d}s\le\tfrac12.
\]
In particular, $0<r\le r_*$. Differentiating the reciprocal of $r$,
we find $(r^{-1})'=-dr^{-1}-\ell$, hence $r'=dr+\ell r^2$
almost everywhere. For
$1\le k\le N+2$ we define
\[
 Z_k(\tau)=C_*z r(\tau)^k
 \exp\left(A(1+r_*+r_*^2)\int_0^\tau a(s)\,\mathrm{d}s\right).
\]
Differentiating for $1\le k\le N$, we obtain
\begin{align*}
 Z_k'&=kd Z_k+k\ell Z_{k+1}+Aa(1+r_*+r_*^2)Z_k\\
 &\ge kd Z_k+k\ell Z_{k+1}+Aa\sum_{j=0}^2 Z_{k+j}.
\end{align*}
We argue by descending induction from level $N$ to level $1$.
At levels $N+1$ and $N+2$ the comparison holds by definition.
If $Y_j\le Z_j$ for $j=k+1,k+2$, the contributions from these
levels have nonpositive difference. Using $Z_k(0)=C_*zD^k$, we obtain
\[
 (Y_k(\tau)-Z_k(\tau))_+
 \le\int_0^\tau(kd+Aa)(Y_k-Z_k)_+\,\mathrm{d}s.
\]
Gronwall's inequality gives $Y_k\le Z_k$, completing the induction.
\end{proof}

\section{Uniform bounds for the mean field}\label{ldr:section}

We assume \eqref{eq:initial-data} and write $\rho=\rho_g$.
We first establish the decay of $|K|*\rho_f$ in
\eqref{cc:absolute-field-bound}. This estimate bounds $Q_E$ in
\eqref{eq:field-budget} and determines the truncation threshold in
Section~\ref{subsec:modified-geometric-bounds}. We then derive uniform
weighted estimates for $g$ and its derivatives. Unless otherwise
indicated, $C$ depends only on $f_0$ and $\sigma$.

\subsection{Compensated integrability}\label{field:fixed-scale}

As in the proof of Lemma~\ref{cc:mean-field-local-lemma},
\eqref{cc:compact-tail} gives Gaussian bounds for $g$, its phase
derivatives and $\partial_\tau g$ on each finite time interval.
By \eqref{cc:g} the corresponding bounds hold for $f$, with constants depending
on the interval. The flow representation also gives
\[
 \|f(t)\|_\infty=e^{-6\tau}\|g(\tau)\|_\infty
 \le\|g_0\|_\infty=\|f_0\|_\infty.
\]

For compensated integrability, we use a scaling fixed at the
terminal time rather than the time-dependent change \eqref{cc:change}.
It preserves the form of the mass and momentum balance equations
on a time interval of length at most one.
We fix $t\ge1$ and set $R=1+t$ and $s_*=t/R\in[1/2,1)$.
For $0\le s\le s_*$ we define
\begin{equation}\label{field:dilation}
 H_s(y,w)=R^6 f(Rs,R^{3/2}y,R^{1/2}w).
\end{equation}
We write $n_s=\int H_s\,\mathrm{d}w$ and $\mathcal E_s=K*n_s$.
By homogeneity we have
\[
 \mathcal E_s(y)=R^3E_f(Rs,R^{3/2}y).
\]
With $\mu=R^{-5/2}$ we find that $H_s$ has mass one and solves
\begin{equation}\label{field:fixed-pde}
 \partial_s H_s+w\cdot\nabla_y H_s+\mu\mathcal E_s\cdot\nabla_w H_s
 =\sigma\Delta_w H_s.
\end{equation}
At $s=s_*$ we recover $g(\log R,y,u)=H_{s_*}(y,u+3y/2)$.

\begin{lemma}\label{field:seed-lemma}
The solution of \eqref{cc:rescaled-pde} satisfies
\[
 \sup_{\tau\ge0}\left(\int |z|^2g(\tau,z)\,\mathrm{d}z
+\|\rho(\tau)\|_{11/9}\right)<\infty.
\]
\end{lemma}

\begin{proof}
\emph{Step 1. Moment estimates.}
We suppress $s$ and write $j=\int wH\,\mathrm{d}w$ and
$\mathsf S=\int w\otimes wH\,\mathrm{d}w$.
Integrating \eqref{field:fixed-pde} against $1$ and $w$, we obtain
\[
 \begin{cases}
 \partial_s n+\nabla_y\cdot j=0,\\
 \partial_s j+\nabla_y\cdot\mathsf S=\mu n\mathcal E.
 \end{cases}
\]
Let $\mathcal V=\frac12\int(\phi*n)n\,\mathrm{d}y$.
Since $\phi$ is even and $K=-\nabla\phi$, the first equation gives
\[
 \mathcal V'=\int(\phi*n)\partial_s n\,\mathrm{d}y
 =\int\nabla(\phi*n)\cdot j\,\mathrm{d}y
 =-\int\mathcal E\cdot j\,\mathrm{d}y.
\]
Here we used the local integrability of $\phi,K$ and the Gaussian
bounds for fixed $R$. Testing \eqref{field:fixed-pde} with $|w|^2/2$,
we find
\[
 \frac{\mathrm d}{\mathrm{d}s}\int\tfrac12|w|^2H
 =\mu\int\mathcal E\cdot j+3\sigma=-\mu\mathcal V'+3\sigma.
\]
By \eqref{field:dilation} we have
$\mathcal V(0)=\frac12 R^{3/2}\int(\phi*\rho_{f_0})\rho_{f_0}$.
Hence
\[
 \frac12\int |w|^2H_s+\mu\mathcal V(s)
 =\frac1{2R}\left(\int |v|^2f_0
    +\int(\phi*\rho_{f_0})\rho_{f_0}\right)+3\sigma s.
\]
For $Y(s)=\int |y|^2H_s$ we have $Y(0)=R^{-3}\int |x|^2f_0$ and
\[
 Y'(s)=2\int y\cdot wH_s\le Y(s)+\int |w|^2H_s\le Y(s)+C.
\]
Since $\mathcal V\ge0$ and $s_*\le1$, Gronwall's inequality yields
\begin{equation}\label{field:moments}
 \sup_{0\le s\le s_*}\left(\int (|y|^2+|w|^2)H_s+\mu\mathcal V(s)\right)\le C.
\end{equation}

\medskip\noindent\emph{Step 2. Compensated integrability.}
We incorporate the repulsive force into the momentum flux to combine
the mass and momentum equations. Following Serre
\cite[Section~5]{Serre2019}, define
\[
 \mathsf C(y)=\frac{\mu c_3}{2}\int_0^1\!\int_{\R^3}
 \frac{r\otimes r}{|r|^3}\,
 n(y+(1-\theta)r)n(y-\theta r)\,\mathrm{d}r\,\mathrm{d}\theta.
\]
Since $e^{\mathsf T}(r\otimes r)e=(e\cdot r)^2$, we have $\mathsf C\ge0$.
With $(x,x')=(y+(1-\theta)r,y-\theta r)$ and
$\mathrm{d}x\,\mathrm{d}x'=\mathrm{d}y\,\mathrm{d}r$, we get
\[
 \int\operatorname{tr}\mathsf C\,\mathrm{d}y
 =\frac{\mu c_3}{2}\iint\frac{n(x)n(x')}{|x-x'|}\,\mathrm{d}x\,\mathrm{d}x'
 =\mu\mathcal V.
\]
We write $A:B=\sum_{i,j}A_{ij}B_{ij}$. For
$\psi\in C_c^1(\R^3;\R^3)$, the oddness of $K$ gives
\begin{align*}
 \mu\int\psi\cdot\mathcal E\,n
 &=\frac{\mu}{2}\iint(\psi(x)-\psi(x'))\cdot K(x-x')
n(x)n(x')\,\mathrm{d}x\,\mathrm{d}x'\\
 &=\frac{\mu c_3}{2}\int_0^1\!\iint
   \frac{r\otimes r}{|r|^3}:\nabla\psi(x'+\theta r)
n(x'+r)n(x')\,\mathrm{d}r\,\mathrm{d}x'\,\mathrm{d}\theta\\
 &=\int\mathsf C:\nabla\psi.
\end{align*}
Before symmetrization, absolute convergence follows from the Gaussian
bound on $n$ for fixed $R$ and local integrability of $K$. After
symmetrization, the difference of the test functions contributes a factor
at most $\|\nabla\psi\|_\infty |x-x'|$, leaving the interaction
energy controlled by \eqref{field:moments}. Thus
$\nabla_y\cdot\mathsf C=-\mu n\mathcal E$ in distributions.
Define the space-time tensor
\[
 \mathsf A=\begin{pmatrix}n&j^{\mathsf T}\\ j&\mathsf S+\mathsf C\end{pmatrix}
 =\int (1,w)\otimes(1,w) H\,\mathrm{d}w+
 \begin{pmatrix}0&0\\0&\mathsf C\end{pmatrix}\ge0.
\]
The mass and momentum equations give
\[
 \operatorname{Div}_{s,y}\mathsf A
 =\binom{\partial_s n+\nabla_y\cdot j}
 {\partial_s j+\nabla_y\cdot(\mathsf S+\mathsf C)}=0.
\]
By \eqref{field:moments} we have
\[
 \|\mathsf A(s)\|_1\le\int\operatorname{tr}\mathsf A(s)\,\mathrm{d}y
 =1+\int |w|^2H_s+\mu\mathcal V(s)\le C.
\]
The Gaussian bounds imply $(n,j)\in C([0,s_*];L^1)$.
Testing the divergence identity with time cutoffs converging to
$\ind_{(0,s_*)}$ identifies the normal traces as $-(n_0,j_0)$ and
$(n_{s_*},j_{s_*})$. At either endpoint,
\[
 \|(n_s,j_s)\|_1\le1+\left(\int |w|^2H_s\right)^{1/2}\le C.
\]
We can therefore apply Serre's estimate on the slab
$(0,s_*)\times\R^3$ \cite[Theorem~2.3 in the preprint]{Serre2019}.
Writing $A=(\det\mathsf A)^{1/3}$, we obtain
\begin{equation}\label{ci:determinant-bound}
 \int_0^{s_*}\!\int_{\R^3} A\,\mathrm{d}y\,\mathrm{d}s
 \le C\left(\sum_{s\in\{0,s_*\}}\|(n_s,j_s)\|_1\right)^{4/3}\le C.
\end{equation}

\medskip\noindent\emph{Step 3. Control of the spatial density.}
We combine \eqref{ci:determinant-bound} with the velocity dissipation.
Set $b=\int H^{4/3}\,\mathrm{d}w$ and $B(s)=\int b(s,y)\,\mathrm{d}y$.
Since $(w,\mu\mathcal E)$ is divergence free, \eqref{field:fixed-pde} gives
\[
 B'(s)=\frac{4\sigma}3\iint H^{1/3}\Delta_w H\,\mathrm{d}w\,\mathrm{d}y
 =-\sigma\int D\,\mathrm{d}y,
\]
where $D=-\tfrac43\int H^{1/3}\Delta_w H\,\mathrm{d}w$.
For $W_\epsilon=(H+\epsilon)^{2/3}-\epsilon^{2/3}$ we integrate by parts to obtain
\[
 \int|\nabla_w W_\epsilon|^2\,\mathrm{d}w
 =-\tfrac43\int\big((H+\epsilon)^{1/3}-\epsilon^{1/3}\big)\Delta_w H\,\mathrm{d}w
 \longrightarrow D.
\]
The regularization avoids differentiating a fractional power at zeros
of $H$. Since $0\le(H+\epsilon)^{1/3}-\epsilon^{1/3}\le H^{1/3}$,
the Gaussian bounds for $H$ and $\Delta_w H$ justify the limit by
dominated convergence for fixed $R$. The Sobolev inequality and
Fatou's lemma give
\[
 \|H\|_{L^4_w}^{4/3}=\|H^{2/3}\|_{L^6_w}^2
 \le\liminf_{\epsilon\downarrow0}\|W_\epsilon\|_{L^6_w}^2\le C D.
\]
Interpolation between $L^1_w$ and $L^4_w$ gives
\begin{equation}\label{field:velocity}
 b\le n^{8/9}\|H\|_{L^4_w}^{4/9}\le C n^{8/9}D^{1/3}.
\end{equation}

Where $n>0$, we set $\bar w=j/n$ and
\[
 \Gamma=\frac1n\int(w-\bar w)\otimes(w-\bar w)H\,\mathrm{d}w.
\]
For $e\ne0$ we have $ne^{\mathsf T}\Gamma e=\int |e\cdot(w-\bar w)|^2H\,\mathrm{d}w>0$
by absolute continuity. Let $q(w)=(w-\bar w)^{\mathsf T}\Gamma^{-1}(w-\bar w)$.
Since $n^{-1}\int qH\,\mathrm{d}w=\operatorname{tr}(\Gamma^{-1}\Gamma)=3$,
we obtain by Chebyshev's and H\"older's inequalities
\[
 \frac n2\le\int_{\{q\le6\}}H\,\mathrm{d}w
 \le|\{q\le6\}|^{1/4}b^{3/4}
 =\left(6^{3/2}|B_1|\right)^{1/4}(\det\Gamma)^{1/8}b^{3/4}.
\]
Here we used the change of variables $w=\bar w+\Gamma^{1/2}v$.
It follows that
\begin{equation}\label{field:ellipsoid}
 n^{4/3}\le C b(\det\Gamma)^{1/6}.
\end{equation}
Since $\Gamma$ is positive definite on $\{n>0\}$, the positivity of
$\mathsf C$ gives $\det(n\Gamma+\mathsf C)\ge\det(n\Gamma)$, by
conjugation with $(n\Gamma)^{-1/2}$. Taking the Schur complement in
$\mathsf A$, we thus find
\[
 \det\mathsf A=n\det(\mathsf S+\mathsf C-n^{-1}j\otimes j)
 =n\det(n\Gamma+\mathsf C)\ge n^4\det\Gamma.
\]
Since $n^4\det\Gamma\le A^3$, inequality \eqref{field:ellipsoid}
implies, on $\{n>0\}$,
\[
 n^{4/3}\le C b(\det\Gamma)^{1/6}\le C b A^{1/2}n^{-2/3}.
\]
Thus $n^2\le Cb A^{1/2}$ everywhere. Substitution into
\eqref{field:velocity} gives
\[
 b\le C(n^2)^{4/9}D^{1/3}
 \le Cb^{4/9}A^{2/9}D^{1/3}.
\]
Dividing by $b^{4/9}$ on $\{b>0\}$ and raising to the power $9/5$,
we obtain $b\le C A^{2/5}D^{3/5}$, which also holds when $b=0$.
The exponents sum to one, and $s^{3/2}D^{3/5}=(s^{5/2}D)^{3/5}$.
Young's inequality therefore gives
\begin{align*}
 (s^{5/2}B)'&=\int\left(\tfrac52s^{3/2}b-\sigma s^{5/2}D\right)\mathrm{d}y\\
 &\le\int\left(C A^{2/5}(s^{5/2}D)^{3/5}-\sigma s^{5/2}D\right)\mathrm{d}y
 \le C_\sigma\int A\,\mathrm{d}y.
\end{align*}
Although $B(0)$ depends on $R$, the factor $s^{5/2}$ eliminates the
initial term on integrating from zero. By \eqref{ci:determinant-bound},
we obtain $s^{5/2}B(s)\le C$ with $C$ independent of $R$.

Finally, for $m_2=\int |w|^2H\,\mathrm{d}w$ and $n>0$ we have
\[
 (\det\Gamma)^{1/6}\le(\operatorname{tr}\Gamma/3)^{1/2}
 \le(m_2/(3n))^{1/2}.
\]
Substituting into \eqref{field:ellipsoid} gives
$n^{4/3}\le Cb(m_2/n)^{1/2}$. Thus
$n^{11/6}\le Cb m_2^{1/2}$. Raising to the power $2/3$ gives
$n^{11/9}\le Cb^{2/3}m_2^{1/3}$.
H\"older's inequality and \eqref{field:moments} now yield
\begin{equation}\label{field:seed}
 \int n_s^{11/9}\,\mathrm{d}y\le C B(s)^{2/3}
 \left(\int |w|^2H_s\right)^{1/3}\le C,\qquad 1/4\le s\le s_*.
\end{equation}
At $s=s_*$ we have $\rho(\log R)=n_{s_*}$ and
$|w-3y/2|^2\le 2|w|^2+9|y|^2/2$.
Together with \eqref{field:moments} this proves the lemma for $t\ge1$.
For $0\le t\le1$ we use the local Gaussian bounds.
\end{proof}

\subsection{Decay of \texorpdfstring{$|K|*\rho_f$}{the convolution with the magnitude of the Coulomb kernel} and weighted estimates for \texorpdfstring{$g$}{g}}

\begin{proposition}[Uniform bounds for the field and the density]\label{cc:mean-field-estimates}
Under \eqref{eq:initial-data}, we have
\begin{equation}\label{cc:absolute-field-bound}
 P:=\sup_{\tau\ge0}\bigl\||K|*\rho_g(\tau)\bigr\|_\infty=\sup_{t\ge0}(1+t)^3\bigl\||K|*\rho_f(t)\bigr\|_\infty<\infty.
\end{equation}
In particular, $Q_E\le P^2/5$ in \eqref{eq:field-budget}.
For every $2\le r<\infty$ we have
\begin{equation}\label{cc:mean-field-lp}
 \sup_{\tau\ge0}\int g(\tau)^rM^{1-r}
 \le\left(\int g_0^rM^{1-r}\right)
\exp\left(\frac{r(r-1)}{2\sigma}Q_E\right).
\end{equation}
\end{proposition}

\begin{proof}
\emph{Step 1. Shifted convolutions.}
The backward heat kernel shifts the spatial variable along free
transport. To estimate the resulting nonlinear term, we include
all such shifts in the quantity to be bounded. For $\lambda\ge0$
and a phase density $F$, define
\[
 \mathcal U_\lambda[F](x)=\iint |K(x-y-\lambda w)|F(y,w)\,\mathrm{d}y\,\mathrm{d}w.
\]
We fix $S\ge1$ and put
\[
 X_S=1+\sup_{0\le t\le S,\,\lambda\ge0} (1+t)^3\|\mathcal U_\lambda[f(t)]\|_\infty.
\]
For $0\le t\le S$ the spatial density
$\int f(t,x-\lambda w,w)\,\mathrm{d}w$ has mass one and is bounded by
$C_S\int e^{-c_S|w|^2}\,\mathrm{d}w$ uniformly in $\lambda$.
Thus \eqref{cc:field-Lp} gives $X_S<\infty$. Taking $S=1$ suffices for
$t\le1$. A smooth cutoff near the origin splits $|K|$ into an $L^1$
function and a bounded uniformly continuous function. Hence
$\mathcal U_\lambda[f(t)]$ is continuous in $x$.

For $1\le t\le S$ we use \eqref{field:dilation} on $s_*-1/4\le s\le s_*$.
Setting $h=s_*-s$ and using $1+Rs=R(1-h)$, we obtain
\begin{equation}\label{field:shifted}
 \mathcal U_\lambda[H_s](x)
 =R^3\mathcal U_{R\lambda}[f(Rs)](R^{3/2}x)
 \le (1-h)^{-3}X_S.
\end{equation}
In particular, $|\mathcal E_s|\le\mathcal U_0[H_s]\le C X_S$.
Since $s\ge1/4$ and $16/33=9/11-1/3$, the Hardy--Littlewood--Sobolev
inequality \cite{LiebLoss2001} and \eqref{field:seed} yield
$\|\mathcal E_s\|_{p_*}\le C\|n_s\|_{11/9}\le C$ for $p_*=33/16$.
By interpolation we have
\begin{equation}\label{field:interpolate}
 \|\mathcal E_s\|_r\le\|\mathcal E_s\|_{p_*}^{p_*/r}
 \|\mathcal E_s\|_\infty^{1-p_*/r}\le C X_S^{1-p_*/r},\qquad r\ge p_*.
\end{equation}

\medskip\noindent\emph{Step 2. Backward heat-kernel estimate.}
Let $G_d$ be the centered Gaussian density with covariance $2\sigma d I_3$.
For $\Phi_d=G_d*|K|$ we claim that
\begin{equation}\label{field:kernel}
 d\|\Phi_d\|_\infty+
 \sup_{z\in\R^3}(|z|+\sqrt d)^3|\nabla\Phi_d(z)|\le C,\qquad d>0.
\end{equation}
Since $\Phi_d(z)=d^{-1}\Phi_1(z/\sqrt d)$, we need only consider $d=1$.
Splitting $|K|$ at radius one gives $\|\Phi_1\|_{W^{1,\infty}}\le C$.
For $|z|\ge2$ we use $\int\nabla G_1=0$ to write
\[
 \nabla\Phi_1(z)=\int\nabla G_1(v)\big(|K(z-v)|-|K(z)|\big)\,\mathrm{d}v.
\]
On $|v|\le |z|/2$ the difference is bounded by $C|v||z|^{-3}$.
On the complement we have $|\nabla G_1(v)|\le C e^{-c|z|^2}e^{-c|v|^2}$.
Hence
\[
 |\nabla\Phi_1(z)|
 \le C|z|^{-3}\int|v||\nabla G_1(v)|\,\mathrm{d}v+Ce^{-c|z|^2}
 \le C|z|^{-3},
\]
which proves \eqref{field:kernel}.

We fix $x\in\R^3$, $\lambda\ge0$ and a smoothing parameter
$\delta>0$. For
$\gamma_h=\lambda+h$ and $z_h=x-y-\gamma_h w$ we set
\[
 d_h=\int_0^h(\lambda+v)^2\,\mathrm{d}v
 =\tfrac h3(\gamma_h^2+\lambda\gamma_h+\lambda^2)\ge\tfrac h3\gamma_h^2.
\]
Since $\partial_d\Phi_d=\sigma\Delta\Phi_d$ and $d'_h=\gamma_h^2$,
the function $\Psi(s,y,w)=\Phi_{\delta+d_h}(z_h)$ satisfies
\[
 (\partial_s+w\cdot\nabla_y)\Psi
 =-\sigma\gamma_h^2\Delta\Phi_{\delta+d_h}(z_h)=-\sigma\Delta_w\Psi.
\]
We test \eqref{field:fixed-pde} against $\Psi$.
For fixed $\delta,\lambda$ the phase derivatives of $\Psi$ are bounded
and $\partial_s\Psi=O(1+|w|)$, so the Gaussian bounds justify integration
by parts. Using $\nabla_w\Psi=-\gamma_h\nabla\Phi_{\delta+d_h}(z_h)$,
we find
\begin{align*}
 \iint\Phi_\delta(z_0)H_{s_*}\,\mathrm{d}y\,\mathrm{d}w
 &=\iint\Phi_{\delta+d_{1/4}}(z_{1/4})H_{s_*-1/4}\,\mathrm{d}y\,\mathrm{d}w\\
 &\quad-\mu\int_0^{1/4}\gamma_h
 \iint\mathcal E_s(y)\cdot\nabla\Phi_{\delta+d_h}(z_h)H_s\,\mathrm{d}y\,\mathrm{d}w\,\mathrm{d}h.
\end{align*}
By \eqref{field:kernel} the first term is bounded by $C/d_{1/4}\le C'$.

\medskip\noindent\emph{Step 3. Closure of the field bound.}
To estimate the second term we put
\[
 I_h=\iint |\mathcal E_s(y)|\,|\nabla\Phi_{\delta+d_h}(z_h)|H_s(y,w)
 \,\mathrm{d}y\,\mathrm{d}w.
\]
We take $3<r<1+p_*$ and write $L_h=(|z_h|+\sqrt{d_h})^{-1}$ for $h>0$.
Since $3=2/r'+(r+2)/r$, \eqref{field:kernel} and H\"older's inequality give
\[
 I_h\le C\left(\int L_h^2 H_s\right)^{1/r'}
\left(\int |\mathcal E_s(y)|^r L_h^{r+2} H_s\right)^{1/r}.
\]
For the first factor, \eqref{field:shifted} gives
\[
 \int L_h^2 H_s\le c_3^{-1}\mathcal U_{\gamma_h}[H_s](x)\le C X_S.
\]
For the second factor, we use $\|H_s\|_\infty\le R^6\|f_0\|_\infty$
and change variables from $w$ to $z_h$ at fixed $y$. This yields
\begin{align*}
 \int |\mathcal E_s|^r L_h^{r+2}H_s
 &\le C R^6\gamma_h^{-3}\|\mathcal E_s\|_r^r
\int_{\R^3}(|z|+\sqrt{d_h})^{-r-2}\,\mathrm{d}z\\
 &\le C_r R^6\gamma_h^{-3}d_h^{(1-r)/2}\|\mathcal E_s\|_r^r.
\end{align*}
Since $d_h\ge h\gamma_h^2/3$ and $\gamma_h\ge h$, we have
\[
 \gamma_h^{1-3/r}d_h^{(1-r)/(2r)}
 \le C_r h^{-1/2+1/(2r)}\gamma_h^{-2/r}
 \le C_r h^{-1/2-3/(2r)}.
\]
Combining these estimates with \eqref{field:interpolate} and $\mu=R^{-5/2}$,
we obtain
\begin{equation}\label{field:closure}
 \mu\gamma_h I_h
 \le C_r R^{-5/2+6/r} h^{-1/2-3/(2r)}
 X_S^{\,2-(1+p_*)/r}.
\end{equation}
The time singularity in \eqref{field:closure} is integrable for
$r>3$, whereas the power of $X_S$ is less than one for $r<1+p_*$.
The interval is nonempty precisely because $p_*>2$, or equivalently
$11/9>6/5$ in the Hardy--Littlewood--Sobolev estimate above.
For $3<r<1+p_*=49/16$ the exponent $-5/2+6/r$ is also negative.
Taking $r=97/32$ gives
\[
 -\frac52+\frac6r=-\frac{101}{194},\qquad
 \frac12+\frac3{2r}=\frac{193}{194},\qquad
 2-\frac{1+p_*}{r}=\frac{96}{97}.
\]
Consequently, \eqref{field:closure} gives
\[
 \mu\int_0^{1/4}\gamma_h I_h\,\mathrm{d}h
 \le C R^{-101/194} X_S^{96/97}\int_0^{1/4} h^{-193/194}\,\mathrm{d}h
 \le C X_S^{96/97}.
\]
For fixed $x$ and $\lambda$ the set $\{(y,w):z_0=0\}$ has Lebesgue
measure zero. Off this set $\Phi_\delta(z_0)\to|K(z_0)|$ as
$\delta\downarrow0$.
Fatou's lemma and \eqref{field:shifted} at $h=0$ now give
\[
 R^3\mathcal U_{R\lambda}[f(t)](R^{3/2}x)
 =\mathcal U_\lambda[H_{s_*}](x)\le C+C X_S^{96/97}.
\]
Taking the supremum over $x,\lambda,t$ and including $t\le1$,
we obtain $X_S\le C+C X_S^{96/97}$ with $C$ independent of $S$.
If $X_S>2C$, then $X_S/2\le C X_S^{96/97}$ and
$X_S\le(2C)^{97}$. Together with the alternative $X_S\le2C$, this proves
$\sup_{S\ge1}X_S<\infty$.
We take $\lambda=0$ and use \eqref{cc:density-scaling} and homogeneity
to obtain \eqref{cc:absolute-field-bound}.

Finally, \eqref{cc:field-budget} and \eqref{cc:budgets} give
\[
 Q_E\le P^2\int_0^\infty a(\tau)^2\,\mathrm{d}\tau=P^2/5.
\]
Letting $S\to\infty$ in \eqref{cc:mean-field-lp-local} proves
\eqref{cc:mean-field-lp}.
\end{proof}

\begin{remark}[Decay of the Coulomb field]\label{rem:field-decay}
By Lemma~\ref{field:seed-lemma} the second spatial moment is uniformly
bounded. Choose $L>0$ such that
\[
 L^2>2\sup_{\tau\ge0}\int |y|^2\rho_g(\tau,y)\,\mathrm{d}y.
\]
Since $\nabla_y\cdot E_g=\rho_g$, the divergence theorem gives
\[
 \tfrac12\le\int_{B_L}\rho_g(\tau,y)\,\mathrm{d}y
 =\int_{\partial B_L}E_g(\tau,y)\cdot n\,\mathrm{d}S
 \le 4\pi L^2\|E_g(\tau)\|_\infty.
\]
Thus \eqref{cc:force-scaling} and \eqref{cc:absolute-field-bound} yield
\[
 c(1+t)^{-3}\le\|E_f(t)\|_\infty
 \le\big\||K|*\rho_f(t)\big\|_\infty\le C(1+t)^{-3}
 \qquad(t\ge0).
\]
\end{remark}

\subsection{Derivative estimates for the rescaled density and field}
\label{res19:sec}

We use self-similar time and write $g_\tau=g(\tau)$. The one-particle
generators with the prescribed field are
\begin{align}
 \mathcal P_\tau\psi&=\mathcal L_0\psi+a(\tau)E_{g_\tau}\cdot\nabla_u\psi,\notag\\
 \mathcal P_\tau^*H&=\mathcal L_0^*H-a(\tau)\nabla_u\cdot(E_{g_\tau}H).
 \label{op:prescribed-generator}
\end{align}
Let $\Phi_{\tau,s,E_g}(z)$ denote the one-particle flow of
Section~\ref{subsec:auxiliary-densities} with $F_1=aE_g$.
For $0\le s\le \tau$ we define the backward and forward evolutions by
\begin{equation}\label{op:prescribed-evolution}
 \begin{aligned}
 P_{s,\tau}\psi(z)&=\E[\psi(\Phi_{\tau,s,E_g}(z))],\\
 P_{s,\tau}^*H(z)&=e^{6(\tau-s)}\E[H((\Phi_{\tau,s,E_g})^{-1}(z))].
 \end{aligned}
\end{equation}
By Section~\ref{subsec:auxiliary-densities}, for smooth bounded tests
with bounded derivatives and smooth compactly supported densities,
\[
 \langle P_{s,\tau}\psi,H\rangle=\langle\psi,P_{s,\tau}^*H\rangle,
 \qquad P_{s,s}\psi=\psi,\qquad P_{s,s}^*H=H,
\]
and
\[
 (\partial_s+\mathcal P_s)P_{s,\tau}\psi=0,\qquad
 (\partial_\tau-\mathcal P_\tau^*)P_{s,\tau}^*H=0.
\]
The duality extends to bounded measurable tests and integrable
densities by the flow formula. Applying \eqref{cc:variation} to
the given solution, as in Lemma~\ref{cc:mean-field-local-lemma},
yields $P_{s,\tau}^*g_s=g_\tau$.
For $k$ independent copies the forward generator is
\begin{equation}\label{op:prescribed-product}
 \mathcal P_{k,\tau}^*H=\sum_{i=1}^k
 \left(\mathcal L_{0,i}^*H-a(\tau)E_{g_\tau}(y_i)\cdot\nabla_{u_i}H\right).
\end{equation}

\begin{lemma}[Weighted derivatives]\label{res19:reg}
For every $2\le m<\infty$ we have
\begin{equation}\label{res19:weighted-derivatives}
 \sup_{\tau\ge0}\left(\|\nabla_z g_\tau\|_{m,M}+\|\rho_{g_\tau}\|_\infty+\|\nabla E_{g_\tau}\|_\infty\right)<\infty.
\end{equation}
For every $0<\eta<1$ there exists $C_\eta$ such that
\begin{equation}\label{res19:pointwise}
 0\le g_\tau(z)\le C_\eta M(z)^{1-\eta}
 \qquad (\tau\ge0,\ z\in\R^6).
\end{equation}
\end{lemma}

\begin{proof}
We put $X_m(\tau)=\|\nabla_z g_\tau\|_{m,M}$. Taking $\eta<1/m$ in
\eqref{cc:compact-tail}, we see that $X_m$ is locally bounded.
We fix $\tau>0$, set $s=(\tau-1)_+$ and take a unit vector
$e=(e_y,e_u)\in\R^6$. We use a time-dependent direction to express
the source in the differentiated equation in velocity-divergence form.
On $[s,\tau]$ we choose $l=(l_y,l_u)$ satisfying
\[
 l'=\mathsf B l+\mathsf D\zeta,\qquad l(\tau)=e.
\]
If $\tau<1$, we take $l(r)=e^{(r-\tau)\mathsf B}e$ and $\zeta=0$.
If $\tau\ge1$, we set $x=r-s$ and choose
\[
 l_y(r)=(3x^2-2x^3)e_y+(x^3-x^2)e_u.
\]
We then take $l_u=l_y'$ and $\zeta=l_y''+2l_y'+\kappa l_y$.
For $\tau\ge1$ the polynomial and its derivative vanish at $x=0$
and take the values $e_y$ and $e_u$, respectively, at $x=1$.
Thus $l(s)=0$ and $l(\tau)=e$ in this case. Both constructions give
$\|l\|_\infty+\|\zeta\|_\infty\le C$ uniformly in $\tau,e$.

Let $H_r=l(r)\cdot\nabla_z g_r$. Since
$[l\cdot\nabla_z,\mathcal L_0^*]=-(\mathsf B l)\cdot\nabla_z$,
we obtain from \eqref{cc:rescaled-pde}
\begin{align*}
 (\partial_r-\mathcal L_0^*)H_r
 &=(l'-\mathsf B l)\cdot\nabla_z g_r-a(r)\nabla_u\cdot\big(E_{g_r} H_r+((l_y\cdot\nabla_y)E_{g_r})g_r\big)\\
 &=-\nabla_u\cdot\mathcal A_r,
\end{align*}
where $\mathcal A_r=a(r)E_{g_r} H_r+\big(a(r)(l_y\cdot\nabla_y)E_{g_r}-\zeta\big)g_r$.
Since $H_s=0$ for $\tau\ge1$ and $g_0\in C_c^\infty$, we have
$\|H_s\|_{m,M}\le C_m$ in both cases.
By Section~\ref{subsec:auxiliary-densities}, we have continuity of $H$ up
to $s$, smoothness in $z$ and continuous differentiability in $r>s$.
By \eqref{cc:compact-tail} and \eqref{eq:local-field-derivatives},
$\mathcal A\in L^1$ and all the weighted norms below are finite on $[s,\tau]$.

For $m\ge4$ we set $Y=\max\{1,\sup_{s\le r\le \tau}\|H_r\|_{m,M}\}$.
Applying \eqref{cc:relative-energy} with $R=M$ and using H\"older's
inequality, we obtain for $s\le v\le \tau$
\begin{align*}
 \|H_v\|_{m,M}^m
 &\le C_m+C_m\int_s^v\|H_r\|_{m,M}^{m-2}\|\mathcal A_r\|_{m,M}^2\,\mathrm{d}r\\
 &\le C_m+C_mY^{m-2}\int_s^\tau\|\mathcal A_r\|_{m,M}^2\,\mathrm{d}r.
\end{align*}
Taking the supremum and dividing by $Y^{m-2}$, we get
$Y^2\le C_m(1+\int_s^\tau\|\mathcal A_r\|_{m,M}^2\,\mathrm{d}r)$.
By \eqref{cc:absolute-field-bound} and \eqref{cc:mean-field-lp} we have
\[
 \|\mathcal A_r\|_{m,M}
 \le C_m\big(a(r)X_m(r)+a(r)\|\nabla E_{g_r}\|_\infty+|\zeta(r)|\big).
\]
Since $\tau-s\le1$ and $H_\tau=e\cdot\nabla_z g_\tau$, applying this estimate
in the six coordinate directions gives
\begin{equation}\label{res19:induction}
 X_m(\tau)^2\le C_m\left(1+\int_0^\tau a(r)^2\big(X_m(r)^2+\|\nabla E_{g_r}\|_\infty^2\big)\,\mathrm{d}r\right).
\end{equation}

To close \eqref{res19:induction}, we differentiate the density in the
convolution $E_{g_r}=K*\rho_{g_r}$. This is legitimate on every finite
interval by \eqref{cc:compact-tail} and local integrability of $K$.
Jensen's inequality as in \eqref{cc:spatial-lp} gives
$\|\nabla\rho_{g_r}\|_{4,M_y}\le X_4(r)$. Since $M_y$ is bounded
and both $M_y$ and $M$ have mass one, H\"older's inequality gives
\begin{align*}
 \|\nabla E_{g_r}\|_\infty
 &\le\|K\ind_{B_1}\|_{4/3}\|\nabla\rho_{g_r}\|_4
+c_3\|\nabla\rho_{g_r}\|_1\\
 &\le C\|\nabla\rho_{g_r}\|_{4,M_y}\le C X_4(r)\le C X_m(r).
\end{align*}
By \eqref{res19:induction}, \eqref{cc:budgets} and Gronwall's inequality,
$\sup_\tau X_m(\tau)<\infty$ for $m\ge4$. For $2\le m<4$ we use $X_m\le X_4$.
Since $\nabla\cdot E_{g_\tau}=\rho_{g_\tau}$, this proves \eqref{res19:weighted-derivatives}.

Finally, we take $p>\max\{6,1/\eta\}$. Using
$|\nabla\log M(z)|\le C|z|$ and $(1+|z|)^pM^{p\eta-1}\le C_{\eta,p}$,
we find
\[
 \|M^{\eta-1}g_\tau\|_{W^{1,p}(\R^6)}
 \le C_{\eta,p}\big(\|g_\tau\|_{p,M}+X_p(\tau)\big)\le C_{\eta,p}.
\]
The Sobolev embedding into $L^\infty(\R^6)$ gives \eqref{res19:pointwise}.
\end{proof}

\section{Truncation and weighted estimates for the particle system}
\label{sec:uniform-comparison}

We reweight the initial product density to control the interaction
energy of each marginal. We then regularize the Coulomb force at
scale $h$, split it at radius $\delta$ and truncate the empirical far
field. The resulting weighted estimates hold uniformly in time and
for $0<h<\delta/4$. The same constant $R_p$ in \eqref{cc:geometric-lp}
works for all sufficiently small $\delta$.

\subsection{Reweighting the initial law and regularizing the force}
\label{subsec:initial-conditioning}

\begin{lemma}[The reweighted initial law and its marginals]\label{cc:initial-conditioning}
Assume \eqref{eq:initial-data} and let
$\mathbb P_0=g_0^{\otimes N}\,\mathrm{d}Z_N$.
There exist constants $C,R_*<\infty$ and $L\ge4$ such that for each
$N\ge1$ we can choose a symmetric function
$\Xi_N\in C^\infty(\R^{6N};[0,1])$ with
$\mathcal Z_N^0:=\int\Xi_N\,\mathrm{d}\mathbb P_0\ge1/2$
for which the density
\begin{equation}\label{cc:conditioning-definition}
 G_N^0=\frac{\Xi_Ng_0^{\otimes N}}{\mathcal Z_N^0}
 \in C_c^\infty(\R^{6N})
\end{equation}
satisfies
\begin{equation}\label{cc:conditioning-tv}
 \|G_N^0-g_0^{\otimes N}\|_1
 \le2(1-\mathcal Z_N^0)\le C/N.
\end{equation}
For $1\le k\le N$, let $G_{N,k}^0$ denote the $k$-particle marginal
of $G_N^0$. Then
\begin{equation}\label{cc:conditioning-domination}
 0\le G_{N,k}^0\le2g_0^{\otimes k}
\end{equation}
and on $\supp G_{N,k}^0$ we have
\begin{equation}\label{cc:conditioning-energy}
 \frac1N\sum_{i<j\le k}\phi(y_i-y_j)
 \le\frac{R_*k}{2}.
\end{equation}
Moreover, if $\mathcal G_k=\bigcap_{1\le i<j\le k}
\{|y_i-y_j|\ge Lk/N\}$, then
\begin{equation}\label{cc:conditional-good}
 \mathbb P_0(\Xi_N\ne1\mid Z_k)
 \le C\big(N^{-1}+k^4N^{-2}\big)\quad\text{on }\mathcal G_k.
\end{equation}
Here $\mathcal G_1=\R^6$.
\end{lemma}

\begin{proof}
We take $\Xi_1=1$. For $N\ge2$ we adapt the conditioning argument of
\cite{JiangWu2026}.

\medskip\noindent\emph{Step 1. Tail bound for the interaction sum.}
Let $Y_i$ be the position of particle
$i$ and write $\phi_{ij}=\phi(Y_i-Y_j)$. Splitting the integral at
$|x-y|=1$, we obtain
\begin{equation}\label{cc:initial-potential-moments}
 m_2:=\sup_x\int\phi(x-y)^2\rho_{g_0}(y)\,\mathrm{d}y
 \le 4\pi c_3^2\|\rho_{g_0}\|_\infty+c_3^2.
\end{equation}
For $i\ne j$ and $u>0$ we also have
\[
 \mathbb P_0(\phi_{ij}>u\mid Y_i)
 \le\|\rho_{g_0}\|_\infty |B_{c_3/u}|=:c_0u^{-3}.
\]

Choose $\ell\ge1$ such that $\ell^2\ge2m_2$ and $c_0\ell^{-3}\le1/16$.
We put $b=\ell N$, $T_{ij}=\min\{\phi_{ij},b\}$ and
$\lambda=b^{-1}\log(2N)$. For $0\le x\le b$ we have
\[
 e^{\lambda x}-1-\lambda x
 =\sum_{n\ge2}\frac{(\lambda x)^n}{n!}
 \le\frac{x^2}{b^2}\big(e^{\lambda b}-1-\lambda b\big).
\]
We denote expectation under $\mathbb P_0$ by $\E_0$ and write
$\E_i=\E_0[\,\cdot\mid Y_i]$. By
\eqref{cc:initial-potential-moments} we have
$\E_iT_{ij}\le(\E_iT_{ij}^2)^{1/2}\le\sqrt{m_2}$.
Thus for any $J\subset\{1,\ldots,N\}\setminus\{i\}$, conditional
independence gives
\begin{align*}
 \E_i\exp\left(\lambda\sum_{j\in J}T_{ij}\right)
 &\le\left(1+\lambda\sqrt{m_2}+m_2b^{-2}e^{\lambda b}\right)^{|J|}\\
 &\le\exp\left(N\lambda\sqrt{m_2}+2m_2/\ell^2\right)
 \le\exp\left(N\lambda\sqrt{m_2}+1\right).
\end{align*}
Taking $R=\sqrt{m_2}+5\ell$ and applying Markov's inequality, we get
\begin{equation}\label{cc:row-tail}
 \begin{aligned}
 \mathbb P_0\!\left(\sum_{j\in J}\phi_{ij}>(R-\ell)N\biggm|Y_i\right)
 &\le\sum_{j\in J}\mathbb P_0(\phi_{ij}>b\mid Y_i)
   +e^{-\lambda(R-\ell)N}\E_i e^{\lambda\sum_{j\in J}T_{ij}}\\
 &\le c_0\ell^{-3}N^{-2}+e(2N)^{-4}\le\frac1{4N^2}.
 \end{aligned}
\end{equation}

\medskip\noindent\emph{Step 2. Conditioned law and marginal bounds.}
Let $\chi_0\in C^\infty([0,\infty);[0,1])$ be one on $[0,1]$
and zero on $[2,\infty)$. Off the collision diagonals we set
\[
 \Xi_N(Z_N)=\prod_{i=1}^N
 \chi_0\!\left(\frac1{RN}\sum_{j\ne i}\phi(y_i-y_j)\right).
\]
Since $\Xi_N=0$ whenever $|y_i-y_j|<c_3/(2RN)$ for some $i\ne j$,
its extension by zero is smooth and symmetric. Summing
\eqref{cc:row-tail} over $i$ gives
\[
 1-\mathcal Z_N^0\le\mathbb P_0(\Xi_N\ne1)
 \le\sum_{i=1}^N\mathbb P_0\!\left(\sum_{j\ne i}\phi_{ij}>RN\right)
 \le\frac1{4N}.
\]
Consequently $G_N^0$ in \eqref{cc:conditioning-definition} is smooth
and compactly supported. We obtain \eqref{cc:conditioning-tv} from
\[
 \|G_N^0-g_0^{\otimes N}\|_1
 \le \big((\mathcal Z_N^0)^{-1}-1\big)\mathcal Z_N^0
 +\int(1-\Xi_N)\,\mathrm{d}\mathbb P_0
 =2(1-\mathcal Z_N^0).
\]
Integrating $G_N^0\le2g_0^{\otimes N}$ in the last $N-k$ variables yields
\eqref{cc:conditioning-domination}. On $\{\Xi_N>0\}$ we have
\[
 \frac1N\sum_{i<j\le k}\phi(y_i-y_j)
 \le\frac1{2N}\sum_{i=1}^k\sum_{j\ne i}\phi(y_i-y_j)
 \le Rk.
\]
For any $Z_k$ with $G_{N,k}^0(Z_k)>0$, at least one extension to
$Z_N$ satisfies $\Xi_N(Z_N)>0$. The left-hand side depends only on
$Z_k$. Lower semicontinuity of $\phi$ extends the bound to
$\supp G_{N,k}^0$, proving \eqref{cc:conditioning-energy} with $R_*=2R$.

\medskip\noindent\emph{Step 3. Conditional tail bound.}
To prove \eqref{cc:conditional-good}, we choose $L\ge4$
so that $c_3/L\le\ell$ and write
\[
 \sum_{j\ne i}\phi_{ij}
 =\sum_{\substack{j>k\\j\ne i}}\phi_{ij}
  +\sum_{\substack{j\le k\\j\ne i}}\phi_{ij}
 =:T_i+H_i.
\]
Conditionally on $Z_k$ and $Y_i$, the variables $Y_j$ with $j>k$,
$j\ne i$, are still independent with density $\rho_{g_0}$.
Thus \eqref{cc:row-tail} applies to $T_i$ with the same constant.
Integrating in $Y_i$ for $i>k$ gives
\[
 \mathbb P_0(T_i>(R-\ell)N\mid Z_k)\le\frac1{4N^2}.
\]
For $i\le k$ and $Z_k\in\mathcal G_k$ we have
$H_i\le(k-1)c_3N/(Lk)\le\ell N$.
For $i>k$, the event $H_i>\ell N$ requires at least one of the
$k$ summands to exceed $\ell N/k$. Since $Y_i$ is independent of
$Z_k$,
\begin{align*}
 \mathbb P_0(H_i>\ell N\mid Z_k)
 &\le\sum_{j\le k}\mathbb P_0\big(|Y_i-y_j|<c_3 k/(\ell N)\mid Z_k\big)\\
 &\le k\|\rho_{g_0}\|_\infty|B_{c_3 k/(\ell N)}|
 \le Ck^4N^{-3}.
\end{align*}
Since $\{\Xi_N\ne1\}\subset\bigcup_i\{T_i+H_i>RN\}$, summing over
$i$ gives \eqref{cc:conditional-good}.
\end{proof}

In Section~\ref{ent:global}, \eqref{cc:conditioning-tv} bounds the
initial coupling error and \eqref{cc:conditioning-domination} controls
the initial relative entropy. Combining \eqref{cc:conditioning-domination}
with \eqref{cc:conditioning-energy} gives the weighted estimate below.
We use \eqref{cc:conditional-good} to estimate the initial errors in
Section~\ref{marks:section}.

\medskip\noindent\emph{Regularization of the Coulomb force.}
We choose $\eta\in C^\infty([0,\infty);[0,1])$ equal to zero on
$[0,1]$ and one on $[2,\infty)$. For $h>0$ we set
\[
 \phi_h(x)=c_3\int_{|x|}^\infty\eta(s/h)s^{-2}\,\mathrm{d}s.
\]
Since $\phi_h$ is constant on $B_h$, we have $\phi_h\in C^\infty(\R^3)$
and $K_h(0)=0$, where $K_h=-\nabla\phi_h$. For $x\ne0$ we have
\begin{equation}\label{cc:regularized-kernel}
 K_h(x)=\eta(|x|/h)K(x).
\end{equation}
In particular $0\le\phi_h\le\phi$, $|K_h|\le|K|$ off the origin
and $K_h=K$ outside $B_{2h}$. Thus \eqref{res19:weighted-derivatives}
gives
\begin{equation}\label{cc:regularized-field-error}
 \sup_{\tau\ge0}\|(K_h-K)*\rho_g(\tau)\|_\infty
 \le\sup_{\tau\ge0}\|\rho_g(\tau)\|_\infty
\int_{B_{2h}}|K(y)|\,\mathrm{d}y
 =8\pi c_3h\sup_{\tau\ge0}\|\rho_g(\tau)\|_\infty\le Ch.
\end{equation}

In \eqref{cc:general-reference} we suppress the total number $N$ of
particles and write the full Gibbs weight as
\begin{equation}\label{cc:full-reference}
 R_{k,h}=R_{N,k}[\phi_h].
\end{equation}
Since $\phi_h\le\phi$, we deduce from \eqref{cc:conditioning-domination}
and \eqref{cc:conditioning-energy} that on $\supp G_{N,k}^0$
\begin{equation}\label{cc:initial-ratio}
 \frac{G_{N,k}^0}{R_{k,h}(0)}
 \le 2\|g_0/M\|_\infty^k\exp\!\left(
 \frac{2}{\sigma N}\sum_{i<j\le k}\phi(y_i-y_j)\right)
 \le 2\|g_0/M\|_\infty^ke^{R_*k/\sigma}\le A^k,
\end{equation}
where $A=2\max\{1,\|g_0/M\|_\infty\}e^{R_*/\sigma}$.
The initial law is independent of $h$. For $p>1$, integrating the
$(p-1)$st power of \eqref{cc:initial-ratio} against $G_{N,k}^0$ gives
\begin{equation}\label{cc:smoothing-lp}
 \int(G_{N,k}^0)^p(R_{k,h}(0))^{1-p}\le A^{(p-1)k}.
\end{equation}

\subsection{Weighted \texorpdfstring{$L^p$}{Lp} estimates for the modified marginals}
\label{subsec:modified-geometric-bounds}

\emph{Near- and far-field decomposition.}
Following \cite[\S4.1, (4.1)--(4.4)]{JiangWuFiniteTime}, we fix
$0<\delta\le1/4$, $0<h<\delta/4$ and put $\chi=1-\eta$.
We use the far-field potential $\phi_\delta$ and define the near-field potential
\[
 \phi_{\delta,h}(x)
  =c_3\int_{|x|}^\infty\eta(r/h)\chi(r/\delta)r^{-2}\,\mathrm{d}r.
\]
Both potentials are smooth, bounded, even and nonnegative. Since
$(1-\eta(r/h))\eta(r/\delta)=0$, we have
$\phi_h=\phi_{\delta,h}+\phi_\delta$.
Taking negative gradients gives
$K_h=K_{\delta,h}+K_\delta$, with both forces vanishing at the origin.
For $x\ne0$ the near field is
\begin{equation}\label{cc:near-regularized-kernel}
 K_{\delta,h}(x)=\eta(|x|/h)\chi(|x|/\delta)K(x).
\end{equation}
Since $K_\delta(x)=\eta(|x|/\delta)K(x)$ for $x\ne0$,
we have $\|K_\delta\|_\infty\le c_3\delta^{-2}$.
Differentiating the far field gives
\[
 \|\nabla K_\delta\|_\infty
 \le\|\nabla K\|_{L^\infty(B_\delta^c)}+\delta^{-1}\|\eta'\|_\infty\|K\|_{L^\infty(B_\delta^c)}
 \le C\delta^{-3}.
\]

\medskip\noindent\emph{Modified dynamics.}
For $B>0$ let $\Theta_B(w)=\chi(|w|/B)w$. Then
$\|\Theta_B\|_\infty\le2B$ and
$\operatorname{Lip}(\Theta_B)\le L_\Theta:=1+2\|\chi'\|_\infty$.
With $P$ as in \eqref{cc:absolute-field-bound} we choose
\begin{equation}\label{cc:threshold}
 B(\tau)=2+P+\tau.
\end{equation}
For $E_{g,\delta}=K_\delta*\rho_g$ we have
\begin{equation}\label{cc:mean-threshold-bound}
 |E_{g,\delta}(\tau,y)|\le(|K|*\rho_g)(\tau,y)\le P\le B(\tau)-2.
\end{equation}
It follows that
\begin{equation}\label{cc:mean-truncation-identity}
 \Theta_{B(\tau)}(E_{g,\delta}(\tau,y))=E_{g,\delta}(\tau,y).
\end{equation}

For each $i\le N$ we define the empirical far field and the total
modified force (before multiplication by $a$) by
\begin{equation}\label{op:modified-force}
 \begin{aligned}
 E_{i,\delta}(Z_N)&=\frac1N\sum_{j\ne i}K_\delta(y_i-y_j),\\
 F_i(\tau,Z_N)&=\frac1N\sum_{j\ne i}K_{\delta,h}(y_i-y_j)
 +\Theta_{B(\tau)}(E_{i,\delta}(Z_N)).
 \end{aligned}
\end{equation}
We now consider the system
\begin{equation}\label{cc:modified-system}
 \left\{
\begin{aligned}
 \mathrm{d}Y_i={}&U_i\,\mathrm{d}\tau,\\
 \mathrm{d}U_i={}&\left[-2U_i-\frac34Y_i+a(\tau)F_i(\tau,Z_N)\right]\,\mathrm{d}\tau
 +\sqrt{2\sigma}\,\mathrm{d}W_i
\end{aligned}
 \right.
\end{equation}
with initial density $G_N^0$. For fixed $N,h,\delta$ the forces
satisfy the assumptions of Section~\ref{subsec:auxiliary-densities}.
We write $Q_{N,h}$ for its joint density and $Q_{k,h}$ for the
$k$-particle marginal, suppressing the dependence on the splitting
radius $\delta$ and, for $k<N$, on $N$. Symmetry of the initial law
and of the dynamics gives exchangeability. The backward and forward
generators of the full modified system are
\begin{equation}\label{op:modified-generator}
 \begin{aligned}
 \mathcal L_{N,\tau}\psi
 =\sum_{i=1}^N\big(\mathcal L_{0,i}\psi+a(\tau)F_i\cdot\nabla_{u_i}\psi\big),\quad
 \mathcal L_{N,\tau}^*H
 =\sum_{i=1}^N\big(\mathcal L_{0,i}^*H-a(\tau)\nabla_{u_i}\cdot(F_iH)\big).
 \end{aligned}
\end{equation}
Here $\mathcal L_{0,i}$ acts on $z_i$ as in \eqref{op:ou-backward},
and $Q_{N,h}$ satisfies $\partial_\tau Q_{N,h}=\mathcal L_{N,\tau}^*Q_{N,h}$.

\medskip\noindent\emph{Gibbs weights and near-field projections.}
For the hierarchy we use the Gibbs weight
$R_{k,\delta,h}=R_{N,k}[\phi_{\delta,h}]$. The full weight $R_{k,h}$
is used in the two-particle estimates below.
Since $0\le\phi_{\delta,h}\le\phi_h$, we obtain from
\eqref{cc:general-reference-order} that
\begin{equation}\label{cc:reference-size}
 R_{k,h}\le R_{k,\delta,h}\le M^{\otimes k}
\end{equation}
and for $k<N$ we have
\begin{equation}\label{cc:reference-marginal-order}
 R_{k+1,\delta,h}
\le R_{k,\delta,h}M(z_{k+1}).
\end{equation}
Taking $\Psi=\phi_{\delta,h}$ in \eqref{cc:general-generator}, we
obtain the internal near-field generator
\begin{equation}\label{op:near-generator}
 \mathcal L_{k,\delta,h}^*H=\sum_{i=1}^k\mathcal L_{0,i}^*H
 -\frac aN\sum_{i=1}^k\nabla_{u_i}\cdot
 \left(\sum_{\substack{j\le k\\j\ne i}}K_{\delta,h}(y_i-y_j)H\right).
\end{equation}
By \eqref{cc:full-reference-sign}, $R_{k,\delta,h}$ is
a supersolution for $\mathcal L_{k,\delta,h}^*$.
For the far field we shall use
\begin{equation}\label{cc:threshold-budget}
 \int_0^\infty a(\tau)^2(1+B(\tau)^2)\,\mathrm{d}\tau
 =\int_0^\infty e^{-5\tau}\big(1+(2+P+\tau)^2\big)\,\mathrm{d}\tau<\infty.
\end{equation}

For $1\le i\le k<N$, with $h$ and $\delta$ fixed, define the near-field
projection operator by
\begin{equation}\label{op:near-projection}
 \mathcal J_{i,k}H(Z_k)=\int K_{\delta,h}(y_i-y_{k+1})
 H(Z_{k+1})\,\mathrm{d}z_{k+1}.
\end{equation}

\begin{lemma}[Uniform weighted bound for the modified marginals]\label{cc:geometric-bound}
For each $p>3$ there exist $R_p\ge1$ and $\delta\in(0,1/4]$,
depending only on $f_0,\sigma,p$ and the fixed cutoffs, such that
\begin{equation}\label{cc:geometric-lp}
 \sup_{\tau\ge0}\int(Q_{k,h})^p
 (R_{k,\delta,h})^{1-p}
 \le R_p^k,
 \qquad 1\le k\le N,\quad 0<h<\delta/4.
\end{equation}
The same $R_p$ applies to every $\delta$ satisfying
\eqref{cc:delta-choice}.
\end{lemma}

\begin{proof}
\emph{Weighted hierarchy.}
We put
\[
 A_{N,k}(\tau)=\int(Q_{k,h})^p(R_{k,\delta,h})^{1-p}.
\]
For fixed $N,h,\delta$ we have
$R_{k,\delta,h}\ge c_{N,h,\delta}M^{\otimes k}$
since $\phi_{\delta,h}$ is bounded.
By \eqref{cc:conditioning-definition} and \eqref{cc:compact-tail},
for $S<\infty$ and $0<\gamma<1/p$ we obtain
\[
 \sup_{0\le\tau\le S}
 (Q_{k,h})^p(R_{k,\delta,h})^{1-p}
 \le C_{N,h,\delta,S,\gamma}(M^{\otimes k})^{1-p\gamma}\in L^1(\R^{6k}).
\]
Thus $A_{N,k}$ is continuous by dominated convergence.

We use $\mathrm{d}Z_{k+1:N}=\prod_{j=k+1}^N\mathrm{d}z_j$,
with the empty product equal to one. For $i\le k$ set
\[
 I_{i,k,h}=\int\Theta_{B(\tau)}(E_{i,\delta}) Q_{N,h}\,\mathrm{d}Z_{k+1:N}.
\]
Since $\|\Theta_{B(\tau)}\|_\infty\le2B(\tau)$, we have
$|I_{i,k,h}|\le 2B(\tau)Q_{k,h}$.
For $k<N$, exchangeability in the last $N-k$ labels gives
\[
 \frac1N\sum_{j=k+1}^N\int
    K_{\delta,h}(y_i-y_j)Q_{N,h}\,\mathrm{d}Z_{k+1:N}
 =\frac{N-k}{N}\mathcal J_{i,k}[Q_{k+1,h}].
\]
For fixed $N,h,\delta$ on any finite time interval, the Gaussian
bounds in \eqref{cc:compact-tail} allow differentiation under the
marginal integral and eliminate boundary terms in the unobserved
coordinates. Integrating the forward equation for
\eqref{cc:modified-system} in the last $N-k$ variables yields
\begin{equation}\label{cc:modified-marginal-flux}
 \partial_\tau Q_{k,h}
 =\mathcal L_{k,\delta,h}^*Q_{k,h}
   -a\sum_{i=1}^k\nabla_{u_i}\cdot
 \left(\frac{N-k}{N}\mathcal J_{i,k}[Q_{k+1,h}]
 +I_{i,k,h}\right),
\end{equation}
where we omit the term at level $k+1$ when $k=N$.

By \eqref{cc:near-regularized-kernel} we have
$|K_{\delta,h}|\le |K|\ind_{B_{2\delta}}$ off the origin.
Applying \eqref{pair:projection} with $r=p$ and using
\eqref{cc:reference-marginal-order}, we find for $k<N$ that
\begin{equation}\label{cc:near-projection}
 \begin{aligned}
 \int\left|\mathcal J_{i,k}[Q_{k+1,h}]\right|^p
 (R_{k,\delta,h})^{1-p}
 &\le C_p\delta^{p-3}\int(Q_{k+1,h})^p
    \big(R_{k,\delta,h}M(z_{k+1})\big)^{1-p}\\
 &\le C_p\delta^{p-3}A_{N,k+1}.
 \end{aligned}
\end{equation}
For brevity let $J=\mathcal J_{i,k}[Q_{k+1,h}]$ if $k<N$
and $J=0$ if $k=N$. For fixed $N,h,\delta,S$ the forces are bounded,
so $\mathcal A_i=a(\frac{N-k}{N}J+I_{i,k,h})$ satisfies
$|\mathcal A_i|\le C_{N,h,\delta,S}Q_{k,h}$ on $[0,S]$. Hence
\[
 \sum_{i=1}^k\int_0^S\!\!\int (Q_{k,h})^{p-2}|\mathcal A_i|^2
 (R_{k,\delta,h})^{1-p}\,\mathrm{d}Z_k\,\mathrm{d}\tau
 \le C_{N,h,\delta,S}\int_0^S A_{N,k}\,\mathrm{d}\tau<\infty.
\]
We may therefore apply \eqref{cc:relative-energy} to
\eqref{cc:modified-marginal-flux}. By Young's inequality we have
\begin{align*}
 (Q_{k,h})^{p-2}|\frac{N-k}{N}J+I_{i,k,h}|^2
 &\le 2(Q_{k,h})^{p-2}|J|^2+8B^2(Q_{k,h})^p\\
 &\le \left(\frac{2(p-2)}p+8B^2\right)(Q_{k,h})^p
 +\frac4p|J|^p.
\end{align*}
Integrating against $(R_{k,\delta,h})^{1-p}$ and using
\eqref{cc:near-projection}, we find that the contribution of each
index $i$ to the right-hand side of \eqref{cc:relative-energy} is
bounded at time $s$ by
\[
 C_p a(s)^2\left((1+B(s)^2) A_{N,k}(s)
+\delta^{p-3}A_{N,k+1}(s)\right).
\]
The coefficient at level $k+1$ is independent of $h$ and tends to
zero with $\delta$. Since \eqref{cc:smoothing-lp} and
\eqref{cc:reference-size} give $A_{N,k}(0)\le A^{(p-1)k}$, we obtain
\[
 A_{N,k}(\tau)\le A^{(p-1)k}
 +k\int_0^\tau\big(d(s)A_{N,k}(s)+\ell(s)A_{N,k+1}(s)\big)\,\mathrm{d}s
\]
with $A_{N,N+1}=A_{N,N+2}=0$. Here we take
$d=C_pa^2(1+B^2)$ and $\ell=C_p\delta^{p-3}a^2$,
where $C_p$ depends only on $p$ and $\sigma$.

\medskip\noindent\emph{Choice of the splitting radius.}
Let $R_0=A^{p-1}$. By \eqref{cc:threshold-budget},
$d_*=\int_0^\infty d(s)\,\mathrm{d}s$ is finite and independent of
$\delta$. Since $p>3$, we choose $0<\delta\le1/4$ so that
\begin{equation}\label{cc:delta-choice}
 R_0e^{d_*}\int_0^\infty\ell(s)\,\mathrm{d}s
 =\frac15 R_0 C_p\delta^{p-3}e^{d_*}\le\frac12,
\end{equation}
where we used \eqref{cc:budgets}.
We now apply Lemma~\ref{cc:comparison} on $[0,S]$ with $D=R_0$,
$C_*=z=1$ and the coefficient of $a\sum_{j=0}^2 Y_{k+j}$ equal to zero.
This gives $\sup_{0\le \tau\le S}A_{N,k}(\tau)\le(2R_0e^{d_*})^k$.
As $S$ is arbitrary, \eqref{cc:geometric-lp} follows with
$R_p=2R_0e^{d_*}$.
Neither $R_0$ nor $d_*$ depends on $\delta$, so this same $R_p$
remains valid when $\delta$ is decreased subject to
\eqref{cc:delta-choice}.
\end{proof}

\section{The two-particle evolution and its projections}\label{pair:sec}

We evolve each pair under its mutual force and use \eqref{pair:app}
to construct a signed approximation $A_k$ to the $k$-particle density.
The terms in which the force and the correction involve the same pair
cancel. We use the mixed estimate \eqref{pair:mixed} for the
two-particle error to bound the remaining terms in \eqref{pair:cross-est}
and the near-field projection in \eqref{pair:flux}. Both estimates enter
the comparison in Section~\ref{marks:section}.

In Sections~\ref{pair:sec}--\ref{app:entropy}, $s$ and $\tau$ denote
self-similar times, with $s\le\tau$ when both occur as endpoints.
We use $t$ for physical time. In estimates for the modified dynamics
we take $N\ge2$, $0<\delta\le1/4$ and
$0<h<\min\{1/(4N),\delta/4\}$. We compare the marginals on $[0,T]$,
where $T=\log(eN)$. In Section~\ref{ent:global} we use the identity
$\int_T^\infty a(s)\,\mathrm{d}s=(2/5)(eN)^{-5/2}$ to extend the flux
bound to all times.
We use $(1+T)^j\le C_{j,\nu}N^\nu$ for $j,\nu>0$. Unless stated otherwise,
$C_\nu$ is independent of $N,h,\delta$ and $k$.

\subsection{A mixed estimate for the two-particle error}

We write $\Gamma_k=g_\tau^{\otimes k}$ and use the full Gibbs weight
$R_{k,h}$ in \eqref{cc:full-reference}.
Let $\mathcal E_k=\{\{i,j\}:1\le i<j\le k\}$ be the set of
unordered pairs. For $e=\{i,j\}\in\mathcal E_k$ we define
\begin{equation}\label{op:pair-interaction}
 J_{e,h}H=K_h(y_i-y_j)\cdot(\nabla_{u_i}-\nabla_{u_j})H.
\end{equation}
This definition is independent of the ordering of $i,j$.
With $\mathcal P_{k,\tau}^*$ as in \eqref{op:prescribed-product}, we set
\begin{equation}\label{op:pair-generator}
 \begin{aligned}
 \mathcal A_{k,\tau}^*H
 &=\mathcal P_{k,\tau}^*H-\frac{a(\tau)}{N}\sum_{e\in\mathcal E_k}J_{e,h}H\\
 &=\sum_{i=1}^k\mathcal L_{0,i}^*H
 -a(\tau)\sum_{i=1}^k\nabla_{u_i}\cdot\left[
 \left(E_{g_\tau}(y_i)+\frac1N\sum_{\substack{j\le k\\j\ne i}}K_h(y_i-y_j)\right)H\right].
 \end{aligned}
\end{equation}
The normalization in \eqref{op:pair-generator} is $1/N$ at every level,
including $k=2$. For fixed $N,h$ the drifts
satisfy the assumptions of Section~\ref{subsec:auxiliary-densities}
by \eqref{eq:local-field-derivatives} and \eqref{cc:regularized-kernel}.

For $k=2$ we introduce the orthogonal change of variables
\[
 (c,d)=\frac{1}{\sqrt2}(z_1+z_2,z_1-z_2).
\]
We write $c=(y_c,u_c)$ and $d=(y,u)$. We put $x=y_1-y_2=\sqrt2 y$ and
$\mathcal G(d)=(|u|^2+\kappa|y|^2)/\sigma$ with $\kappa=3/4$.
Since $\mathcal G(z_1)+\mathcal G(z_2)=\mathcal G(c)+\mathcal G(d)$,
we have $M^{\otimes 2}=M(c)M(d)$.

With $\eta$ as in \eqref{cc:regularized-kernel}, we put
$\omega(x)=\eta(N|x|/2)$ and consider
\[
 \partial_\tau V=\mathcal A_{2,\tau}^* V,\qquad V(0)=\omega\Gamma_2(0).
\]
The operator and the initial density are invariant under exchange of
the two particles, so uniqueness gives symmetry of $V$. The evolution
preserves its initial mass, which is at most one. On $\supp V(0)$
we have $|x|\ge2/N$, hence $N^{-1}\phi_h(x)\le c_3/2$ and
\[
 V(0)\le C\|g_0/M\|_\infty^2R_{2,h}(0).
\]
For fixed $N,h$, we have $R_{2,h}\ge c_{N,h}M^{\otimes 2}$.
Hence \eqref{cc:compact-tail} gives local boundedness of the weighted
norms of $V$. By \eqref{cc:full-reference-sign}, $R_{2,h}$ is a
supersolution for the internal generator. Applying
\eqref{cc:bounded-drift-estimate} with $b_i=a E_{g_\tau}(y_i)$ and
using \eqref{cc:field-budget}, we obtain for $2\le m<\infty$
\begin{equation}\label{pair:high}
 \sup_{\tau\ge0}\|V(\tau)\|_{m,R_{2,h}}
 \le \|V(0)\|_{m,R_{2,h}(0)} e^{(m-1)Q_E/\sigma}\le C_m.
\end{equation}

We set $U=V-\omega\Gamma_2$. Since $\partial_\tau\Gamma_2=\mathcal P_{2,\tau}^*\Gamma_2$
and $\omega$ depends only on $x$, we have $U(0)=0$ and
\begin{equation}\label{pair:eq}
 (\partial_\tau-\mathcal A_{2,\tau}^*)U
 =-\sqrt2 u\cdot\nabla\omega(x)\,\Gamma_2
-\frac{a(\tau)}{N}\omega J_{\{1,2\},h}\Gamma_2=:F_\tau.
\end{equation}
Writing $P_\tau=2a(\tau)\phi_h(x)/(\sigma N)$ and $H_\tau=\mathcal G(d)+P_\tau$,
we obtain $R_{2,h}=M(c)\mu_\tau(d)$ with $\mu_\tau(d)=M(d)e^{-P_\tau}$.
We write $\langle w\rangle_c=\int w(c)M(c)\,\mathrm{d}c$.
For $v=U/R_{2,h}$ and $2\le p<\infty$ we define
\[
 n_\tau(d)=\langle |v(\tau,\cdot,d)|^p\rangle_c^{1/p}.
\]
To estimate both $F_\tau$ and the projection of $U$ against the force,
we use the weight
\[
 W(d)=\frac{|u|^2}{(|y|+N^{-1})(1+|y|)}.
\]

In the source estimate, $W^{-1}$ reduces the radial divergence to
a logarithm. A convex radial function allows us to recover the
corresponding weight $W$ from transport in the relative variable.

\begin{lemma}[Mixed estimate for the pair error]\label{pair:energy-lemma}
For $2\le p<\infty$ and $0<\theta<1$ we have
\begin{equation}\label{pair:mixed}
 \sup_{0\le \tau\le T}\int e^{\theta H_\tau}\mu_\tau n_\tau^2\,\mathrm{d}d
 +\int_0^T\!\int W e^{\theta H_\tau}\mu_\tau n_\tau^2\,\mathrm{d}d\,\mathrm{d}\tau
 \le C_{p,\theta}N^{-2} T^6.
\end{equation}
\end{lemma}

\begin{proof}
\emph{Step 1. The source term.}
Fix $\theta<\rho<\lambda<1$. We use $W$ to estimate the source
and to measure dissipation in the relative variable. Set
$s_\tau(d)=\langle |F_\tau/R_{2,h}|^p\rangle_c^{1/p}$.
On $\supp F_\tau$ we have $|x|\ge2/N$ and $P_\tau\le C$.
The definition of $\omega$ gives
\[
 |\nabla\omega(x)|\le CN\ind_{\{2/N\le |x|\le4/N\}}
 \le CN^{-1}|x|^{-2}.
\]
Let $b_\tau=(|g_\tau|+|\nabla_u g_\tau|)/M$. At fixed $d$ we have
$M(c)\le C e^{\mathcal G(d)}M(z_i)$ for $i=1,2$. Changing variables
from $c$ to $z_i=(c\pm d)/\sqrt2$ and using \eqref{cc:mean-field-lp}
and Lemma~\ref{res19:reg}, we obtain for $m\ge2p$
\[
 \langle b_\tau(z_i)^{2p}\rangle_c^{1/(2p)}
 \le \langle b_\tau(z_i)^m\rangle_c^{1/m}
 \le C_m e^{\mathcal G(d)/m}.
\]
On the support of $F_\tau$, division by $R_{2,h}=M(z_1)M(z_2)e^{-P_\tau}$
introduces a bounded factor $e^{P_\tau}$. It follows that
\begin{align*}
 |F_\tau/R_{2,h}|
 &\le Ce^{P_\tau}\Big(|u|\,|\nabla\omega(x)|
+\frac{a}N\omega(x)|K_h(x)|\Big)b_\tau(z_1)b_\tau(z_2)\\
 &\le \frac C N\ind_{\{|x|\ge2/N\}}|x|^{-2}(1+|u|)b_\tau(z_1)b_\tau(z_2).
\end{align*}
H\"older's inequality in the center variable gives
\[
 \langle |b_\tau(z_1)b_\tau(z_2)|^p\rangle_c^{1/p}
 \le\prod_{i=1}^2\langle |b_\tau(z_i)|^{2p}\rangle_c^{1/(2p)}.
\]
Consequently,
\[
 s_\tau(d)\le C_mN^{-1}\ind_{\{|x|\ge2/N\}}
 |x|^{-2}(1+|u|)e^{2\mathcal G(d)/m}.
\]
Choose $m\ge2p$ so large that $4/m<1-\lambda$. The factor
$e^{\lambda H_\tau}\mu_\tau$ then absorbs the exponential growth
of $s_\tau^2$. Since $|u|^{-2}$ is locally integrable in three
dimensions and $r+N^{-1}\le 2r$ for $r\ge\sqrt2/N$, there exists
$c_0>0$ such that
\begin{equation}\label{pair:dual}
 \begin{aligned}
 \int e^{\lambda H_\tau}\mu_\tau\,\frac{s_\tau^2}{W}\,\mathrm{d}d
 &\le CN^{-2}
 \int_{\sqrt2/N}^\infty
 e^{-c_0 r^2}\frac{(r+N^{-1})(1+r)}{r^2}\,\mathrm{d}r\\
 &\quad\times\int_{\R^3}e^{-c_0|u|^2}\frac{(1+|u|)^2}{|u|^2}\,\mathrm{d}u\\
 &\le CN^{-2}(1+\log N)=CN^{-2} T.
 \end{aligned}
\end{equation}

\medskip\noindent\emph{Step 2. A weight for the relative motion.}
Omitting the prescribed field, the backward generator in $(c,d)$ is
$\mathcal L_c+\mathcal L_d$, with
\begin{equation}\label{op:relative-generators}
 \begin{aligned}
 \mathcal L_c\psi
 &=u_c\cdot\nabla_{y_c}\psi-(2u_c+\kappa y_c)\cdot\nabla_{u_c}\psi +\sigma\Delta_{u_c}\psi,\\
 \mathcal L_d\psi
 &=u\cdot\nabla_y\psi+(-2u-\kappa y+\frac{\sqrt2 a}{N} K_h(x))\cdot\nabla_u\psi
 +\sigma\Delta_u\psi.
 \end{aligned}
\end{equation}
Their forward operators are $\mathcal L_c^*=\mathcal L_0^*$ acting
in $c$ and
\[
 \mathcal L_d^*H=-u\cdot\nabla_y H
 +\nabla_u\cdot\big[(2u+\kappa y-\frac{\sqrt2 a}{N} K_h(x))H\big]
   +\sigma\Delta_uH.
\]
By \eqref{cc:general-generator} and the Gibbs identity in
Section~\ref{subsec:gibbs-projections}, we have
$\mathcal L_c^*M=0$ and $\mathcal L_d^*\mu_\tau=0$ at each fixed time.
Also, $\partial_\tau\mu_\tau=\tfrac52P_\tau\mu_\tau$.

We take $\ell(y)=l(|y|)$ with $l(0)=l'(0)=0$ and
\[
 l''(r)=\frac1{T(r+N^{-1})(1+r)}.
\]
The normalization by $T$ keeps $\nabla\ell$ uniformly bounded.
Since $l''$ is decreasing, we have $l'(r)/r\ge l''(r)$ for $r>0$.
Moreover, $\ell\in C^2(\R^3)$ and
\[
 0\le l'(r)\le\frac1T\left(\int_0^1\frac{\mathrm{d}s}{s+N^{-1}}
 +\int_1^\infty\frac{\mathrm{d}s}{s^2}\right)\le C.
\]
For $y\ne0$, the Hessian has radial eigenvalue $l''(|y|)$ and
tangential eigenvalue $l'(|y|)/|y|$. Both are bounded below by
$l''(|y|)$, and the same inequality extends to $y=0$ by continuity.
Consequently we have
\[
 u^{\mathsf T}\nabla^2\ell(y)u\ge l''(|y|)|u|^2=W(d)/T.
\]
For $w=y-\nabla\ell$ and $\xi>0$ we define
\[
 B_{\mathrm{rel}}=\exp\left[\rho\left(H_\tau+\frac{\xi}{\sigma}u\cdot w\right)\right].
\]
Since $|\nabla\ell|\le C$, we have $|u\cdot w|/\sigma\le C(1+\mathcal G(d))$.
As $\mathcal G(d)\le H_\tau$, we can choose $\xi>0$ so that the coefficient
of $H_\tau$ in the resulting lower and upper bounds for $\log B_{\mathrm{rel}}$ lies
between $\theta$ and $\lambda$. Thus
\begin{equation}\label{pair:weights}
 c_0 e^{\theta H_\tau}\le B_{\mathrm{rel}}\le C e^{\lambda H_\tau}.
\end{equation}
Differentiating in $u$, we obtain
\[
 |\nabla_u B_{\mathrm{rel}}|=\frac{\rho}{\sigma}B_{\mathrm{rel}}|2u+\xi w|
 \le C B_{\mathrm{rel}}(1+\sqrt{H_\tau}).
\]
As $\nabla_y P_\tau=-(2\sqrt2 a/(\sigma N))K_h(x)$, we get
\[
 (\partial_\tau+\mathcal L_d)H_\tau=6-\frac4\sigma |u|^2-\frac52P_\tau.
\]
Hence
\begin{align*}
 \frac{(\partial_\tau+\mathcal L_d)B_{\mathrm{rel}}}{\rho B_{\mathrm{rel}}}
 &=6-\frac4\sigma|u|^2-\frac52P_\tau+\frac{\rho}{\sigma}|2u+\xi w|^2\\
 &\quad+\frac{\xi}{\sigma}
 \left(|u|^2-u^{\mathsf T}\nabla^2\ell\,u
 +w\cdot(-2u-\kappa y+\frac{\sqrt2 a}{N}K_h(x))\right).
\end{align*}
Since $l'\ge0$ and $x=\sqrt2y$, \eqref{cc:regularized-kernel} gives
$K_h(x)\cdot\nabla\ell(y)\ge0$. Also, $K_h$ vanishes on $B_h$ and
$\phi_h(x)\ge c_3/\max\{|x|,2h\}$. For $|x|\ge h$ we therefore have
$x\cdot K_h(x)\le c_3/|x|\le2\phi_h(x)$. It follows that
\[
 \frac{\sqrt2\xi a}{\sigma N}w\cdot K_h(x)
 \le\frac{\xi a}{\sigma N}x\cdot K_h(x)\le \xi P_\tau.
\]
The contribution of the square to the coefficient of $|u|^2$ combines
with $-4/\sigma$ to give $-4(1-\rho)/\sigma$. The mixed terms sum to
$\xi(4\rho-2)u\cdot w/\sigma$.
The bound $|\nabla\ell|\le C$ yields
\begin{align*}
 -\kappa w\cdot y&=-\kappa|y|^2+\kappa\nabla\ell\cdot y
\le-\tfrac34\kappa|y|^2+C,\\
 (4\rho-2)u\cdot w&\le\tfrac14\kappa|y|^2+C_\rho(1+|u|^2),\qquad
 |w|^2\le C(1+|y|^2).
\end{align*}
Combining these estimates with the bound on the force contribution
and $u^{\mathsf T}\nabla^2\ell\,u\ge W/T$, we get
\begin{align*}
 \frac{(\partial_\tau+\mathcal L_d)B_{\mathrm{rel}}}{\rho B_{\mathrm{rel}}}
 \le C-\left(\frac{4(1-\rho)}{\sigma}-C\xi\right)|u|^2
 -\xi\left(\frac{\kappa}{2\sigma}-C\xi\right)|y|^2-\left(\frac52-\xi\right)P_\tau-\frac{\xi W}{\sigma T}.
\end{align*}
Decrease $\xi$ so that the coefficients of $|u|^2$, $|y|^2$ and
$P_\tau$ are strictly negative, retaining \eqref{pair:weights}.
For some $c>0$ the right-hand side is at most
$C-cH_\tau-cW/T$. Since $B_{\mathrm{rel}}(C-cH_\tau/2)$ is bounded above uniformly
by \eqref{pair:weights}, we obtain
\begin{equation}\label{pair:lyapunov}
 (\partial_\tau+\mathcal L_d)B_{\mathrm{rel}}\le C-c_0 B_{\mathrm{rel}}(H_\tau+W/T)
\end{equation}
for some $c_0>0$.

\medskip\noindent\emph{Step 3. The mixed energy inequality.}
We put $\Phi=T+B_{\mathrm{rel}}$ and $\mathcal E(\tau)=\int\Phi\mu_\tau n_\tau^2\,\mathrm{d}d$.
The constant $T$ ensures that the positive constant in
\eqref{pair:lyapunov} contributes only a multiple of $T^{-1}\mathcal E$.
In the coordinates $(c,d)$ the field becomes
\[
 b=(b_c,b_d)=\frac{1}{\sqrt2}\big(E_{g_\tau}(y_1)+E_{g_\tau}(y_2),E_{g_\tau}(y_1)-E_{g_\tau}(y_2)\big).
\]
By \eqref{cc:absolute-field-bound}, $\|b\|_\infty\le C$.
Conjugating the forward operators associated with
\eqref{op:relative-generators} by their respective invariant densities
gives
\begin{equation}\label{op:conjugated-generators}
 \begin{aligned}
 \widehat{\mathcal L}_c w
 &=M^{-1}\mathcal L_c^*(Mw)\\
 &=-u_c\cdot\nabla_{y_c}w+(-2u_c+\kappa y_c)\cdot\nabla_{u_c}w
 +\sigma\Delta_{u_c}w,\\
 \widehat{\mathcal L}_d w
 &=\mu_\tau^{-1}\mathcal L_d^*(\mu_\tau w)\\
 &=-u\cdot\nabla_yw+\left(-2u+\kappa y-\frac{\sqrt2 a}{N} K_h(x)\right)\cdot\nabla_uw
 +\sigma\Delta_uw.
 \end{aligned}
\end{equation}
The zeroth-order terms vanish by $\mathcal L_c^*M=\mathcal L_d^*\mu_\tau=0$.
For the six velocity variables we set
$\nabla_*=(\nabla_{u_c},\nabla_u)$ and
$\nabla_*\cdot(b_c,b_d)=\nabla_{u_c}\cdot b_c+\nabla_u\cdot b_d$.
Using \eqref{pair:eq} and \eqref{op:conjugated-generators}, we find
\[
 \partial_\tau v=(\widehat{\mathcal L}_c+\widehat{\mathcal L}_d)v
 -\tfrac52P_\tau v-\frac a{R_{2,h}}\nabla_*\cdot(R_{2,h} b v)
 +\frac{F_\tau}{R_{2,h}}.
\]
For fixed $N,h,T$, $P_\tau$ is bounded. Applying \eqref{cc:compact-tail}
to $V$ and $g_\tau$ and using the equation for $v$, we obtain for each
$\zeta>0$
\[
 |\partial_\tau v|+\sum_{|\alpha|\le2}|\partial^\alpha_{c,d}v|
 \le C_{\zeta,N,h,T}\,e^{\zeta(\mathcal G(c)+\mathcal G(d))}.
\]
For $0<\epsilon\le1$ set $r_\epsilon=(\epsilon^p+\langle|v|^p\rangle_c)^{1/p}$
and $\mathcal F(v)=\tfrac12(r_\epsilon^2-\epsilon^2)$. At fixed
$\epsilon$, negative powers of $r_\epsilon$ are bounded. Choose
$\zeta>0$ so that $2p\zeta<1-\lambda$. By \eqref{pair:weights}, the
Gaussian weights then absorb the products arising in the first two
derivatives of $\mathcal F(v)$, even after multiplication by $B_{\mathrm{rel}}$ and
polynomial factors. This justifies differentiation under the center
integral and integration by parts with cutoffs at infinity. We have
$\mathcal F'(v)[w]=\langle Aw\rangle_c$ with $A=r_\epsilon^{2-p}|v|^{p-2}v$.
Writing $D(w)=r_\epsilon^{2-p}\langle |v|^{p-2}|w|^2\rangle_c$
and taking $|v|^{p-2}=1$ for $p=2$, we get
\[
 \mathcal F''(v)[w,w]=(p-1)D(w)-(p-2)r_\epsilon^{-2}\langle Aw\rangle_c^2
 \ge D(w)
\]
by Cauchy--Schwarz. Indeed,
\[
 \langle Aw\rangle_c^2
 \le r_\epsilon^{2-p}\langle|v|^p\rangle_c D(w)
 \le r_\epsilon^2D(w).
\]
Since $\mathcal F$ is convex and $\mathcal F(0)=0$, we have
\[
 (\partial_\tau\mu_\tau)\bigl(\mathcal F(v)-\langle Av\rangle_c\bigr)
 =\tfrac52P_\tau\mu_\tau\bigl(\mathcal F(v)-\langle Av\rangle_c\bigr)\le0.
\]
Integrating the identity for $\widehat{\mathcal L}_c|v|^p$ against $M$
and using invariance, we find
\[
 \langle A\widehat{\mathcal L}_c v\rangle_c
 =-\sigma(p-1)D(\nabla_{u_c}v).
\]
In the relative variable we use the chain rule to obtain
\begin{align*}
 \langle A\widehat{\mathcal L}_d v\rangle_c
 &=\widehat{\mathcal L}_d\mathcal F(v)
 -\sigma\sum_{\ell=1}^3
 \mathcal F''(v)[\partial_{u^{(\ell)}}v,\partial_{u^{(\ell)}}v]\\
 &\le \widehat{\mathcal L}_d\mathcal F(v)-\sigma D(\nabla_u v),
\end{align*}
where $u^{(\ell)}$ denotes the $\ell$th component of $u$.
Moreover,
$\langle |A|^{p/(p-1)}\rangle_c^{1-1/p}=r_\epsilon^{2-p}n_\tau^{p-1}\le n_\tau$.
For compactly supported $C^2$ functions $f$ of the relative variable,
and hence for $f=\mathcal F(v)$ by the cutoff argument above,
duality gives
\[
 \int\Phi\mu_\tau\widehat{\mathcal L}_d f\,\mathrm{d}d
 =\int\Phi\mathcal L_d^*(\mu_\tau f)\,\mathrm{d}d
 =\int\mu_\tau f\mathcal L_d\Phi\,\mathrm{d}d.
\]
In the derivative of $\int\Phi\mu_\tau\mathcal F(v)$ the terms
containing derivatives of $\Phi$ thus combine to give
$\int\mu_\tau\mathcal F(v)(\partial_\tau+\mathcal L_d)\Phi$.
The two terms involving $\partial_\tau\mu_\tau$ sum to
\[
 \int\Phi(\partial_\tau\mu_\tau)
 \big(\mathcal F(v)-\langle Av\rangle_c\big)\,\mathrm{d}d\le0.
\]
For the prescribed field, integration by parts against $\Phi A$ gives
$a\int\mu_\tau\langle v b\cdot\nabla_*(\Phi A)\rangle_c$.
Applying H\"older's inequality to the source and summing $D$ over
the six velocity derivatives, we obtain
\begin{align*}
 \frac{\mathrm d}{\mathrm{d}\tau}\int\Phi\mu_\tau\mathcal F(v)\,\mathrm{d}d
 +\sigma\int\Phi\mu_\tau D(\nabla_*v)\,\mathrm{d}d
 &\le \int\mu_\tau\mathcal F(v)(\partial_\tau+\mathcal L_d)\Phi\,\mathrm{d}d\\
 &\quad+a\int\mu_\tau\langle v b\cdot\nabla_*(\Phi A)\rangle_c\,\mathrm{d}d
+\int\Phi\mu_\tau n_\tau s_\tau\,\mathrm{d}d.
\end{align*}

\medskip\noindent\emph{Step 4. The field term and the regularization limit.}
To estimate the field term, we differentiate
$A=r_\epsilon^{2-p}|v|^{p-2}v$. For any of the six velocity derivatives
$\partial$ we have
\[
 \partial A=(p-1)r_\epsilon^{2-p}|v|^{p-2}\partial v
+(2-p)r_\epsilon^{1-p}|v|^{p-2}v\,\partial r_\epsilon.
\]
Here $\partial r_\epsilon=0$ for derivatives in $u_c$, and for derivatives
in $u$ we have
$|\nabla_u r_\epsilon|^2=r_\epsilon^{-2}|\langle A\nabla_u v\rangle_c|^2
\le D(\nabla_u v)$. Applying Cauchy--Schwarz in $c$ and using
$\langle|v|^p\rangle_c\le r_\epsilon^p$, we obtain
\[
 \langle |v|\,|\nabla_* A|\rangle_c
 \le (p-1)r_\epsilon D(\nabla_*v)^{1/2}+(p-2)r_\epsilon|\nabla_u r_\epsilon|
 \le C_p r_\epsilon D(\nabla_*v)^{1/2}.
\]
By Young's inequality and $\langle |vA|\rangle_c\le r_\epsilon^2$ we get
\[
 a\langle v b\cdot\nabla_*(\Phi A)\rangle_c
 \le \frac{\sigma}2\Phi D(\nabla_*v)
+\big(C_p a^2\Phi+a\|b\|_\infty|\nabla_u\Phi|\big)r_\epsilon^2.
\]
Using \eqref{pair:weights} and $a\le1$, we estimate the last coefficient by
\[
 C_p a^2\Phi+C a B_{\mathrm{rel}}(1+\sqrt{H_\tau})
 \le \tfrac{c_0}4 B_{\mathrm{rel}} H_\tau+C_p a\Phi,
\]
where $c_0$ is as in \eqref{pair:lyapunov}.

To pass to the limit in the regularized functional, write
$h_\epsilon=2\mathcal F(v)=r_\epsilon^2-\epsilon^2$ and
$\mathcal E_\epsilon(\tau)=\int\Phi\mu_\tau h_\epsilon\,\mathrm{d}d$.
Since $p\ge2$, subadditivity of $x^{2/p}$ gives $0\le h_\epsilon\le n_\tau^2$.
Multiplying the differential inequality by two and using
\eqref{pair:lyapunov}, $\Phi\ge T$ and $r_\epsilon^2=h_\epsilon+\epsilon^2$, we obtain
\begin{align*}
 \mathcal E_\epsilon'(\tau)
 &+\frac{c_0}{2}\int B_{\mathrm{rel}} H_\tau\mu_\tau h_\epsilon\,\mathrm{d}d
 +\frac{c_0}{T}\int B_{\mathrm{rel}} W\mu_\tau h_\epsilon\,\mathrm{d}d\\
 &\le C_p(T^{-1}+a)\mathcal E_\epsilon(\tau)
 +2\int\Phi\mu_\tau n_\tau s_\tau\,\mathrm{d}d
 +C_p\epsilon^2\int(B_{\mathrm{rel}}H_\tau+a\Phi)\mu_\tau\,\mathrm{d}d.
\end{align*}
The last integral is at most $C(1+T)$ by \eqref{pair:weights} and
$\mu_\tau=C_\sigma e^{-H_\tau}$. Indeed, for $H_\tau\ge\mathcal G(d)$,
\[
 (1+H_\tau)e^{-(1-\lambda)H_\tau}
 \le C_\lambda e^{-(1-\lambda)\mathcal G(d)/2}.
\]
We integrate over a time interval before passing to the limit
$\epsilon\downarrow0$. For fixed $N,h,T$, we have
$W\le N|u|^2$, $0\le h_\epsilon\le n_\tau^2$ and, by the bound on
$v$ above, $n_\tau^2\le C_{\zeta,N,h,T}e^{2\zeta\mathcal G(d)}$
provided $p\zeta<1$. Taking also $2\zeta<1-\lambda$ gives an
integrable majorant independent of $\epsilon$. Since
$h_\epsilon\to n_\tau^2$, dominated convergence yields the
integrated form of
\[
 \mathcal E'(\tau)+\frac{c_0}{T}\int B_{\mathrm{rel}}W\mu_\tau n_\tau^2\,\mathrm{d}d
 \le C_p(T^{-1}+a)\mathcal E(\tau)+2\int \Phi \mu_\tau n_\tau s_\tau\,\mathrm{d}d.
\]
\medskip\noindent\emph{Step 5. The source term and Gronwall's inequality.}
Since $\Phi=T+B_{\mathrm{rel}}$ and $T\ge1$, \eqref{pair:weights} gives
\[
 \frac{\Phi^2}{B_{\mathrm{rel}}}=\frac{T^2}{B_{\mathrm{rel}}}+2T+B_{\mathrm{rel}}\le CT^2e^{\lambda H_\tau}.
\]
Young's inequality with the weight $B_{\mathrm{rel}}W/T$, followed by
\eqref{pair:dual}, yields
\begin{align*}
 2\int \Phi \mu_\tau n_\tau s_\tau\,\mathrm{d}d
 &\le \frac{c_0}{2T}\int B_{\mathrm{rel}}W\mu_\tau n_\tau^2\,\mathrm{d}d
    +C T\int \frac{\Phi^2}{B_{\mathrm{rel}}}\mu_\tau\frac{s_\tau^2}{W}\,\mathrm{d}d\\
 &\le \frac{c_0}{2T}\int B_{\mathrm{rel}}W\mu_\tau n_\tau^2\,\mathrm{d}d+CN^{-2} T^4.
\end{align*}
We have $\mathcal E(0)=0$. Since
$\int_0^T(T^{-1}+a)\,\mathrm{d}\tau\le 1+2/5$, Gronwall's inequality first
gives $\sup_{\tau\le T}\mathcal E(\tau)\le CN^{-2}T^5$, with a constant
independent of $T$. Integrating the same inequality, retaining the
term with $B_{\mathrm{rel}}W$, now yields
\[
 \sup_{\tau\le T}\mathcal E(\tau)
 +\frac{c_0}{2T}\int_0^T\!\int B_{\mathrm{rel}}W\mu_\tau n_\tau^2\,\mathrm{d}d\,\mathrm{d}\tau
 \le CN^{-2}T^5.
\]
Since $\Phi\ge B_{\mathrm{rel}}\ge c_0e^{\theta H_\tau}$, the supremum term is bounded
by $CN^{-2}T^5$ and the time integral with $W$ by $CN^{-2}T^6$.
This proves \eqref{pair:mixed}, using $T\ge1$.
\end{proof}

\subsection{Error terms involving distinct pairs}

Fix a level $k$. All pair sums and products below are over
$\mathcal E_k$. For $e=\{i,j\}$ define
$\chi_e=\eta(N|y_i-y_j|/k)$ and let $V_e$ and $\Gamma_e$ denote
$V$ and $\Gamma_2$ evaluated at $Z_e=(z_i,z_j)$. The cutoff $\chi_e$
depends on $k$, whereas $V_e$ is the same two-particle solution at
every level. Set $D_e=V_e-\chi_e\Gamma_e$ and
$\Gamma_{-e}=\prod_{l\notin e}g_\tau(z_l)$. Our signed approximation is
\begin{equation}\label{pair:app}
 A_k=\Gamma_k\prod_f\chi_f+
\sum_e D_e\Gamma_{-e}\prod_{f\ne e}\chi_f.
\end{equation}
In particular, $A_1=g_\tau$ and $A_2=V$.

For $e\ne f$ we put $P_{ef}=D_e\Gamma_{-e}\prod_{l\ne e,f}\chi_l$.
We order the labels of $f=\{i,j\}$ and write
$L_f=(u_i-u_j)\cdot\nabla\chi_f$, where the gradient acts on $y_i-y_j$.
For $f=\{i,j\}$ with $i<j$ we set
\[
 S_{ef}=L_fP_{ef},\qquad J_{ef}=\frac aN\chi_f K_h(y_i-y_j)P_{ef}.
\]
For $1\le m\le k$ we define the source and fluxes by
\begin{equation}\label{op:pair-fluxes}
 \begin{aligned}
 S_k=\sum_{\substack{e,f\in\mathcal E_k\\e\ne f}}S_{ef},\qquad
 J_{m,k}=\sum_{1\le i<j\le k}
 \sum_{\substack{e\in\mathcal E_k\\e\ne\{i,j\}}}
   (\delta_{mi}-\delta_{mj})J_{e,\{i,j\}}.
 \end{aligned}
\end{equation}
Here $\delta_{mi}$ is the Kronecker delta. The sums in \eqref{op:pair-fluxes} vanish for $k=1,2$.

\begin{lemma}\label{pair:cross-lemma}
For every $2\le m<\infty$ the approximation \eqref{pair:app} satisfies
\begin{equation}\label{pair:ahigh}
 \sup_{\tau\le T}\|A_k(\tau)\|_{m,R_{k,h}}\le C_m^k.
\end{equation}
Moreover, we have
\begin{equation}\label{pair:cross}
 (\partial_\tau-\mathcal A_{k,\tau}^*)A_k
 =S_k+\sum_{i=1}^k\nabla_{u_i}\cdot J_{i,k}.
\end{equation}
For $F=S_k$ or $F=J_{i,k}$ and any $\xi>0$ we have
\begin{equation}\label{pair:cross-est}
 \sup_{\tau\le T}\|F(\tau)\|_{2,R_{k,h}}^2\le C_\xi^k N^{-3+\xi}.
\end{equation}
For interpolation we also use the bound
\begin{equation}\label{pair:cross-four}
 \sup_{\tau\le T}\|F(\tau)\|_{4,R_{k,h}}\le C^k N.
\end{equation}
\end{lemma}

\begin{proof}
For $e=\{i,j\}$ we write $R_{e,h}=R_{2,h}(z_i,z_j)$ and put
$W_e=R_{e,h}\prod_{l\notin e}M(z_l)$. For $f=\{i,j\}$ we have
$N^{-1}\phi_h(y_i-y_j)\le c_3/k$ on $\supp\chi_f$. Consequently,
by \eqref{cc:general-reference} we get
\[
 R_{k,h}\ge\exp\left(-\frac{2a c_3}{\sigma k}\binom{k}{2}\right) W_e
 \ge e^{-Ck}W_e\quad\text{on }\supp\prod_{f\ne e}\chi_f.
\]
Similarly, $R_{k,h}\ge e^{-Ck}M^{\otimes k}$ on $\supp\prod_f\chi_f$
and $R_{e,h}\ge c M(z_i)M(z_j)$ on $\supp\chi_e$ for $e=\{i,j\}$.
Thus \eqref{pair:high} and \eqref{cc:mean-field-lp} imply
$\|D_e\|_{m,R_{e,h}}\le C_m$. By \eqref{pair:app} we obtain
\begin{align*}
 \|A_k\|_{m,R_{k,h}}
 \le e^{Ck}\left(\|g_\tau\|_{m,M}^k+\sum_e\|D_e\|_{m,R_{e,h}}
\|g_\tau\|_{m,M}^{k-2}\right)
 \le C_m^k,
\end{align*}
which proves \eqref{pair:ahigh}.

\medskip\noindent\emph{Cancellation of the same-pair terms.}
Expanding $D_e$ in \eqref{pair:app}, we have
\[
 A_k=\sum_e V_e\Gamma_{-e}\prod_{l\ne e}\chi_l
 -\big(\tbinom{k}{2}-1\big)\Gamma_k\prod_l\chi_l.
\]
Since $V_e$ includes the interaction on $e$ and the remaining labels
evolve independently, we have
\[
 (\partial_\tau-\mathcal A_{k,\tau}^*)(V_e\Gamma_{-e})
 =\frac aN\sum_{f\ne e}J_{f,h}(V_e\Gamma_{-e}).
\]
The operator $J_{f,h}$ in \eqref{op:pair-interaction} commutes with
each spatial cutoff, and $\sum_l u_l\cdot\nabla_{y_l}\chi_f=L_f$.
For any product $\chi$ of these cutoffs and smooth density $H$ we have
\[
 (\partial_\tau-\mathcal A_{k,\tau}^*)(\chi H)
 =\chi(\partial_\tau-\mathcal A_{k,\tau}^*)H
+H\sum_{i=1}^k u_i\cdot\nabla_{y_i}\chi.
\]
The velocity diffusion gives no derivative of $\chi$. Since
$(\partial_\tau-\mathcal A_{k,\tau}^*)\Gamma_k=(a/N)\sum_f J_{f,h}\Gamma_k$,
the contributions at a fixed edge $f$ in the expanded $A_k$ are
$L_f T_f+(a/N)\chi_f J_{f,h}T_f$, where
\[
 T_f=\sum_{e\ne f}V_e\Gamma_{-e}\prod_{l\ne e,f}\chi_l
 -\big(\tbinom{k}{2}-1\big)\Gamma_k\prod_{l\ne f}\chi_l.
\]
The term with $e=f$ is absent because the evolution of $V_f$
already includes the force on $f$ and the product multiplying
$V_f$ omits $\chi_f$. The sum in $T_f$ has $\binom{k}{2}-1$ terms.
Subtracting one copy of the product term from each and using
$V_e\Gamma_{-e}-\chi_e\Gamma_k=D_e\Gamma_{-e}$ gives
\begin{align*}
 (\partial_\tau-\mathcal A_{k,\tau}^*)A_k
 &=\sum_f\sum_{e\ne f}\big(L_f P_{ef}+\frac aN\chi_f J_{f,h}P_{ef}\big)\\
 &=\sum_{f=\{i,j\}}\sum_{e\ne f}
 \big(S_{ef}+(\nabla_{u_i}-\nabla_{u_j})\cdot J_{ef}\big)\\
 &=S_k+\sum_{i=1}^k\nabla_{u_i}\cdot J_{i,k}.
\end{align*}

\medskip\noindent\emph{Bounds on the remaining terms.}
We first estimate the error on one pair. For
$e=\{i,j\}$ and $B_e=1+|u_i|^2+|u_j|^2$ we have
\begin{equation}\label{pair:edge}
 \int B_e |D_e|^2R_{e,h}^{-1}\,\mathrm{d}Z_e
 \le C\big(N^{-2}T^6+\left(\frac{k}{N}\right)^3\big).
\end{equation}
We write $D_e=U_e+(\omega-\chi_e)\Gamma_e$ with
$\omega=\omega(y_i-y_j)$. In the coordinates $(c,d)$ of the pair $e$,
$R_{e,h}=M(c)\mu_\tau(d)$ and $B_e=1+|u_c|^2+|u|^2$.
By H\"older's inequality in $c$ and \eqref{pair:mixed} with $p=4$
and $\theta=1/2$, we obtain
\begin{align*}
 \int B_e |U_e|^2R_{e,h}^{-1}\,\mathrm{d}Z_e
 &\le \int \langle B_e^2\rangle_c^{1/2}\mu_\tau n_\tau^2\,\mathrm{d}d\\
 &\le C\int (1+|u|^2)\mu_\tau n_\tau^2\,\mathrm{d}d
 \le CN^{-2}T^6.
\end{align*}
On $\supp(\omega-\chi_e)$ we have
$2/N\le |y_i-y_j|\le 2k/N$ for $k\ge2$, hence
$R_{e,h}\ge c M(z_i)M(z_j)$. By \eqref{res19:pointwise} with
$\eta=1/4$ we get
\[
 \int B_e|\omega-\chi_e|^2\Gamma_e^2R_{e,h}^{-1}\,\mathrm{d}Z_e
 \le C\int_{|y_i-y_j|\le2k/N}e^{-c|Z_e|^2}\,\mathrm{d}Z_e
 \le C\left(\frac{k}{N}\right)^3.
\]
This proves \eqref{pair:edge}.

Fix $e\ne f$ and choose $j\in f\setminus e$. Write $f=\{i,j\}$,
$\ell=k/N$ and $x=y_i-y_j$. Reversing the order of the two labels
leaves $L_f$ and $|J_{ef}|$ unchanged. Since $\nabla\chi_f$ is supported on
$\ell\le |x|\le2\ell$, the bound $R_{k,h}\ge e^{-Ck}W_e$ holds
on the supports of $S_{ef}$ and $J_{ef}$. By $N^{-1}\le\ell$ we have
\[
 |\nabla\chi_f|+\frac1N\chi_f|K_h(x)|
 \le \frac C\ell\ind_{\{\ell\le |x|\le2\ell\}}
+\frac{c_3}{N|x|^2}\ind_{\{|x|\ge\ell\}}
 \le \frac{C\ell}{(|x|+\ell)^2}=:B_\ell(x).
\]
By \eqref{res19:pointwise}, $(1+|u_j|^2)g_\tau(z_j)^2/M(z_j)\le Ce^{-c|z_j|^2}$.
Using $a\le1$ and integrating in $z_j$, we find
\begin{align*}
 \int \bigl(|L_f|^2+N^{-2}a^2\chi_f^2|K_h(x)|^2\bigr)
 \frac{g_\tau(z_j)^2}{M(z_j)}\,\mathrm{d}z_j
 &\le C(1+|u_i|^2)\int_{\R^3}B_\ell(x)^2\,\mathrm{d}x\\
 &\le C\ell(1+|u_i|^2),
\end{align*}
where the last inequality follows from
\[
 \int_{\R^3}B_\ell(x)^2\,\mathrm{d}x
 \le C\ell^2\int_0^\infty\frac{r^2}{(r+\ell)^4}\,\mathrm{d}r
 =C\ell\int_0^\infty\frac{s^2}{(1+s)^4}\,\mathrm{d}s\le C\ell.
\]
In the $k$-particle norm, comparison of the weights on the
supports of $S_{ef}$ and $J_{ef}$ gives
\begin{align*}
 \|S_{ef}\|_{2,R_{k,h}}^2+\|J_{ef}\|_{2,R_{k,h}}^2\le e^{Ck}\int\left(|L_f|^2+\frac{a^2}{N^2}\chi_f^2|K_h|^2\right)
\frac{|D_e|^2}{R_{e,h}}
\prod_{l\notin e}\frac{g_\tau(z_l)^2}{M(z_l)}\,\mathrm{d}Z_k.
\end{align*}
Since $j\notin e$, neither $D_e$ nor $R_{e,h}$ depends on $z_j$.
Integrating first in $z_j$ thus gives the factor
$C\ell(1+|u_i|^2)$. If $i\in e$, the velocity factor is bounded by
$B_e$ in \eqref{pair:edge}. If $i\notin e$, it is integrable against
$g_\tau(z_i)^2/M(z_i)$ by \eqref{res19:pointwise}. In either case,
\eqref{cc:mean-field-lp} controls the remaining factors, so that
\[
 \|S_{ef}\|_{2,R_{k,h}}^2+\|J_{ef}\|_{2,R_{k,h}}^2
 \le C^k\ell\big(N^{-2}T^6+\ell^3\big)\le C_\xi^k N^{-3+\xi}.
\]
Finally, by $B_\ell\le CN$, $W_e\le M^{\otimes k}$ and H\"older's inequality we get
\begin{align*}
 \|S_{ef}\|_{4,R_{k,h}}+\|J_{ef}\|_{4,R_{k,h}}
 &\le C^kN\|1+|u_i|+|u_j|\|_{L^8(W_e\,\mathrm{d}Z_k)}\times\|D_e\|_{8,R_{e,h}}\|g_\tau\|_{8,M}^{k-2}\\
 &\le C_1^k N.
\end{align*}
There are at most $\binom{k}{2}^2\le k^4$ ordered pairs. By the triangle
inequality the squared $L^2$ norm of their sum is at most $k^8$ times
the largest squared norm of a summand. In the $L^4$ estimate only the
factor $k^4$ is needed. Both factors are absorbed into $C_\xi^k$ and
$C^k$, respectively, since $k^m\le2^{mk}$ for each fixed $m\ge0$.
This proves \eqref{pair:cross-est} and \eqref{pair:cross-four}.
\end{proof}

\subsection{Projection against the near field}

We use the near-field Gibbs weight $R_{k,\delta,h}$. For $i\le k<N$ we put $b=k+1$,
set $\Delta_k=A_{k+1}-A_k g_\tau(z_b)$ and use the operator
$\mathcal J_{i,k}$ defined in \eqref{op:near-projection}.

\begin{lemma}\label{pair:projection-lemma}
Let $q>3$ and $0<\nu<3/q$. Then
\begin{equation}\label{pair:flux}
 \int_0^T a(\tau)\|\mathcal J_{i,k}\Delta_k(\tau)\|_{q,R_{k,\delta,h}}^2\,\mathrm{d}\tau
 \le C_\nu^kN^{-6/q+2\nu},\qquad 1\le i\le k<N.
\end{equation}
\end{lemma}

\begin{proof}
\emph{The cutoff region.}
We first estimate the contribution from the region where the spatial
cutoffs may differ from one. Set $\widehat R=R_{k,\delta,h} M(z_b)$ and
$\mathcal E=\{\min_{j<l\le b}|y_j-y_l|\le 2b/N\}$.
By \eqref{cc:reference-size} and \eqref{cc:reference-marginal-order},
$R_{b,h}\le\widehat R\le M^{\otimes b}$. Hence
\[
 \int_{\mathcal E}\widehat R\,\mathrm{d}Z_b
 \le \binom b2\|M_y\|_\infty |B_{2b/N}|\le C b^5N^{-3}.
\]
We choose $m>q$ with $3/m<\nu$. By \eqref{pair:ahigh} and
\eqref{cc:mean-field-lp} we have
\[
 \|\Delta_k\|_{m,\widehat R}
 \le \|A_b\|_{m,R_{b,h}}
+\|A_k\|_{m,R_{k,h}}\|g_\tau\|_{m,M}\le C_m^k.
\]
H\"older's inequality with respect to $\widehat R\,\mathrm{d}Z_b$ gives
\[
 \|\ind_{\mathcal E}\Delta_k\|_{q,\widehat R}
 \le\|\Delta_k\|_{m,\widehat R}
\left(\int_{\mathcal E}\widehat R\,\mathrm{d}Z_b\right)^{1/q-1/m}.
\]
The projected weight in \eqref{pair:projection} is precisely
$\widehat R=R_{k,\delta,h}M(z_b)$. Applying that estimate, we obtain
\begin{align*}
 \|\mathcal J_{i,k}(\ind_{\mathcal E}\Delta_k)\|_{q,R_{k,\delta,h}}
 &\le C_q\delta^{1-3/q}\|\Delta_k\|_{m,\widehat R}
(C b^5N^{-3})^{1/q-1/m}\\
 &\le C_\nu^kN^{-3/q+\nu}.
\end{align*}

\medskip\noindent\emph{Reduction outside the cutoff region.}
On $\mathcal E^c$ all cutoffs in \eqref{pair:app} at levels $k$ and $b$
equal one, as does $\omega$ since $2b\ge4$. Cancelling the terms
involving only the first $k$ labels, we get
\[
 \Delta_k=\sum_{j=1}^k U(\tau,z_j,z_b)
  \prod_{\substack{l\le k\\l\ne j}}g_\tau(z_l).
\]
For each observed pair $N^{-1}\phi_h(y_j-y_l)\le c_3/(2b)$.
Thus $R_{k,\delta,h}\ge e^{-Ck}M^{\otimes k}$ on the projection of $\mathcal E^c$ onto $Z_k$.
We put $L_N(x)=|K(x)|\ind_{\{N^{-1}\le |x|\le1\}}$.
Since $|y_i-y_b|\ge2b/N$ on $\mathcal E^c$ and $2\delta\le1$, we have
\[
 |K_{\delta,h}(y_i-y_b)|\le L_N(y_i-y_b).
\]
We first use the lower bound on $R_{k,\delta,h}$ on the projection
of $\mathcal E^c$. Outside this projection the integral with
$\ind_{\mathcal E^c}$ vanishes. With the product weight now in place,
we take absolute values, drop $\ind_{\mathcal E^c}$ and integrate
out the labels $l\notin\{i,j,b\}$ using \eqref{cc:mean-field-lp}.
It follows that
\begin{align*}
 \|\mathcal J_{i,k}(\ind_{\mathcal E^c}\Delta_k)\|_{q,R_{k,\delta,h}}
 &\le C_q^k\left\|\int L_N(y_i-y_b)|U(\tau,z_i,z_b)|\,\mathrm{d}z_b
\right\|_{q,M}\\
 &\quad+C_q^k\sum_{\substack{j\le k\\j\ne i}}
 \left\|g_\tau(z_i)\int L_N(y_i-y_b)|U(\tau,z_j,z_b)|\,\mathrm{d}z_b
\right\|_{q,M(z_i)M(z_j)}.
\end{align*}

For the pair $(j,b)$ we use $d=(z_j-z_b)/\sqrt2=(y,u)$ and
$c=\sqrt2 z_j-d$. We write $U_\tau(c,d)=U(\tau,z_j,z_b)$ and take $p=q$
in \eqref{pair:mixed}. We choose $1-2/q<\theta<1$.
At fixed $d$ we have $\mathrm{d}z_j=2^{-3}\mathrm{d}c$ and
$M(c)/M(z_j)=M(z_b)/M(d)\le C e^{\mathcal G(d)}$. Hence
\begin{align*}
 \|U_\tau(\sqrt2\,\cdot-d,d)\|_{q,M}^q
 &=2^{-3}\int |U_\tau(c,d)|^q M(c)^{1-q}
\left(\frac{M(c)}{M(z_j)}\right)^{q-1}\mathrm{d}c\\
 &\le C e^{(q-1)\mathcal G(d)}\mu_\tau(d)^qn_\tau(d)^q.
\end{align*}
We set $h_\tau(d)=e^{(1-1/q)\mathcal G(d)}\mu_\tau(d)n_\tau(d)$.
At fixed $z_j$ we have $\mathrm{d}z_b=2^3\mathrm{d}d$.

\medskip\noindent\emph{The diagonal projection: the pair $(i,b)$.}
Minkowski's inequality and the Cauchy--Schwarz inequality give
\begin{align*}
 \left\|\int L_N(y_i-y_b)|U(\tau,z_i,z_b)|\,\mathrm{d}z_b\right\|_{q,M}^2
 &\le C\left(\int L_N(\sqrt2 y)h_\tau(d)\,\mathrm{d}d\right)^2\\
 &\le C\int W e^{\theta H_\tau}\mu_\tau n_\tau^2\,\mathrm{d}d
\int\frac{L_N(\sqrt2 y)^2}{W}
 e^{2(1-1/q)\mathcal G-\theta H_\tau}\mu_\tau\,\mathrm{d}d.
\end{align*}
Since $P_\tau\ge0$, we have
$e^{2(1-1/q)\mathcal G-\theta H_\tau}\mu_\tau
\le C e^{-(\theta-1+2/q)\mathcal G}$, where $\theta-1+2/q>0$.
For $N^{-1}\le\sqrt2|y|\le1$ we also have
$W^{-1}\le C|y||u|^{-2}$ almost everywhere. Thus the second integral
is bounded by
\[
 C\int_{1/(\sqrt2 N)}^{1/\sqrt2}\frac{\mathrm{d}r}{r}
\int_{\R^3}|u|^{-2}e^{-c|u|^2}\,\mathrm{d}u\le C T.
\]
The first integral contains $W$ and is controlled after integration
in time. Multiplying by $a(\tau)\le1$ and applying \eqref{pair:mixed}
gives
\[
 \int_0^T a(\tau)
 \left\|\int L_N(y_i-y_b)|U(\tau,z_i,z_b)|\,\mathrm{d}z_b\right\|_{q,M}^2
 \mathrm{d}\tau \le C T\,N^{-2}T^6=CN^{-2}T^7.
\]

\medskip\noindent\emph{Off-diagonal projections: pairs $(j,b)$ with $j\ne i$.}
Here the supremum bound in \eqref{pair:mixed}, rather than its
weighted time integral, suffices. We put
$\ell_\tau(y)=\int h_\tau(y,u)\,\mathrm{d}u$. By Cauchy--Schwarz in $u$,
the preceding Gaussian bound and \eqref{pair:mixed}, we have
\[
 \|\ell_\tau\|_2^2\le C\int e^{\theta H_\tau}\mu_\tau n_\tau^2\,\mathrm{d}d
 \le CN^{-2} T^6.
\]
Taking $\eta<1/q$ in \eqref{res19:pointwise} gives
$\sup_{y_i}\int g_\tau(z_i)^qM(z_i)^{1-q}\,\mathrm{d}u_i\le C_q$.
After integrating in $u_i$, we change from $y_i$ to $w=y_i-y_j$.
At fixed $z_j$, the change from $z_b$ to $d=(z_j-z_b)/\sqrt2$ gives
$y_i-y_b=w+\sqrt2 y$ and $\mathrm{d}z_b=2^3\mathrm{d}d$. Thus the
remaining $L^q$ norm is bounded by the $L^q$ norm in $w,z_j$ (with
weight $M(z_j)^{1-q}$) of
$C_q\int L_N(w+\sqrt2 y)|U_\tau(\sqrt2 z_j-d,d)|\,\mathrm{d}d$.
For each fixed $w$, Minkowski's inequality allows us to move the
integral over $d$ outside the norm in $z_j$. The definition of $\ell_\tau$ reduces
the remaining expression to a convolution in three dimensions.
Young's inequality with $1/r=1/2+1/q$ yields
\begin{align*}
 &\left\|g_\tau(z_i)\int L_N(y_i-y_b)|U(\tau,z_j,z_b)|\,\mathrm{d}z_b
 \right\|_{q,M(z_i)M(z_j)}\\
 &\quad\le C_q\left\|\int L_N(w+\sqrt2 y)
\|U_\tau(\sqrt2\,\cdot-d,d)\|_{q,M}\,\mathrm{d}d\right\|_{L^q_w}\\
 &\quad\le C_q\left\|\int L_N(w+\sqrt2 y)\ell_\tau(y)\,\mathrm{d}y
\right\|_{L^q_w}
 \le C_q\|L_N\|_r\|\ell_\tau\|_2.
\end{align*}
Since $r=2q/(q+2)$, direct integration gives
\begin{align*}
 \|L_N\|_r^r
 =4\pi c_3^r\int_{1/N}^1\rho^{2-2r}\,\mathrm{d}\rho=4\pi c_3^r
 \begin{cases}
 \displaystyle\frac{1-N^{-(3-2r)}}{3-2r},&r\ne3/2,\\[3pt]
 \log N,&r=3/2.
 \end{cases}
\end{align*}
It follows that
\begin{equation}\label{pair:off-diagonal-kernel}
 \|L_N\|_r\le C_q
 \begin{cases}
 1,&3<q<6,\\
 (\log(eN))^{2/3},&q=6,\\
 N^{1/2-3/q},&q>6.
 \end{cases}
\end{equation}
In particular, for $3<q<6$, the off-diagonal projections satisfy
\begin{equation}\label{pair:off-diagonal-projection}
 \left\|g_\tau(z_i)\int L_N(y_i-y_b)|U(\tau,z_j,z_b)|\,\mathrm{d}z_b
 \right\|_{q,M(z_i)M(z_j)}
 \le C_q N^{-1}T^3,\qquad j\ne i.
\end{equation}

Combining the two cases with the estimate on $\mathcal E$, and using
$\int_0^T a(\tau)\,\mathrm{d}\tau\le2/5$, we obtain
\begin{align*}
 \int_0^T a(\tau)\|\mathcal J_{i,k}\Delta_k(\tau)\|_{q,R_{k,\delta,h}}^2\,\mathrm{d}\tau
 &\le C_\nu^k\big(N^{-6/q+2\nu}+N^{-2}T^7
 +N^{-2}T^6\|L_N\|_r^2\big)\\
 &\le C_\nu^kN^{-6/q+2\nu}.
\end{align*}
For $3<q<6$, \eqref{pair:off-diagonal-projection} gives
$C_qN^{-2}T^6$ for the last term in parentheses.
By \eqref{pair:off-diagonal-kernel} the corresponding bounds are
$CN^{-2}T^{22/3}$ for $q=6$ and $C_qN^{-1-6/q}T^6$ for $q>6$.
All three bounds and $N^{-2}T^7$ are at most
$C_{q,\nu}N^{-6/q+2\nu}$ in the respective ranges. This proves
\eqref{pair:flux}.
\end{proof}

\section{Comparison with the two-particle approximation}\label{marks:section}

We compare the modified marginal $Q_{k,h}$ with the approximation
$A_k$ in \eqref{pair:app} and write $H_k=Q_{k,h}-A_k$.
The equation for $H_k$ involves the integral of the truncated
empirical far field over the unobserved particles. For a scalar- or
vector-valued function $V$ integrable with respect to $Q_{N,h}(s)$,
we write
\begin{equation}\label{op:marked-projection}
 [V]_k(s,Z_k)=\int V(s,Z_N)Q_{N,h}(s,Z_N)\,\mathrm{d}Z_{k+1:N}.
\end{equation}
Thus $[1]_k=Q_{k,h}$ and $[V]_N=VQ_{N,h}$. For the far-field
estimates we use the class of test functions
\[
 \mathcal B=\{\varphi\in C_b^\infty(\R^6;\R):
\|\varphi\|_\infty+\|\nabla\varphi\|_\infty\le1\}.
\]
At time $s$ we put $\overline\varphi=\varphi-\int\varphi g_s$ and set
\begin{equation}\label{marks:centered-empirical}
 D_k(\varphi)=\frac1N\sum_{l>k}\overline\varphi(z_l),\qquad 0\le k\le N.
\end{equation}
For $j=1,2$, set $\mathcal Z_{j,k}(\varphi)=[D_k(\varphi)^j]_k$.
Each $\mathcal Z_{j,k}$ is a function of $Z_k$ equal almost everywhere
to $Q_{k,h}$ times the conditional expectation of $D_k(\varphi)^j$
given $Z_k$ under $Q_{N,h}$. We estimate both functions together with
$H_k$. Integrating the linear term before taking absolute values
preserves the cancellation in $\mathcal Z_{1,k}$. The function
$\mathcal Z_{2,k}$ controls the quadratic remainder of the truncation
and the products in the equation for $\mathcal Z_{1,k}$.
Using the near-field Gibbs weight $R_{k,\delta,h}$, we set
\[
 x_{0,k}(\tau)=\sup_{0\le s\le \tau}\|H_k(s)\|_{q,R_{k,\delta,h}(s)}^q
\]
and, for $j=1,2$, we define
\[
 x_{j,k}(\tau)=\sup_{0\le s\le \tau}\sup_{\varphi\in\mathcal B}
\|\mathcal Z_{j,k}(\varphi)(s)\|_{q,R_{k,\delta,h}(s)}^q.
\]
We put $x_{j,k}=0$ for $k>N$.
For the modified force $F_i$ in \eqref{op:modified-force}, we write
$\mathcal V_s=[F_1]_1(s)$ for the flux of the first marginal before
multiplication by $a(s)$.

\begin{proposition}[Comparison and projected flux]\label{pair:marked-comparison}
Assume \eqref{eq:initial-data}. Fix $q>3$ and $0<\nu<3/q$, and put
$T=\log(eN)$ and $\beta=3/q-\nu$. There exist
$p>\max\{6,q\}$, $0<\delta\le1/4$ satisfying \eqref{cc:delta-choice},
and $C\ge1$, depending only on $f_0,\sigma,q,\nu$ and the cutoff
functions, such that for $N\ge2$ and $0<h<\min\{1/(4N),\delta/4\}$ we have
\begin{equation}\label{pair:marks}
 \sum_{j=0}^2 x_{j,k}(T)\le C^kN^{-q\beta},\qquad 1\le k\le N.
\end{equation}
Moreover, the first marginal and its flux satisfy
\begin{equation}\label{ent:flux}
 \sup_{0\le s\le T}\|Q_{1,h}(s)-g_s\|_{q,M}
 +\left(\int_0^T a(s)\|\mathcal V_s-E_{g_s} Q_{1,h}(s)\|_{q,M}^2\,\mathrm{d}s\right)^{1/2}
 \le CN^{-\beta}.
\end{equation}
\end{proposition}

We first estimate the initial errors and the contribution of the
far field. We then derive the equations for $H_k$, $\mathcal Z_{1,k}$
and $\mathcal Z_{2,k}$ and estimate their fluxes and drifts.
Finally, we apply the relative energy inequality and compare the
three hierarchies to obtain \eqref{pair:marks} and \eqref{ent:flux}.

\subsection{Choice of exponents and initial estimates}

Fix $q,\nu$ as in Proposition~\ref{pair:marked-comparison}. Choose
$1<r<2$ sufficiently close to one and then fix $p,\xi$ so that
\[
 \theta=2/r-1,\qquad 5(1-\theta)<q\nu/4,\qquad
 p>\max\{6,q,(q-2)r'\},\qquad 0<\xi<q\nu/4.
\]
These exponents will be used in \eqref{marks:cross}. Since
$\beta=3/q-\nu<1$, we have $h<N^{-1}\le N^{-\beta}$.
For now, let $\delta\in(0,1/4]$ satisfy \eqref{cc:delta-choice}.
The constants $C,D\ge1$ are independent of $\delta,h,N,k,T$.
We use $C_\delta$ for constants that may also depend on $\delta$.

We may increase $D$ finitely many times, independently of $\delta$
and $\Lambda$. In particular, we absorb fixed powers of $k$ into
$D^k$ using $k^mD^k\le(2^mD)^k$ for $m\ge0$.
Once $D$ is fixed, we choose $\delta$ for the comparison across levels
and then $\Lambda$ for the weighted sum of the three hierarchies.

By \eqref{cc:geometric-lp}, \eqref{cc:reference-size} and
\eqref{pair:ahigh} we have
\begin{equation}\label{marks:coarse}
 \sup_{s\le T}\big(\|Q_{k,h}(s)\|_{p,R_{k,\delta,h}}+\|A_k(s)\|_{p,R_{k,\delta,h}}\big)\le D^k.
\end{equation}
Since $\int R_{k,\delta,h}\le1$, the same bound holds for every exponent in $[1,p]$.
For $\varphi\in\mathcal B$ we have $|\mathcal Z_{j,k}(\varphi)|\le 2^j Q_{k,h}$.
Thus $\sum_{j=0}^2 x_{j,k}(T)\le D^k$ after increasing $D$.
In particular, the functions $x_{j,k}$ are bounded and nondecreasing on $[0,T]$.

For $j=1,2$ and $k+j\le N$, we use \eqref{cc:Gaussian-projection}
and $R_{k+j,\delta,h}\le R_{k,\delta,h}M^{\otimes j}$ to obtain
\begin{equation}\label{marks:projection}
 \|\mathcal J_L V\|_{q,R_{k,\delta,h}}
 \le\left(\operatorname*{ess\,sup}_{Z_k}
   \int |L|^{q'}M^{\otimes j}\,\mathrm{d}Z_{k+1:k+j}\right)^{1/q'}
   \|V\|_{q,R_{k+j,\delta,h}}.
\end{equation}
If $|L|\le |K_{\delta,h}(y_i-y_l)|$ with $i\ne l$ and $l>k$,
we integrate first in $z_l$. As in \eqref{pair:projection}, the
factor in front of $\|V\|_{q,R_{k+j,\delta,h}}$ is at most $C\delta^{1-3/q}$.

\medskip\noindent\emph{Initial values.}
On $\mathcal G_k$ in
\eqref{cc:conditional-good} all cutoffs in \eqref{pair:app} equal one.
Since $V_e(0)=\Gamma_e(0)$ there, we have $A_k(0)=\Gamma_k(0)$.
Under $\mathbb P_0$, the summands in $ND_k(\varphi)$ are independent
of $Z_k$, mutually independent and centered. Hence
$\E_0[D_k(\varphi)\mid Z_k]=0$. For the second moment we obtain
\[
 \E_0[D_k(\varphi)^2\mid Z_k]
 =\frac{N-k}{N^2}\int\overline\varphi^2g_0\le\frac4N.
\]
For $j=0,1,2$ we write
\[
 [D_k(\varphi)^j]_k(0)
 =\frac{\Gamma_k(0)}{\mathcal Z_N^0}
 \left(\E_0[D_k(\varphi)^j\mid Z_k]
+\E_0[(\Xi_N-1)D_k(\varphi)^j\mid Z_k]\right).
\]
The left-hand side is $Q_{k,h}(0)$ for $j=0$.
Using \eqref{cc:conditional-good}, $|D_k(\varphi)|\le2$ and
$1-\mathcal Z_N^0\le C/N$, we obtain on $\mathcal G_k$
\[
 |H_k(0)|+\sum_{j=1}^2|\mathcal Z_{j,k}(\varphi)(0)|
 \le C\Gamma_k(0)\left(N^{-1}+k^4N^{-2}\right).
\]

On $\mathcal G_k$ we have $\Gamma_k(0)\le C^k R_{k,\delta,h}(0)$.
On the whole space, \eqref{cc:initial-ratio} gives $Q_{k,h}(0)\le C^k R_{k,\delta,h}(0)$.
To estimate $A_k(0)$ we use
$D_e(0)=(\omega(y_i-y_j)-\chi_e)\Gamma_e(0)$ for $e=\{i,j\}$.
Each summand in \eqref{pair:app} is bounded by $\Gamma_k(0)$ in absolute
value. On its support all pair distances are at least $k/N$ except
possibly one, which is at least $2/N$. Hence
\[
 \frac1N\sum_{i<l\le k}\phi_h(y_i-y_l)
 \le c_3\left(\frac1k\binom k2+\frac12\right)\le Ck.
\]
Since $g_0/M$ is bounded, we get $|A_k(0)|\le C^kR_{k,\delta,h}(0)$.
Also, $R_{k,\delta,h}\le M^{\otimes k}$ gives $\int_{\mathcal G_k^c}R_{k,\delta,h}(0)\le Ck^2(k/N)^3$
by summation over pairs. On $\mathcal G_k$ the ratio of each of the three initial errors to
$R_{k,\delta,h}(0)$ is bounded by
$C^k(N^{-1}+k^4N^{-2})$, and the weight has mass at most one.
On $\mathcal G_k^c$ each ratio is bounded by $C^k$, so its $q$th power
integrates to at most $C^k k^5N^{-3}$. As $N\ge k$, we have
\[
 (N^{-1}+k^4N^{-2})^q\le C_q(1+k^{4q})N^{-q},
 \qquad k^5N^{-3}\le 2^{5k}N^{-3}.
\]
Absorbing the fixed powers of $k$ into the geometric constant and
using $q\beta=3-q\nu<3<q$, we find
\begin{equation}\label{marks:initial}
 \sum_{j=0}^2x_{j,k}(0)\le D^k(N^{-q}+N^{-3})\le 2D^kN^{-q\beta}.
\end{equation}

\subsection{The far field at a fixed level}

Fix $i\le k$ and set $L_i(z)=K_\delta(y_i-y)$.
We center each component of $L_i$ at fixed $y_i$.
The internal far and near fields are
\begin{align*}
 F_{i,k,\delta}=\frac1N\sum_{l\le k,\,l\ne i}K_\delta(y_i-y_l),\qquad
 F_{i,k,\delta,h}=\frac1N\sum_{l\le k,\,l\ne i}K_{\delta,h}(y_i-y_l).
\end{align*}
With $P_{i,k}=F_{i,k,\delta}-(k/N)E_{g,\delta}(s,y_i)$, we have
\[
 E_{i,\delta}-E_{g,\delta}(s,y_i)=P_{i,k}+
 \frac1N\sum_{l>k}\big(K_\delta(y_i-y_l)-E_{g,\delta}(s,y_i)\big)
 =P_{i,k}+D_k(L_i).
\]
Then $|P_{i,k}|\le2\|K_\delta\|_\infty k/N$.

We use the Fourier convention
$\widehat H(\xi)=\int_{\R^3}e^{-\mathrm i\xi\cdot y}H(y)\,\mathrm{d}y$
on $L^1\cap L^2$ and its extension to $L^2$.
Although the translates $L_i$ depend on the observed position $y_i$,
their Fourier representation will involve tests independent of that
position. The kernel $K_\delta$ is smooth and agrees with $K$ outside
$B_{2\delta}$. Its derivatives of order $j$ there are
$O(|y|^{-2-j})$, so $K_\delta\in H^3(\R^3)$. With
$\nu_\delta(\mathrm{d}\xi)=(1+|\xi|)|\widehat K_\delta(\xi)|\,\mathrm{d}\xi$,
Cauchy--Schwarz gives
\[
 \nu_\delta(\R^3)\le C\|K_\delta\|_{H^3}
 \left(\int_{\R^3}\frac{(1+|\xi|)^2}{(1+|\xi|^2)^3}\,\mathrm{d}\xi\right)^{1/2}
 \le C_\delta.
\]
For each $\xi\in\R^3$ we take
\begin{equation}\label{marks:tests}
 (\varphi_{\xi,1},\varphi_{\xi,2})(z)
 =\frac{(\cos(\xi\cdot y),\sin(\xi\cdot y))}{1+|\xi|}
 \in\mathcal B^2.
\end{equation}
In particular $\widehat K_\delta\in L^1$. Since $K_\delta$ is
continuous, Fourier inversion holds at every point. Centering at
fixed $y_i$ and interchanging the finite sum and the integral gives
\[
 D_k(L_i)=\frac{1}{(2\pi)^3}\int e^{\mathrm i\xi\cdot y_i}
 \widehat K_\delta(\xi)(1+|\xi|)
 \big(D_k(\varphi_{\xi,1})-\mathrm iD_k(\varphi_{\xi,2})\big)
 \,\mathrm{d}\xi.
\]
Integrating first in $z_{k+1},\ldots,z_N$ gives
\[
 |[D_k(L_i)]_k|
 \le C\int\sum_{n=1}^2|\mathcal Z_{1,k}(\varphi_{\xi,n})|\,\nu_\delta(\mathrm{d}\xi).
\]
Minkowski's inequality yields
\begin{equation}\label{marks:fourier}
 \|[D_k(L_i)]_k\|_{q,R_{k,\delta,h}}^q\le C_\delta x_{1,k}.
\end{equation}
For the second moment, we first apply Cauchy--Schwarz with respect to
$\nu_\delta$ at fixed $Z_N$. In the Fourier representation the factor
$e^{\mathrm i\xi\cdot y_i}$ has absolute value one, and each component
of $\widehat K_\delta/|\widehat K_\delta|$ has absolute value at most one
(where the denominator is nonzero). Thus
\[
 |D_k(L_i)|^2\le C\nu_\delta(\R^3)\int
 \sum_{n=1}^2|D_k(\varphi_{\xi,n})|^2\,\nu_\delta(\mathrm{d}\xi).
\]
The integrand is nonnegative. Integrating against $Q_{N,h}$ in the
unobserved variables gives
\[
 [|D_k(L_i)|^2]_k
 \le C\nu_\delta(\R^3)\int\sum_{n=1}^2\mathcal Z_{2,k}(\varphi_{\xi,n})\,\nu_\delta(\mathrm{d}\xi).
\]
Applying Minkowski's inequality again, we obtain
\begin{equation}\label{marks:fourier-two}
 \|[|D_k(L_i)|^2]_k\|_{q,R_{k,\delta,h}}^q\le C_\delta x_{2,k}.
\end{equation}

We put $\mathcal E_{i,\delta}=\Theta_B(E_{i,\delta})-E_{g,\delta}(s,y_i)$.
By \eqref{cc:mean-truncation-identity} we have
$|\mathcal E_{i,\delta}|\le L_\Theta|E_{i,\delta}-E_{g,\delta}(s,y_i)|$.
Since $|E_{i,\delta}|>B$ implies $|E_{i,\delta}-E_{g,\delta}(s,y_i)|\ge2$
by \eqref{cc:mean-threshold-bound}, we obtain
\begin{align*}
 |\mathcal E_{i,\delta}-(E_{i,\delta}-E_{g,\delta}(s,y_i))|
 &\le(1+L_\Theta)|E_{i,\delta}-E_{g,\delta}(s,y_i)|\ind_{\{|E_{i,\delta}|>B\}}\\
 &\le\tfrac12(1+L_\Theta)|E_{i,\delta}-E_{g,\delta}(s,y_i)|^2.
\end{align*}
We integrate the linear term over the unobserved labels before taking
absolute values. This preserves the cancellation in \eqref{marks:fourier}.
For the quadratic remainder we use \eqref{marks:fourier-two}. We obtain
\begin{align*}
 |[\mathcal E_{i,\delta}]_k|
 &\le |[D_k(L_i)]_k|+|P_{i,k}|Q_{k,h}+C[|D_k(L_i)|^2]_k+C|P_{i,k}|^2Q_{k,h}\\
 &\le |[D_k(L_i)]_k|+C[|D_k(L_i)|^2]_k+C_\delta(k/N)Q_{k,h}.
\end{align*}
For $\varphi\in\mathcal B$ we also have
\begin{align*}
 |[D_k(\varphi) \mathcal E_{i,\delta}]_k|
 &\le L_\Theta[|D_k(\varphi)|\,|D_k(L_i)+P_{i,k}|]_k\\
 &\le C\mathcal Z_{2,k}(\varphi)+C[|D_k(L_i)|^2]_k+C_\delta(k/N)^2Q_{k,h}.
\end{align*}
Using \eqref{marks:fourier}, \eqref{marks:fourier-two} and
\eqref{marks:coarse}, we conclude that for $j=1,2$
\begin{equation}\label{marks:far}
 \sup_{\varphi\in\mathcal B}\|[D_k(\varphi)^{j-1} \mathcal E_{i,\delta}]_k\|_{q,R_{k,\delta,h}}^q
  \le C_\delta\left(\sum_{n=j}^2x_{n,k}+D^k N^{-q}\right).
\end{equation}

\subsection{The three evolution equations}

\emph{Equation for the marginal error.}
We use the internal forward generator $\mathcal L_{k,\delta,h}^*$ in
\eqref{op:near-generator}, with $\mathcal L_{k,\delta,h}$ denoting its
adjoint on test functions. We set $\mathcal E_h=(K_h-K)*\rho_{g_s}$.
For $k<N$ we put $b=k+1$ and $\mathcal U_{i,k}=\frac{N-k}{N} \mathcal J_{i,k}\Delta_k$.
We set $\mathcal U_{i,N}=0$ and omit terms with labels larger than $N$.

Estimate \eqref{pair:flux} controls $\mathcal U_{i,k}$ in
$L^2(a(s)\,\mathrm{d}s)$ in time. We therefore keep this term
separate and define the remaining flux by
\begin{equation}\label{marks:flux-def}
 L_{0,i,k}=[F_i]_k-F_{i,k,\delta,h}Q_{k,h}
-(F_{i,k,\delta}+E_{g_s}(y_i))A_k-\mathcal U_{i,k}.
\end{equation}
The two generators differ by
\[
 (\mathcal A_{k,s}^*-\mathcal L_{k,\delta,h}^*)A_k
 =-a\sum_{i\le k}\nabla_{u_i}\cdot
 \big((F_{i,k,\delta}+E_{g_s}(y_i))A_k\big).
\]
Subtracting \eqref{pair:cross} from \eqref{cc:modified-marginal-flux}
therefore gives
\begin{equation}\label{marks:unmarked}
 (\partial_s-\mathcal L_{k,\delta,h}^*)H_k
 =-\sum_{i\le k}\nabla_{u_i}\cdot
   \big(aL_{0,i,k}+a\mathcal U_{i,k}+J_{i,k}\big)-S_k.
\end{equation}
For $k<N$, exchangeability of the unobserved labels gives
\[
 [F_i]_k-F_{i,k,\delta,h}Q_{k,h}
 =\frac{N-k}{N} \mathcal J_{i,k}Q_{b,h}+E_{g,\delta}(s,y_i) Q_{k,h}+[\mathcal E_{i,\delta}]_k.
\]
Inserting $Q_{b,h}=H_b+\Delta_k+A_k g_s(z_b)$ and using
$K_{\delta,h}*\rho_{g_s}=E_{g_s}-E_{g,\delta}(s,\cdot)+\mathcal E_h$, we obtain
\begin{equation}\label{marks:flux-zero}
 \begin{aligned}
 L_{0,i,k}
 ={}&\frac{N-k}{N} \mathcal J_{i,k}H_b+E_{g,\delta}(s,y_i) H_k+[\mathcal E_{i,\delta}]_k\\
 &+\big[(k/N)(E_{g,\delta}(s,y_i)-E_{g_s}(y_i))-F_{i,k,\delta}
+\frac{N-k}{N}\mathcal E_h(y_i)\big]A_k.
 \end{aligned}
\end{equation}
For $k=N$ this follows directly from \eqref{marks:flux-def}.

\medskip\noindent\emph{Equations for $\mathcal Z_{1,k}$ and $\mathcal Z_{2,k}$.}
Fix $0\le s\le \tau\le T$ and a terminal test $\psi\in\mathcal B$. For
$\psi_s=P_{s,\tau}\psi$ we have
\[
 (\partial_s+\mathcal L_0+a(s)E_{g_s}\cdot\nabla_u)\psi_s=0.
\]
By duality we have $\int\psi_sg_s=\int\psi g_\tau$.
On each position-velocity coordinate pair the characteristic polynomial
of $\mathsf B$ is $(\lambda+1/2)(\lambda+3/2)$.
Thus $\|e^{v\mathsf B}\|\le Ce^{-v/2}$ for $v\ge0$.
For the Jacobian $J_{v,s}(z)=D_z\Phi_{v,s,E_g}(z)$ of the flow in
\eqref{op:prescribed-evolution}, variation of constants gives
\[
 e^{(v-s)/2}|J_{v,s}|\le C+C\int_s^v a(w)\|\nabla E_{g_w}\|_\infty
e^{(w-s)/2}|J_{w,s}|\,\mathrm{d}w.
\]
By \eqref{res19:weighted-derivatives}, \eqref{cc:budgets} and
Gronwall's inequality we obtain
\[
 \|\nabla\psi_s\|_\infty
 \le \|\nabla\psi\|_\infty\sup_z\E|J_{\tau,s}(z)|\le Ce^{-(\tau-s)/2}.
\]
The preceding gradient bound and $\|\psi_s\|_\infty\le1$ give a
uniform bound on the norm defining $\mathcal B$. For fixed $\psi$,
the higher variational equations and \eqref{eq:local-field-derivatives}
bound the higher phase derivatives on $[0,\tau]$. Hence
$\psi_s/C\in\mathcal B$ with $C$ independent of $s,\tau,\psi$.
The backward equation also gives
$|\partial_s\psi_s(z)|\le C_{\tau,\psi}(1+|z|)$.

We write $D_k=D_k(\psi_s)$ and $G_l=\nabla_u\psi_s(z_l)$.
Let $X_{0,k}=H_k$ and $X_{j,k}=\mathcal Z_{j,k}(\psi_s)$ for $j=1,2$.
Then $\|X_{j,k}(s)\|_{q,R_{k,\delta,h}}^q\le Cx_{j,k}(s)$.
Applying It\^o's formula along \eqref{cc:modified-system}, we find
\[
 \mathrm{d}D_k=\frac aN\sum_{l>k}G_l\cdot(F_l-E_{g_s}(y_l))\,\mathrm{d}s
 +\frac{\sqrt{2\sigma}}N\sum_{l>k}G_l\cdot\mathrm{d}W_l.
\]
In particular, $\mathrm{d}\langle D_k\rangle_s
=(2\sigma/N^2)\sum_{l>k}|G_l|^2\,\mathrm{d}s$.
For $\varphi\in C_c^\infty(\R^{6k})$, the martingale part of
$\varphi(Z_k)$ involves only $W_1,\ldots,W_k$.
Hence $\mathrm{d}\langle D_k,\varphi(Z_k)\rangle_s=0$.
Apply the product rule to $D_k^j\varphi(Z_k)$ and take expectations.
The stochastic integrals have mean zero since $D_k$, the gradients
$G_l$ and the derivatives of $\varphi$ are bounded. Splitting the
force on the observed particles into its internal near-field part
and the remaining force gives, for $j=1,2$,
\begin{align*}
 \frac{\mathrm d}{\mathrm{d}s}\int \varphi X_{j,k}\,\mathrm{d}Z_k
 &=\int X_{j,k}\mathcal L_{k,\delta,h}\varphi\,\mathrm{d}Z_k+a\sum_{i\le k}\int \nabla_{u_i}\varphi\cdot
 [D_k^j(F_i-F_{i,k,\delta,h})]_k\,\mathrm{d}Z_k\\
 &\quad+\frac{ja}N\sum_{l>k}\int\varphi
[D_k^{j-1}G_l\cdot(F_l-E_{g_s}(y_l))]_k\,\mathrm{d}Z_k\\
 &\quad+\ind_{\{j=2\}}\frac{2\sigma}{N^2}\sum_{l>k}
 \int\varphi[|G_l|^2]_k\,\mathrm{d}Z_k.
\end{align*}
For each fixed $k$, exchangeability under permutations of the last
$N-k$ labels allows us to replace the last two sums by $N-k$ times
their term at $l=b$. Integration by parts in the observed variables
then yields
\begin{equation}\label{marks:eq}
 (\partial_s-\mathcal L_{k,\delta,h}^*)X_{j,k}
 =-a\sum_{i\le k}\nabla_{u_i}\cdot L_{j,i,k}
+a\mathcal T_{j,k}+\mathcal I_{j,k},\qquad j=1,2.
\end{equation}
For $k<N$ the flux is
\[
 L_{j,i,k}=[D_k^j(F_i-F_{i,k,\delta,h})]_k
 =\frac{N-k}{N} \mathcal J_{i,k}[D_k^j]_b+[D_k^j\Theta_B(E_{i,\delta})]_k.
\]
The drift of $D_k$ gives
$\mathcal T_{j,k}=j\frac{N-k}{N}[D_k^{j-1}G_b\cdot(F_b-E_{g_s}(y_b))]_k$,
and its quadratic variation gives
$\mathcal I_{j,k}=\ind_{\{j=2\}}(2\sigma(N-k)/N^2)[|G_b|^2]_k$.
At $k=N$ all three terms vanish since $D_N=0$ and there are no unobserved labels.

\subsection{Estimates for the fluxes and drifts}

For $i\le k$ and $0\le j\le2$ we claim that
\begin{equation}\label{marks:flux-est}
 \|L_{j,i,k}\|_{q,R_{k,\delta,h}}^q
 \le C(1+\ind_{\{j=2\}}B^q)x_{j,k}+C\delta^{q-3}x_{j,k+1}
+C_\delta\sum_{n=j+1}^2x_{n,k}+C_\delta D^kN^{-q\beta}.
\end{equation}
For $j=0$ we use \eqref{cc:regularized-field-error} to bound the
coefficient of $A_k$ in \eqref{marks:flux-zero} by $(2P+\|K_\delta\|_\infty)k/N+Ch$.
We apply \eqref{marks:projection} to $\mathcal J_{i,k}H_b$ if $k<N$
and \eqref{marks:far} to $[\mathcal E_{i,\delta}]_k$.
Since $|E_{g,\delta}(s,y_i)|\le P$ and $N^{-1}+h\le2N^{-\beta}$, \eqref{marks:coarse}
gives \eqref{marks:flux-est} for $j=0$.

Let $j=1,2$ and $k<N$. The identity
$D_k=D_b+\overline{\psi_s}(z_b)/N$ implies
\begin{align*}
 [D_k]_b-X_{1,b}&=N^{-1}\overline{\psi_s}(z_b)Q_{b,h},\\
 [D_k^2]_b-X_{2,b}&=2N^{-1}\overline{\psi_s}(z_b)X_{1,b}
 +N^{-2}\overline{\psi_s}(z_b)^2Q_{b,h}.
\end{align*}
As $|X_{1,b}|\le2Q_{b,h}$ and $|\overline{\psi_s}|\le2$, both differences
are bounded by $CN^{-1}Q_{b,h}$. Thus
\eqref{marks:projection} and \eqref{marks:coarse} give
\[
 \|\mathcal J_{i,k}[D_k^j]_b\|_{q,R_{k,\delta,h}}^q
 \le C\delta^{q-3}(x_{j,b}+D^k N^{-q}).
\]
For the first moment we write
\[
 [D_k\Theta_B(E_{i,\delta})]_k
 =E_{g,\delta}(s,y_i) X_{1,k}+[D_k\mathcal E_{i,\delta}]_k
\]
and use \eqref{marks:far} with $\psi_s/C\in\mathcal B$.
For the second we use $|[D_k^2\Theta_B(E_{i,\delta})]_k|\le 2B X_{2,k}$.
This proves \eqref{marks:flux-est}, since $L_{j,i,N}=0$ for $j=1,2$.

\medskip\noindent\emph{The drift terms.}
For $k<N$ write
$\langle V\rangle_b=\int V\,\mathrm{d}z_b$ with $b=k+1$.
For the first drift we apply \eqref{marks:flux-def} at level $b$.
For the second we use $D_k-D_b=\overline{\psi_s}(z_b)/N$ and the
definition of $L_{1,b,b}$. This yields
\begin{equation}\label{marks:drifts}
 \begin{aligned}
 \frac{N}{N-k}\mathcal T_{1,k}
 &=\big\langle G_b\cdot(L_{0,b,b}+F_{b,b,\delta,h}Q_{b,h}
 +F_{b,b,\delta}A_b-E_{g_s}(y_b) H_b)\big\rangle_b\\
 &\quad+\big\langle G_b\cdot\mathcal U_{b,b}\big\rangle_b,\\
 \frac{N}{2(N-k)}\mathcal T_{2,k}
 &=\big\langle G_b\cdot(L_{1,b,b}+(F_{b,b,\delta,h}-E_{g_s}(y_b))X_{1,b})
 \big\rangle_b\\
 &\quad+N^{-1}[\overline{\psi_s}(z_b)G_b\cdot(F_b-E_{g_s}(y_b))]_k.
 \end{aligned}
\end{equation}
At $k=N-1$ we have $b=N$ and
$\mathcal U_{b,b}=L_{1,b,b}=X_{1,b}=0$. The last term of the
second identity persists because $D_k=\overline{\psi_s}(z_b)/N$.
For $k=N$ both drifts vanish by definition.

\medskip\noindent\emph{Time integrals of the source terms.}
We put $\mathcal S_{0,k}=0$, $\mathcal S_{2,k}=\mathcal I_{2,k}$ and
$\mathcal S_{1,N}=0$. For $k<N$ we set
$\mathcal S_{1,k}=a\frac{N-k}{N}\langle G_b\cdot\mathcal U_{b,b}\rangle_b$.
We first prove
\begin{equation}\label{marks:integrated}
 \int_0^\tau\sum_{j=1}^2\|\mathcal S_{j,k}\|_{q,R_{k,\delta,h}}\,\mathrm{d}s
 \le D^kN^{-\beta}.
\end{equation}
Indeed, by \eqref{marks:projection}, Cauchy--Schwarz,
\eqref{cc:budgets} and \eqref{pair:flux} we get
\begin{align*}
 \int_0^\tau\|\mathcal S_{1,k}\|_{q,R_{k,\delta,h}}\,\mathrm{d}s
 &\le C\left(\int_0^\tau a(s)\,\mathrm{d}s\right)^{1/2}
 \left(\int_0^\tau a(s)\|\mathcal U_{b,b}\|_{q,R_{b,\delta,h}}^2\,\mathrm{d}s\right)^{1/2}\\
 &\le D^kN^{-\beta}.
\end{align*}
For the second moment we use $|G_b|^2\le Ce^{-(\tau-s)}$ and
\eqref{marks:coarse} to obtain
\[
 \int_0^\tau\|\mathcal I_{2,k}\|_{q,R_{k,\delta,h}}\,\mathrm{d}s
 \le \frac{CD^k}N\int_0^\tau e^{-(\tau-s)}\,\mathrm{d}s\le CD^kN^{-\beta}.
\]
This gives \eqref{marks:integrated} after increasing $D$.

Let $\widetilde{\mathcal T}_{1,k}=\mathcal T_{1,k}-\mathcal S_{1,k}/a$
and $\widetilde{\mathcal T}_{2,k}=\mathcal T_{2,k}$. We claim
\begin{equation}\label{marks:source-est}
 \sum_{j=1}^2\|\widetilde{\mathcal T}_{j,k}\|_{q,R_{k,\delta,h}}^q
 \le C_\delta\left(\sum_{l=0}^2\sum_{n=0}^2x_{n,k+l}+D^kN^{-q\beta}\right).
\end{equation}
We apply \eqref{marks:projection} in $z_b$ to both identities
in \eqref{marks:drifts}. For $j=0,1$ we have
\[
 \|\langle G_b\cdot(L_{j,b,b}-E_{g_s}(y_b) X_{j,b})\rangle_b\|_{q,R_{k,\delta,h}}
 \le C\big(\|L_{j,b,b}\|_{q,R_{b,\delta,h}}+x_{j,b}^{1/q}\big).
\]
We apply \eqref{marks:flux-est} only to the flux of particle $b$.
For the internal forces,
$F_{b,b,\delta,h}=N^{-1}\sum_{i=1}^k K_{\delta,h}(y_b-y_i)$.
In each summand we integrate in the singular coordinate $z_b$.
Thus for a possibly signed function $V$ of $b$ particles,
\eqref{marks:projection} gives
\begin{align*}
 \|\langle G_b\cdot F_{b,b,\delta,h}V\rangle_b\|_{q,R_{k,\delta,h}}
 &\le C\frac{k}{N}\delta^{1-3/q}\|V\|_{q,R_{b,\delta,h}},\\
 \|\langle G_b\cdot F_{b,b,\delta}V\rangle_b\|_{q,R_{k,\delta,h}}
 &\le C\frac{k}{N}\|K_\delta\|_\infty\|V\|_{q,R_{b,\delta,h}}.
\end{align*}
For $V=Q_{b,h}, A_b$ or $X_{1,b}$, we use \eqref{marks:coarse}
and $|X_{1,b}|\le2Q_{b,h}$ to bound each term by
$C_\delta kD^b/N$. The factor $k$ here is accompanied by $N^{-1}$.
For the last term in $\frac{N}{2(N-k)}\mathcal T_{2,k}$ we use
$|\Theta_B(E_{b,\delta})|\le|E_{b,\delta}|\le \|K_\delta\|_\infty$.
Of the near interactions, $k$ involve an observed label and require
only integration in $z_b$. For the other $N-b$ we use exchangeability
and integrate first in $z_{b+1}$ and then in $z_b$. Thus
\eqref{marks:projection} gives
\begin{align*}
 &\frac1N\|[\overline{\psi_s}(z_b)G_b\cdot(F_b-E_{g_s}(y_b))]_k\|_{q,R_{k,\delta,h}}\\
 &\quad\le\frac C N\left[(\|K_\delta\|_\infty+P)D^k+\delta^{1-3/q}
\left(\frac kN D^{k+1}+\frac{N-b}{N}D^{k+2}\right)\right]
 \le C_\delta D^k/N.
\end{align*}
We omit the last summand if $b=N$. Enlarging $D$ independently of
$\delta$ proves \eqref{marks:source-est}.

\subsection{Relative energy and comparison across levels}

\begin{proof}[Proof of Proposition~\ref{pair:marked-comparison}]
\emph{Interpolation for distinct pairs.}
By \eqref{cc:reference-size} we have $R_{k,h}\le R_{k,\delta,h}$.
Thus \eqref{pair:cross-est} and \eqref{pair:cross-four} hold with
$R_{k,\delta,h}$ in place of $R_{k,h}$.
For $F=S_k$ or $J_{i,k}$ we interpolate $F/R_{k,\delta,h}$ with respect
to $\mu=R_{k,\delta,h}\,\mathrm{d}Z_k$. Since
$1/(2r)=\theta/2+(1-\theta)/4$, the choice of $\xi$ gives
\begin{align*}
 \|F\|_{2r,R_{k,\delta,h}}^2
 &\le\|F\|_{2,R_{k,\delta,h}}^{2\theta}
\|F\|_{4,R_{k,\delta,h}}^{2(1-\theta)}\\
 &\le D^kN^{-3+\xi\theta+5(1-\theta)}\le D^kN^{-3+q\nu/2}.
\end{align*}

Indeed, the exponent is
$(-3+\xi)\theta+2(1-\theta)=-3+\xi\theta+5(1-\theta)$.
The remaining $q\nu/2$ in $-q\beta=-3+q\nu$ absorbs the factor
$T+T^2$ from time integration.
Using $(q-2)r'<p$, H\"older's inequality and \eqref{marks:coarse}, we get
\begin{equation}\label{marks:cross}
 \begin{aligned}
 \int |H_k/R_{k,\delta,h}|^{q-2}|F/R_{k,\delta,h}|^2\,\mathrm{d}\mu
 &\le\|H_k\|_{(q-2)r',R_{k,\delta,h}}^{q-2}\|F\|_{2r,R_{k,\delta,h}}^2\\
 &\le D^kN^{-3+q\nu/2}.
 \end{aligned}
\end{equation}

\medskip\noindent\emph{Relative energy.}
Fix $0\le \tau'\le \tau\le T$ and take $\psi\in\mathcal B$ at time $\tau'$.
We apply \eqref{cc:relative-energy} to $X=X_{j,k}$ with $R=R_{k,\delta,h}$.
By \eqref{cc:full-reference-sign}, $R$ is a supersolution.
Since $\int\psi_sg_s=\int\psi g_{\tau'}$, we have
$|\partial_sD_k|\le C_{\tau',\psi}(1+|Z_N|)$.
For fixed $N,h,\delta$, the bounds \eqref{cc:compact-tail} on $Q_{N,h}$
and its derivatives justify differentiation under the integral and
give continuity up to $s=0$. For $H_k$ we also use \eqref{pair:app}.
By \eqref{marks:coarse} and $|D_k|\le2$, $\|X\|_{q,R_{k,\delta,h}}$ is bounded.
All fluxes and sources are integrable by \eqref{pair:cross-est},
\eqref{pair:flux}, \eqref{marks:coarse}, \eqref{marks:flux-est},
\eqref{marks:integrated} and \eqref{marks:source-est}, since
$\int R_{k,\delta,h}\le1$ and $\int_0^\tau a(s)\,\mathrm{d}s<\infty$.

Putting $\widetilde{\mathcal T}_{0,k}=0$, we obtain from
\eqref{marks:unmarked} and \eqref{marks:eq}
\begin{align*}
 &\|X(\tau')\|_{q,R_{k,\delta,h}}^q-\|X(0)\|_{q,R_{k,\delta,h}}^q\\
 &\quad\le C\sum_{i\le k}\int_0^{\tau'}\!\!\int
 |X|^{q-2}\big[a^2|L_{j,i,k}|^2
 +\ind_{\{j=0\}}(a^2|\mathcal U_{i,k}|^2+|J_{i,k}|^2)\big]
 R^{1-q}\,\mathrm{d}Z_k\,\mathrm{d}s\\
 &\qquad+q\int_0^{\tau'}\|X\|_{q,R_{k,\delta,h}}^{q-1}
    \big(a\|\widetilde{\mathcal T}_{j,k}\|_{q,R_{k,\delta,h}}+\|\mathcal S_{j,k}\|_{q,R_{k,\delta,h}}\big)\,\mathrm{d}s\\
 &\qquad+q\ind_{\{j=0\}}\int_0^{\tau'}\!\!\int |H_k|^{q-1}|S_k|R^{1-q}\,\mathrm{d}Z_k\,\mathrm{d}s.
\end{align*}
We verify finiteness as we estimate each term.
For $v=H_k/R_{k,\delta,h}$ and $w=S_k/R_{k,\delta,h}$ we use
\[
 q|v|^{q-1}|w|\le(4T)^{-1}|v|^q+C_q T|v|^{q-2}|w|^2.
\]
Thus by \eqref{marks:cross} the terms with $J_{i,k}$ and $S_k$
for $j=0$ are bounded by
\[
 \tfrac14x_{0,k}(\tau)+CD^k(T+T^2)N^{-3+q\nu/2}
 \le\tfrac14x_{0,k}(\tau)+C_\nu D^kN^{-q\beta}.
\]
Since $a^2\le a$, H\"older's inequality in $Z_k$ and \eqref{pair:flux} give
\begin{align*}
 C\sum_{i\le k}\int_0^{\tau'}\!\!\int a^2|H_k|^{q-2}|\mathcal U_{i,k}|^2R^{1-q}\,\mathrm{d}Z_k\,\mathrm{d}s
 &\le Cx_{0,k}(\tau)^{1-2/q}
\sum_{i\le k}\int_0^{\tau'} a\|\mathcal U_{i,k}\|_{q,R_{k,\delta,h}}^2\,\mathrm{d}s\\
 &\le CkD^kx_{0,k}(\tau)^{1-2/q}N^{-2\beta}\\
 &\le\tfrac14x_{0,k}(\tau)+D_1^kN^{-q\beta}.
\end{align*}
Here we used Young's inequality with exponents $q/(q-2)$ and $q/2$.
We enlarge $D$ to include $D_1$ independently of $\delta$.
For $j=1,2$, \eqref{marks:integrated} yields
\begin{align*}
 q\int_0^{\tau'}\|X\|_{q,R_{k,\delta,h}}^{q-1}\|\mathcal S_{j,k}\|_{q,R_{k,\delta,h}}\,\mathrm{d}s
 &\le Cx_{j,k}(\tau)^{1-1/q}\int_0^{\tau'}\|\mathcal S_{j,k}\|_{q,R_{k,\delta,h}}\,\mathrm{d}s\\
 &\le\tfrac14x_{j,k}(\tau)+CD^kN^{-q\beta}.
\end{align*}
For the remaining fluxes we apply Young's inequality to the phase-space
integral, leaving $a^2$ as a common time weight. At each time,
\begin{align*}
 \int |X|^{q-2}|L_{j,i,k}|^2R^{1-q}\,\mathrm{d}Z_k
 &\le \|X\|_{q,R_{k,\delta,h}}^{q-2}\|L_{j,i,k}\|_{q,R_{k,\delta,h}}^2\\
 &\le C(x_{j,k}+\|L_{j,i,k}\|_{q,R_{k,\delta,h}}^q).
\end{align*}
Similarly, we bound the drift by
\[
 q\|X\|_{q,R_{k,\delta,h}}^{q-1}\|\widetilde{\mathcal T}_{j,k}\|_{q,R_{k,\delta,h}}
 \le Cx_{j,k}+\|\widetilde{\mathcal T}_{j,k}\|_{q,R_{k,\delta,h}}^q.
\]

\medskip\noindent\emph{Summation of the hierarchy.}
Insert \eqref{marks:initial}, \eqref{marks:flux-est} and
\eqref{marks:source-est}. For the backward test with terminal value
$\psi_{\tau'}=\psi$ we have $\psi_0/C\in\mathcal B$. By homogeneity,
the initial term is bounded by $C^{jq}x_{j,k}(0)$ for $j=1,2$.
At an intermediate time $s$, the same rescaling bounds the marked
norms raised to the power $q$ by $C^{jq}x_{j,k}(s)$, uniformly in
$\psi$ and $\tau'$. We extend the nonnegative integrals to $[0,\tau]$,
take the supremum over $\psi$ and $\tau'\le\tau$ on the left, and
absorb at most $x_{j,k}(\tau)/2$ from the right.
The terms independent of the unknowns contain the factor $D^kN^{-q\beta}$.
For example, the contribution of the last term of \eqref{marks:flux-est} is
bounded by $C_\delta kD^kN^{-q\beta}\int_0^\tau a(s)^2\,\mathrm{d}s$.
The drift
contribution has no factor $k$ and is integrated against $a(s)$.
The factor $k$ is absorbed by replacing $D$ by $2D$, without placing
$C_\delta$ inside the geometric base. The same convention applies
to fixed powers of $k$ in the initial estimates and to the finitely many
level shifts $D^{k+l}$, $l\le2$. Using $\int_0^\infty(a+a^2)<\infty$,
we obtain
\begin{equation}\label{marks:hier}
 \begin{aligned}
 x_{j,k}(\tau)
 &\le C_\delta D^kN^{-q\beta}
  +Ck\int_0^\tau a^2(1+B^q)x_{j,k}\,\mathrm{d}s\\
 &\quad+Ck\delta^{q-3}\int_0^\tau a^2x_{j,k+1}\,\mathrm{d}s\\
 &\quad+C_\delta k\int_0^\tau a^2\sum_{n=j+1}^2 x_{n,k}\,\mathrm{d}s\\
 &\quad+C_\delta\int_0^\tau a\sum_{l=0}^2\sum_{n=0}^2 x_{n,k+l}\,\mathrm{d}s.
 \end{aligned}
\end{equation}
All integrands are evaluated at $s$. The term with $kx_{j,k+1}$
has the small coefficient $\delta^{q-3}$, while the only terms
carrying both $k$ and $C_\delta$ couple $x_{j,k}$ to $x_{n,k}$ with
$n>j$. The last integral can involve all three unknowns at levels
$k,k+1,k+2$, but its coefficient is independent of $k$. Indeed,
summation over unobserved labels in the drift gives
$j(N-k)/N\le2$ in \eqref{marks:drifts}, while summation over observed
labels in the internal field costs only $k/N\le1$ in
\eqref{marks:source-est}.

For $\Lambda\ge1$, to be fixed after $\delta$, we set
$\mathcal Y_k=\sum_{j=0}^2\Lambda^j x_{j,k}$.
We have
\[
 \sum_{j=0}^2\Lambda^j\sum_{n=j+1}^2 x_{n,k}
 =x_{1,k}+(1+\Lambda)x_{2,k}\le (2/\Lambda)\mathcal Y_k.
\]
Thus for $\Lambda\ge\max\{1,2C_\delta\}$, multiplying \eqref{marks:hier} by
$\Lambda^j$ and summing in $j$ gives
\[
 \mathcal Y_k(\tau)\le A D^kN^{-q\beta}
 +\int_0^\tau\left(kd\mathcal Y_k+k\ell\mathcal Y_{k+1}
+A a\sum_{l=0}^2\mathcal Y_{k+l}\right)\,\mathrm{d}s,
\]
where $A=C_\delta(1+\Lambda+\Lambda^2)$. Here we take
$d=C_0a^2(1+B^q)$ and $\ell=C_0\delta^{q-3}a^2$ with $C_0=C+1$
independent of $\delta,\Lambda$. By \eqref{cc:threshold},
$\int_0^\infty d<\infty$ since $a^2=e^{-5s}$ and
$B(s)=2+P+s$. None of the geometric bases in
\eqref{pair:ahigh}, \eqref{pair:cross-est}, \eqref{pair:flux} or
\eqref{marks:coarse} depends on $\delta$ or $\Lambda$. We can
therefore fix $D$ at this point. The far-field constants in
\eqref{marks:flux-est} and \eqref{marks:source-est} enter only
through $A$ and the lower bound on $\Lambda$. Since $q>3$, we can
choose $\delta$ to satisfy both \eqref{cc:delta-choice} and
\[
 D\exp\left(\int_0^\infty d\right)\int_0^\infty\ell
 =D\exp\left(\int_0^\infty d\right)C_0\delta^{q-3}/5\le1/2.
\]
We then fix $\Lambda\ge\max\{1,2C_\delta\}$ and put
$r_*=2D\exp(\int_0^\infty d)$. Since $\mathcal Y_{N+1}=\mathcal Y_{N+2}=0$,
we apply Lemma~\ref{cc:comparison} with $C_*=A$ and $z=N^{-q\beta}$ to obtain
\[
 \mathcal Y_k(\tau)\le A r_*^k
 \exp\!\left(\tfrac25 A(1+r_*+r_*^2)\right)N^{-q\beta}.
\]
Both $\delta$ and $\Lambda$ are independent of $N,h$.
Taking $\tau=T$ and increasing the geometric constant proves \eqref{pair:marks}.

Finally, since $A_1=g_s$ and $R_{1,\delta,h}=M$, we have
$\|Q_{1,h}(s)-g_s\|_{q,M}\le CN^{-\beta}$. By \eqref{marks:flux-def} we can write
\[
 \mathcal V_s-E_{g_s} Q_{1,h}(s)=L_{0,1,1}-E_{g_s} H_1+\mathcal U_{1,1}.
\]
We apply \eqref{marks:flux-est} with $j=0$, \eqref{pair:marks}
and \eqref{cc:absolute-field-bound} to the first two terms.
Using \eqref{pair:flux} for the last one, we obtain
\begin{align*}
 &\int_0^T a(s)\|\mathcal V_s-E_{g_s}Q_{1,h}(s)\|_{q,M}^2\,\mathrm{d}s\\
 &\qquad\le CN^{-2\beta}\int_0^T a(s)\,\mathrm{d}s
 +C\int_0^T a(s)\|\mathcal U_{1,1}\|_{q,M}^2\,\mathrm{d}s\\
 &\qquad\le CN^{-2\beta}.
\end{align*}
This proves \eqref{ent:flux}.
\end{proof}

\section{Relative entropy estimates and coupling}\label{ent:global}

\subsection{From relative entropy to marginal correlations}\label{ent:proj}

To prove Theorem~\ref{ent:univ}, we average a bounded symmetric test
function over all $k$-element subsets of the $N$ labels, as in
\eqref{op:U-statistic}. We then subtract its constant and one-coordinate
projections. By \eqref{ent:moment}, the remainder multiplied by $N/k$
is exponentially integrable with a universal exponent. The second
moment in \eqref{ent:exact-variance} determines the leading coefficient
in the small-entropy limit.

\begin{proof}[Proof of the upper bounds in Theorem~\ref{ent:univ}]
We first prove \eqref{main:projection-p1} for $2\le k\le N$.
If $H(P_N\mid P_1^{\otimes N})=+\infty$, the bound is trivial.
For this part of the proof we therefore assume that this entropy is finite.

By exchangeability, it suffices to consider a real symmetric test
$\psi$ of $k$ variables with $|\psi|\le1$. For $1\le j\le N$ and a function
$F$ of $j$ variables, we define the normalized averaging operator by
\begin{equation}\label{op:U-statistic}
 U_jF(x_1,\ldots,x_N)=\frac{(N-j)!}{N!}
 \sum_{\substack{1\le i_1,\ldots,i_j\le N\\i_1,\ldots,i_j\ \text{distinct}}}
 F(x_{i_1},\ldots,x_{i_j}).
\end{equation}
Let $\bar\psi=\int \psi\,\mathrm{d}P_1^{\otimes k}$ and
$\psi_1(x)=\int \psi(x,\cdot)\,\mathrm{d}P_1^{\otimes(k-1)}$. We set
\[
 Z=U_k \psi-\bar\psi-k U_1(\psi_1-\bar\psi).
\]
Since $P_N$ and $P_1^{\otimes N}$ have the same first marginal,
$\E_{P_1^{\otimes N}} Z=0$ and
$\E_{P_N}Z=\int \psi\,\mathrm d(P_k-P_1^{\otimes k})$. We claim that
\begin{equation}\label{ent:moment}
 \|Z\|_{L^p(P_1^{\otimes N})}\le Cp\frac{k}{N},\qquad p\ge2.
\end{equation}

\medskip\noindent\emph{Step 1. A one-coordinate contraction.}
We first take $p$ even. For $n\ge1$, $z\in\mathbb C$ and
$F\in L^p(P_1;\mathbb C)$, let $a=\int F\,\mathrm{d}P_1$ and define
\[
 T_zF(x_1,\ldots,x_n)=a+\frac zn\sum_{i=1}^n(F(x_i)-a).
\]
For $c=(32e)^{-1/2}$ we claim that
$\|T_zF\|_{L^p(P_1^{\otimes n})}\le\|F\|_{L^p(P_1)}$ whenever
\begin{equation}\label{ent:contraction}
 |z|\le R:=c\min\{\sqrt{n/p},n/p\}.
\end{equation}
The case $F=0$ is trivial. Otherwise, by homogeneity, we normalize
$\|F\|_{L^p(P_1)}=1$ and put $\xi=F-a$, $v=1-|a|^2$.
For $2\le r\le p$ the parallelogram identity and convexity give
\[
 |x+y|^r+|x-y|^r\le (2|x|^2+2|y|^2)^{r/2}
 \le 2^{r-1}(|x|^r+|y|^r).
\]
Taking $x=F$ and $y=a$, we use Jensen's inequality to obtain
\[
 \E|\xi|^r
 \le 2^{r-1}(1+|a|^r)-|2a|^r
 \le 2^{r-1}\frac r2 v\le 4^r v.
\]
We expand $(T_z F)^{p/2}\overline{(T_z F)}^{p/2}$ by viewing the
$p$ factors as ordered. Let $r_i$ be the total number of factors
$\xi(x_i)$ or $\overline{\xi(x_i)}$ and put $l=\sum_i r_i$.
The $p-l$ remaining factors are $a$ or $\overline a$. If any $r_i=1$,
independence makes the expectation vanish because both $\xi$ and
$\overline\xi$ are centered. For every index with $r_i\ge2$, the
absolute value of the expectation of the corresponding product is
at most $\E|\xi|^{r_i}\le4^{r_i}v$.
There are $p!/((p-l)!\prod_i r_i!)$ assignments of the labels with
these multiplicities. Since $p!/(p-l)!\le p^l$ and
$|a|^{p-l}=(1-v)^{(p-l)/2}\le e^{-pv/2+l/2}$,
we take $x=4\sqrt e\,p|z|/n$ to obtain
\begin{align*}
 \E|T_zF|^p
 &\le\sum_{\substack{0\le r_i\le p,\ r_i\ne1\\ l\le p}}
 \frac{p!}{(p-l)!\prod_i r_i!}
 |a|^{p-l}\left(\frac{|z|}{n}\right)^l
 \prod_{i:r_i>0}(4^{r_i}v)\\
 &\le e^{-pv/2}\left(1+v\sum_{r=2}^p\frac{x^r}{r!}\right)^n
 \le\exp\big[(nx^2-p/2)v\big]\le1.
\end{align*}
Indeed, \eqref{ent:contraction} with $c=(32e)^{-1/2}$ gives
\[
 x^2=16e\frac{p^2|z|^2}{n^2}
 \le\frac12\min\{p/n,1\}.
\]
Thus $x\le1$, $nx^2\le p/2$ and
$\sum_{r=2}^p x^r/r!\le(e-2)x^2$. This proves the contraction.

\medskip\noindent\emph{Step 2. The centered moment estimate.}
Take $n=\lfloor N/k\rfloor$. For a uniform permutation $\pi$
of the $N$ labels, let $B_i$ consist of the entries in positions
$(i-1)n+1,\ldots,in$. We apply $T_z$ to the $i$th argument of $\psi$
on $B_i$. Explicitly, for $X=(X_1,\ldots,X_N)$, let
$\nu_{z,B_i}=(1-z)P_1+(z/n)\sum_{l\in B_i}\delta_{X_l}$. Then
\[
 (T_z^{\otimes k}\psi)(X_{B_1},\ldots,X_{B_k})
 =\int \psi(w_1,\ldots,w_k)\prod_{i=1}^k\nu_{z,B_i}(\mathrm{d}w_i).
\]
For fixed blocks the contraction tensorizes without a factor depending
on $k$. Apply $T_z$ to the first argument while holding the others
fixed. By \eqref{ent:contraction}, the $p$th power of the norm
in the $n$ new variables is dominated by the corresponding quantity
in the original variable. We repeat this step in every
other argument, since the blocks are disjoint and the contraction
holds for complex-valued functions. Fubini's theorem gives
\[
 \|T_z^{\otimes k}\psi\|_{L^p(P_1^{\otimes kn})}
 \le\|\psi\|_{L^p(P_1^{\otimes k})}\le1,
 \qquad |z|\le R.
\]
The unused $N-kn$ coordinates have no effect on the norm. We average
over $\pi$. In the remainder of the moment estimate,
$\|\cdot\|_p$ denotes the norm in $L^p(P_1^{\otimes N})$. By Jensen's
inequality, the polynomial
\[
 P(z)=\E_\pi\big[(T_z^{\otimes k}\psi)(X_{B_1},\ldots,X_{B_k})\big]=\sum_{j=0}^k C_j z^j
\]
satisfies $\|P(z)\|_{L^p(P_1^{\otimes N})}\le1$ for $|z|\le R$.
Here $X_{B_i}$ denotes the coordinates in $B_i$. At $z=1$, for a fixed
permutation there are $n^k$ equally weighted selections of one label
from each block. Any fixed selection of positions in the permutation
has a uniformly distributed ordered $k$-tuple of distinct labels.
Its law assigns probability $(N-k)!/N!$ to each such tuple.
Averaging gives exactly $P(1)=U_k\psi$. At $z=0$ all the factors are
$P_1$. Differentiating one factor of the product at zero and integrating
the remaining $k-1$ arguments gives
\begin{align*}
 P'(0)&=\E_\pi\sum_{i=1}^k
\left(\frac1n\sum_{l\in B_i}\psi_1(X_l)-\bar\psi\right)\\
&=\frac{k}{N}\sum_{l=1}^N(\psi_1(X_l)-\bar\psi)=kU_1(\psi_1-\bar\psi).
\end{align*}
Since $P(0)=\bar\psi$, we have
$Z=P(1)-P(0)-P'(0)$. By Cauchy's formula and Minkowski's inequality, we obtain
\[
 \|C_j\|_p
 \le\frac{R^{-j}}{2\pi}\int_0^{2\pi}
 \|P(Re^{\mathrm i\theta})\|_p\,\mathrm{d}\theta\le R^{-j}.
\]
If $R\ge2$, then $n/p>1$ and $R=c\sqrt{n/p}$. In this case
$\|Z\|_p\le\sum_{j=2}^k R^{-j}\le 2R^{-2}\le Cp/n$.
If $R<2$, then $p/n>c^2/4$. As $|P(1)|,|P(0)|\le1$, we find
\[
 \|Z\|_p\le 2+R^{-1}
 =2+c^{-1}\max\{\sqrt{p/n},p/n\}\le Cp/n.
\]
Since $n\ge N/(2k)$, this proves \eqref{ent:moment} for even $p$.
For general $p\ge2$ we use monotonicity of the norms on a probability
space and $2\lceil p/2\rceil\le2p$.

\medskip\noindent\emph{Step 3. The second moment.}
To keep the coefficient of the leading term in the entropy estimate,
we use the orthogonal decomposition of $\psi$ on the product space.
For $A\subset\{1,\ldots,k\}$ let $\psi_A(x_A)$ denote the integral of
$\psi$ in the coordinates outside $A$ with respect to $P_1$. By symmetry,
for $1\le j\le k$ the function
\[
 h_j(x_1,\ldots,x_j)
 =\sum_{A\subset\{1,\ldots,j\}}(-1)^{j-|A|}\psi_A(x_A)
\]
is symmetric and has zero integral in each of its $j$ arguments.
Indeed, upon integrating in one argument, the terms whose index sets
contain that argument cancel the terms whose index sets do not.
Inclusion--exclusion gives
\[
 \psi(x_1,\ldots,x_k)=\bar\psi+
 \sum_{j=1}^k\sum_{\substack{A\subset\{1,\ldots,k\}\\|A|=j}}h_j(x_A).
\]
Products of terms indexed by distinct sets integrate to zero, by
integrating first in a coordinate belonging to only one of those sets.
Since $|\psi|\le1$, we obtain
\begin{equation}\label{ent:hoeffding-var}
 \sum_{j=1}^k\binom{k}{j}\|h_j\|_{L^2(P_1^{\otimes j})}^2
 =\int|\psi-\bar\psi|^2\,\mathrm{d}P_1^{\otimes k}\le1.
\end{equation}
When we average over all subsets of $k$ labels among the $N$ labels,
each fixed subset of $j$ labels occurs $\binom{N-j}{k-j}$ times.
Since $h_1=\psi_1-\bar\psi$, it follows that
\[
 Z=\sum_{j=2}^k\binom{k}{j}U_jh_j.
\]
By the same orthogonality argument, $U_jh_j$ and $U_lh_l$ are
orthogonal if $j\ne l$, and
$\|U_jh_j\|_{L^2(P_1^{\otimes N})}^2
=\binom{N}{j}^{-1}\|h_j\|_{L^2(P_1^{\otimes j})}^2$.
Since $\binom{k}{j}/\binom{N}{j}\le k(k-1)/(N(N-1))$ for $j\ge2$,
we deduce from \eqref{ent:hoeffding-var} that
\begin{equation}\label{ent:exact-variance}
 \begin{aligned}
 \int Z^2\,\mathrm{d}P_1^{\otimes N}
 =\sum_{j=2}^k\frac{\binom{k}{j}^2}{\binom{N}{j}}
 \|h_j\|_{L^2(P_1^{\otimes j})}^2\le\frac{k(k-1)}{N(N-1)}.
 \end{aligned}
\end{equation}

\medskip\noindent\emph{Step 4. Change of measure.}
Take $0<\lambda\le c_1N/k$, where $c_1$ is small enough that
$Ce c_1\le1/2$ for the constant in \eqref{ent:moment}. Since $Z$ is
bounded for fixed $k$, we may integrate the exponential series term
by term. Using $\log x\le x-1$, $\E_{P_1^{\otimes N}}Z=0$,
\eqref{ent:exact-variance}, \eqref{ent:moment} and $l!\ge(l/e)^l$, we get
\begin{align*}
 \log\E_{P_1^{\otimes N}}e^{\pm\lambda Z}
 &\le\frac{\lambda^2}{2}\E_{P_1^{\otimes N}}Z^2
+\sum_{l=3}^\infty\frac{\lambda^l\E_{P_1^{\otimes N}}|Z|^l}{l!}\\
 &\le\frac{\lambda^2}{2}\frac{k(k-1)}{N(N-1)}
 +\sum_{l=3}^\infty(Ce\lambda k/N)^l\\
 &\le\frac{\lambda^2}{2}\frac{k(k-1)}{N(N-1)}
+C\lambda^3(k/N)^3.
\end{align*}
Writing $w=\mathrm{d}P_N/\mathrm{d}P_1^{\otimes N}$, we apply Jensen's
inequality to get
\begin{align*}
 \pm\lambda\E_{P_N}Z-H(P_N\mid P_1^{\otimes N})
 =\int\log\frac{e^{\pm\lambda Z}}{w}\,\mathrm{d}P_N
 \le\log\int_{\{w>0\}}e^{\pm\lambda Z}\,\mathrm{d}P_1^{\otimes N}.
\end{align*}
This implies
\begin{align*}
 \left|\int\psi\,\mathrm d(P_k-P_1^{\otimes k})\right|
 \le\frac{H(P_N\mid P_1^{\otimes N})}{\lambda}
+\frac{\lambda}{2}\frac{k(k-1)}{N(N-1)}+C\lambda^2(k/N)^3.
\end{align*}
For $0<H(P_N\mid P_1^{\otimes N})\le c_1^2/4$, we take
\[
 \lambda=\left(\frac{2N(N-1)}{k(k-1)}
H(P_N\mid P_1^{\otimes N})\right)^{1/2}.
\]
This choice is admissible since
$k(k-1)/(N(N-1))\ge(k/N)^2/2$ for $k\ge2$.
The first two terms then sum to
$(2k(k-1)H(P_N\mid P_1^{\otimes N})/(N(N-1)))^{1/2}$,
and the last term is bounded by $C(k/N)H(P_N\mid P_1^{\otimes N})$.
If $H(P_N\mid P_1^{\otimes N})>c_1^2/4$, we take $\lambda=c_1N/k$.
All three terms are then bounded by $C(k/N)H(P_N\mid P_1^{\otimes N})$.
For zero entropy we let $\lambda\downarrow0$. Taking the supremum
over $\psi$ proves \eqref{main:projection-p1}.

\medskip\noindent\emph{Step 5. Arbitrary reference measures.}
We now allow any $N\ge1$ and any probability measure $m$.
Suppose first that $H(P_N\mid m^{\otimes N})<\infty$.
Projection gives $P_1\ll m$ and $H(P_1\mid m)\le H(P_N\mid m^{\otimes N})$.
Since $\rho=\mathrm{d}P_1/\mathrm{d}m$ satisfies $\rho\log\rho\ge-1/e$,
we have $\log\rho\in L^1(P_1)$. In particular,
$0<\prod_{i=1}^N\rho(z_i)<\infty$ holds $P_N$-almost surely. Together
with $P_N\ll m^{\otimes N}$ this implies $P_N\ll P_1^{\otimes N}$.
The finiteness of the reference entropy and the integrability of
$\log\rho$ under $P_1$ justify the Radon--Nikodym chain rule.
By exchangeability we obtain
\begin{align*}
 H(P_N\mid P_1^{\otimes N})
 &=H(P_N\mid m^{\otimes N})
   -\sum_{i=1}^N\int\log\rho(z_i)\,\mathrm{d}P_N\\
 &=H(P_N\mid m^{\otimes N})-NH(P_1\mid m).
\end{align*}
This proves \eqref{ent:product-chain}. For $k\ge2$, use
$k(k-1)/(N(N-1))\le (k/N)^2$ in \eqref{main:projection-p1} and
then apply $H(P_N\mid P_1^{\otimes N})\le H(P_N\mid m^{\otimes N})$
to obtain \eqref{main:projection}. For $k=1$
the correlation vanishes. If the reference entropy is infinite,
\eqref{main:projection} is immediate.
\end{proof}

\begin{proof}[Proof of sharpness in Theorem~\ref{ent:univ}]
Fix $2\le k\le N$ and $r>0$. Let $\mu$ be uniform on $\{-1,1\}$ and put
$\mathrm{d}\mu_a(x)=(1+ax)\,\mathrm{d}\mu(x)$.
We choose $a\ge0$ with $16Na^2=\min\{\sqrt r+r,N/k\}$ and set
$P_N=(\mu_a^{\otimes N}+\mu_{-a}^{\otimes N})/2$. Then $P_1=\mu$.
The density of the mixture with respect to $P_1^{\otimes N}$ is
\[
 w(x_1,\ldots,x_N)=\tfrac12\prod_{i=1}^N(1+ax_i)+\tfrac12\prod_{i=1}^N(1-ax_i).
\]
Since $\int x_i\,\mathrm{d}P_1=0$ and $x_i^2=1$, each square product
integrates to $(1+a^2)^N$ and the mixed product to $(1-a^2)^N$.
Applying Jensen's inequality with respect to $P_N$ to $\log w$ gives
\begin{align*}
 H(P_N\mid P_1^{\otimes N})
 &\le\log\int w^2\,\mathrm{d}P_1^{\otimes N}
 =\log\frac{(1+a^2)^N+(1-a^2)^N}{2}\\
 &\le\log\cosh(Na^2)
 \le\min\{(Na^2)^2/2,Na^2\}\le r.
\end{align*}
Here $Na^2\le\sqrt r/8$ for $r\le1$ and $Na^2\le r/8$ otherwise.
For the marginal lower bound we use the bounded test function
$\cos(t\sum_{i=1}^k x_i)$ with $t=k^{-1/2}$. By independence under
$\mu_a^{\otimes k}$, its expectation is the real part of
$(\cos t+\mathrm i a\sin t)^k$. Under $\mu_{-a}^{\otimes k}$ the
complex expression is conjugated, and under $P_1^{\otimes k}$ it is
$(\cos t)^k$. With $u=ka\tan t$, this yields
\[
 \int\cos\!\left(t\sum_{i=1}^k x_i\right)\,\mathrm d(P_k-P_1^{\otimes k})
 =(\cos t)^k\big[\operatorname{Re}(1+\mathrm i u/k)^k-1\big].
\]
Since $\sqrt{k}a\le u\le2\sqrt{k}a\le1/2$, we have
\[
 1-\operatorname{Re}(1+\mathrm i u/k)^k
 \ge\frac{k-1}{2k}u^2-\sum_{j=4}^\infty\frac{u^j}{j!}
 \ge\frac{u^2}4-\frac{e^u u^4}{24}\ge\frac{u^2}8.
\]
Using $(\cos t)^k\ge(1-1/(2k))^k\ge1/2$, we obtain the lower
bound $u^2/16\ge ka^2/16$. Our choice of $a$ gives
\[
 \frac{ka^2}{16}=\frac1{256}\min\left\{1,\frac{k}{N}(\sqrt r+r)\right\},
\]
which proves \eqref{main:projection-sharp}. For $k=2$, the same
example also attains the coefficient of the square-root term in
\eqref{main:projection-p1} as $a\downarrow0$ with $N$ fixed.
Indeed, $\|P_2-P_1^{\otimes2}\|_{\TV}=a^2$ and
\[
 w=1+a^2\sum_{i<j}x_ix_j+O_N(a^4).
\]
Since $\int(w-1)\,\mathrm{d}P_1^{\otimes N}=0$ and the products $x_ix_j$
are orthonormal for distinct unordered pairs, Taylor expansion yields
\[
 H(P_N\mid P_1^{\otimes N})
 =\frac12\binom{N}{2}a^4+O_N(a^6).
\]
The leading term on the right of \eqref{main:projection-p1} is thus
$a^2+o(a^2)$ when $k=2$.
\end{proof}

\begin{proof}[Proof of Remark~\ref{ent:reference-rem}]
The identity \eqref{ent:product-chain} was established in the proof of
Theorem~\ref{ent:univ}. For \eqref{main:projection-note} we allow
arbitrary $m$ and write
\[
 P_1^{\otimes k}-m^{\otimes k}
 =\sum_{i=1}^k P_1^{\otimes(i-1)}\otimes(P_1-m)\otimes m^{\otimes(k-i)}.
\]
Taking total variation norms and using that $P_1$ and $m$ have unit mass,
we find
\begin{align*}
 \|P_k-m^{\otimes k}\|_{\TV}
 &\le\|P_k-P_1^{\otimes k}\|_{\TV}+\|P_1^{\otimes k}-m^{\otimes k}\|_{\TV}\\
 &\le\|P_k-P_1^{\otimes k}\|_{\TV}+k\|P_1-m\|_{\TV}.
\end{align*}
For $k\ge2$ we bound the first term by \eqref{main:projection-p1}.
For $k=1$ that term is zero, including when $N=1$.
\end{proof}

\subsection{A positive reference density}\label{ent:ref}

We return to the rescaled dynamics. We write $P_{N,k}(s)$ for the
marginals of the original system and $Q_{k,h}(s)$ for those of the
modified system. To bound the relative entropy of $Q_{N,h}(s)$
uniformly down to $s=0$, we use a strictly positive reference density
whose logarithmic derivative satisfies \eqref{ent:score}. We set
\begin{equation}\label{ent:m}
 m_s=\frac{Ng_s+M}{N+1}.
\end{equation}
With the generators in \eqref{op:prescribed-generator}, the identity
$\mathcal L_0^*M=0$ and \eqref{cc:rescaled-pde} give
\[
 r_s:=(\partial_s-\mathcal P_s^*)m_s
 =\frac{a(s)}{N+1}E_{g_s}\cdot\nabla_u M
 =-\frac{2a(s)}{\sigma(N+1)}(E_{g_s}\cdot u)M.
\]
Thus $\int r_s\,\mathrm{d}z=0$. By $m_s\ge M/(N+1)$ and
\eqref{cc:absolute-field-bound}, we have
\begin{equation}\label{ent:defect}
 |r_s|/m_s\le C a(s)|u|.
\end{equation}

\begin{lemma}[Weighted bound on the logarithmic derivative]\label{ent:scorelem}
For every $s\ge0$ we have
\begin{equation}\label{ent:log}
 |\log m_s(z)|\le C\big(\log(eN)+|z|^2\big).
\end{equation}
Moreover, the logarithmic derivative satisfies
\begin{equation}\label{ent:score}
 \int_0^\infty a(s)\|\nabla_u\log m_s\|_{L^2(M)}^2\,\mathrm{d}s
 \le C\log(eN),
\end{equation}
where $L^r(M)=L^r(M\,\mathrm{d}z)$.
\end{lemma}

\begin{proof}
By \eqref{ent:m} and \eqref{res19:pointwise}, we have
$M/(N+1)\le m_s\le C$, which gives \eqref{ent:log}.
To prove \eqref{ent:score}, set $w=M/m_s$. Since
$(\partial_s-\mathcal P_s^*)M=-\nabla_u\cdot(-aE_{g_s}M)$, we use
\eqref{cc:convex-identity} with $H=M$, $R=m_s$ and $\beta(w)=w\log w$.
The identity precedes the use of the supersolution property in
Section~\ref{sec:similarity}. Here we retain the term containing
$r_s$, which has no prescribed sign.

Let $\zeta_L(z)=\zeta(z/L)$, where $\zeta\in C_c^\infty(\R^6)$
and $\ind_{B_1}\le\zeta\le\ind_{B_2}$. On $\supp\zeta_L$ the bounds
on $m_s$ give $0<c_L\le w\le N+1$.
Using $\beta-w\beta'=-w$, we obtain
\begin{align*}
 \frac{\mathrm d}{\mathrm{d}s}\int\zeta_L M\log w
 +\sigma\int\zeta_L M|\nabla_u\log w|^2
 &=-\int\zeta_L M\frac{r_s}{m_s}
    -a\int\zeta_L M E_{g_s}\cdot\nabla_u\log w\\
 &\quad+\int M\log w\,\mathcal P_s\zeta_L
    -a\int(1+\log w) M E_{g_s}\cdot\nabla_u\zeta_L.
\end{align*}
By \eqref{ent:defect} and Young's inequality, we bound the first
two terms on the right by
\[
 C(a+a^2)+\frac{\sigma}{2}\int\zeta_L M|\nabla_u\log w|^2.
\]
For $L\ge1$ we have
$|\mathcal P_s\zeta_L|+|\nabla_u\zeta_L|\le C\ind_{\{L\le|z|\le2L\}}$.
Hence \eqref{ent:log} bounds the last two terms in absolute value by
\[
 C\int_{|z|\ge L}(\log(eN)+|z|^2)M\,\mathrm{d}z.
\]
The flow formula in Section~\ref{subsec:auxiliary-densities} gives
$g_s\to g_0$ locally uniformly as $s\downarrow0$. We integrate on
$[0,\tau]$ with $\tau$ fixed. The time integral of the boundary
terms tends to zero as $L\to\infty$. Dominated convergence at the
endpoints and Fatou's lemma for the dissipation give
\[
 \begin{aligned}
 H(M\mid m_\tau)+\frac{\sigma}{2}\int_0^\tau\!\int M|\nabla_u\log w|^2\,\mathrm{d}z\,\mathrm{d}s
 &\le H(M\mid m_0)+C\int_0^\tau(a+a^2)\,\mathrm{d}s\\
 &\le\log(N+1)+C.
 \end{aligned}
\]
Since $H(M\mid m_\tau)\ge0$ and $\nabla_u\log m_s=\nabla_u\log M-\nabla_u\log w$,
we use $0<a\le1$ and \eqref{cc:budgets} to conclude that
\[
 \begin{aligned}
 \int_0^\infty a(s)\|\nabla_u\log m_s\|_{L^2(M)}^2\,\mathrm{d}s
 &\le 2\|\nabla_u\log M\|_{L^2(M)}^2\int_0^\infty a(s)\,\mathrm{d}s\\
 &\qquad+2\int_0^\infty\!\int M|\nabla_u\log w|^2\,\mathrm{d}z\,\mathrm{d}s\\
 &\quad\le C\log(eN).
 \end{aligned}
\]
This completes the proof.
\end{proof}

\subsection{Relative entropy and the projected force}

We use the parameters of Proposition~\ref{pair:marked-comparison}
and the marginals $Q_{k,h}$ of \eqref{cc:modified-system} with initial
density $G_N^0$. The relative entropy inequality below involves the
flux error $\mathcal V_s-E_{g_s}Q_{1,h}(s)$ estimated in
\eqref{ent:flux}. The flux before multiplication by $a(s)$ is
\[
 \mathcal V_s(z_1)=\int F_1 Q_{N,h}(s,Z_N)\,\mathrm{d}Z_{2:N}.
\]

\begin{proposition}\label{ent:projected-entropy}
For every $\tau\ge0$ the modified law satisfies
\begin{equation}\label{ent:identity}
 \begin{aligned}
 &H(Q_{N,h}(\tau)\mid m_\tau^{\otimes N})-H(G_N^0\mid m_0^{\otimes N})\\
 &\quad\le -N\int_0^\tau a(s)\int(\mathcal V_s-E_{g_s} Q_{1,h}(s))\cdot\nabla_u\log m_s\,\mathrm{d}z\,\mathrm{d}s\\
 &\qquad -N\int_0^\tau\!\int(Q_{1,h}(s)-m_s)\frac{r_s}{m_s}\,\mathrm{d}z\,\mathrm{d}s.
 \end{aligned}
\end{equation}
\end{proposition}

\begin{proof}
We fix $N,h,\delta$ and $\tau<\infty$. We write $Q=Q_{N,h}(s)$,
$\mu=m_s^{\otimes N}$ and use the modified generator
$\mathcal L_{N,s}^*$ in \eqref{op:modified-generator}.
The product rule and the equation for $m_s$ with defect $r_s$ give
\[
 (\partial_s-\mathcal P_{N,s}^*)\mu
    =\sum_{i=1}^N r_s(z_i)\prod_{j\ne i}m_s(z_j).
\]
The difference between $\mathcal P_{N,s}^*$ and $\mathcal L_{N,s}^*$
is $a(s)\sum_i\nabla_{u_i}\cdot((F_i-E_{g_s}(y_i))\,\cdot\,)$.
Since $F_i-E_{g_s}(y_i)$ is independent of the velocities, we obtain
\begin{align*}
 \mathcal D_s:=\frac{(\partial_s-\mathcal L_{N,s}^*)\mu}{\mu}
 &=\sum_{i=1}^N\frac{r_s}{m_s}(z_i)
   +\frac{a(s)}{\mu}\sum_{i=1}^N\nabla_{u_i}\cdot\big[(F_i-E_{g_s}(y_i))\mu\big]\\
 &=\sum_{i=1}^N\left[\frac{r_s}{m_s}(z_i)
 +a(s)(F_i-E_{g_s}(y_i))\cdot\nabla_u\log m_s(z_i)\right].
\end{align*}
Below, $C_*$ may depend on the fixed parameters.
Since $p>2$, \eqref{cc:geometric-lp} and \eqref{cc:reference-size} give
\[
 \sup_{0\le s\le \tau}\left(\int Q^2(M^{\otimes N})^{-1}
+\|Q_{1,h}(s)\|_{2,M}^2\right)\le C_*.
\]
In particular, $Q$ has bounded second moments on $[0,\tau]$.
Using exchangeability, the boundedness of $F_i$ for fixed $h,\delta$
and \eqref{ent:defect}, we find
\begin{align*}
 \int Q|\mathcal D_s|\,\mathrm{d}Z_N
 &\le C_*a(s)\int Q_{1,h}(s)(|u|+|\nabla_u\log m_s|)\,\mathrm{d}z\\
 &\le C_* a(s)\big(1+\|Q_{1,h}(s)\|_{2,M}\|\nabla_u\log m_s\|_{L^2(M)}\big).
\end{align*}
The right-hand side is integrable in $s$. For the first term we use
$\int_0^\infty a<\infty$, and the second has bounded integral by
Cauchy--Schwarz with weight $a(s)$ and \eqref{ent:score}.

Let $w=Q/\mu$. For $0<\kappa\le1$ we set
$\beta_\kappa(w)=(w+\kappa)\log(w+\kappa)-\kappa\log\kappa$ on $[0,\infty)$
and extend it to $w<0$ by its quadratic Taylor polynomial at zero.
For $w\ge0$ we have $\beta_\kappa''(w)=1/(w+\kappa)>0$ and
\[
 -w\le\beta_\kappa(w)-w\beta_\kappa'(w) =\kappa\log(1+w/\kappa)-w\le0.
\]
We drop the dissipation in \eqref{cc:convex-identity} with
$H=Q$, $R=\mu$ and zero extra flux. Using the cutoffs $\zeta_L$
in $\R^{6N}$, we obtain
\begin{align*}
 \left[\int\zeta_L\mu\beta_\kappa(w)\right]_0^\tau
 \le \int_0^\tau\!\int\zeta_L\mu(\beta_\kappa-w\beta_\kappa')\mathcal D_s
\,\mathrm{d}Z_N\,\mathrm{d}s+\int_0^\tau\!\int\mu\beta_\kappa(w)\mathcal L_{N,s}\zeta_L
\,\mathrm{d}Z_N\,\mathrm{d}s.
\end{align*}
At $s=0$ we used local uniform convergence to the initial densities and
the integrability of $Q|\mathcal D_s|$.
By linear growth of the drift,
$|\mathcal L_{N,s}\zeta_L|\le C_*\ind_{\{L\le |Z_N|\le 2L\}}$ for $L\ge1$.
From \eqref{ent:log} and $\log(1+Q/\mu)\le\log(1+Q)+|\log\mu|$ we get
\[
 \mu|\beta_\kappa(w)|
 \le C\mu+CQ\log(1+w)
 \le C_*\big(\mu+Q^2+(1+|Z_N|^2)Q\big).
\]
The right-hand side is integrable at both endpoints and on
$[0,\tau]\times\R^{6N}$. Since $\beta_\kappa(w)\to w\log w$ and
$\beta_\kappa-w\beta_\kappa'\to-w$ with $0\log0=0$, we let
$L\to\infty$ and then $\kappa\downarrow0$ by dominated convergence.
It follows that
\[
 H(Q_{N,h}(\tau)\mid m_\tau^{\otimes N})-H(G_N^0\mid m_0^{\otimes N})\le-\int_0^\tau\!\int Q\mathcal D_s\,\mathrm{d}Z_N\,\mathrm{d}s.
\]
All $N$ terms in the integral of $Q\mathcal D_s$ have the same value.
For the force term, integration in the last $N-1$ coordinates gives
\[
 \int Q(F_1-E_{g_s}(y_1))\cdot\nabla_{u_1}\log m_s(z_1)\,\mathrm{d}Z_N
 =\int(\mathcal V_s-E_{g_s}Q_{1,h})\cdot\nabla_u\log m_s\,\mathrm{d}z.
\]
For the reference defect term we similarly obtain $\int Q_{1,h}r_s/m_s$.
Subtracting $\int r_s=0$ does not change its value. Thus
\[
 \frac1N\int Q\mathcal D_s\,\mathrm{d}Z_N
 =\int(Q_{1,h}(s)-m_s)\frac{r_s}{m_s}\,\mathrm{d}z
   +a(s)\int(\mathcal V_s-E_{g_s} Q_{1,h}(s))\cdot\nabla_u\log m_s\,\mathrm{d}z.
\]
This proves \eqref{ent:identity}.
\end{proof}

\subsection{Uniform estimates and coupling}\label{ent:couple}

The proofs of Theorems~\ref{main:linear} and~\ref{app:result} use
three estimates. We bound the error in the first marginal
in \eqref{ent:margin} and the relative entropy with respect to
$m_s^{\otimes N}$ in \eqref{ent:total-modified}. We then couple the
modified and original systems to obtain \eqref{ent:bad-coupling}.
Fix $0<\varepsilon<1$ and put $\gamma=1-\varepsilon$.
We choose $3<q<\min\{6,3/\gamma\}$ and
$0<\nu<3/q-\gamma$, so that $\gamma<\beta:=3/q-\nu<1$.
For $N\ge2$ we set $T=\log(eN)$.
We take $p,\delta,h$ as in Proposition~\ref{pair:marked-comparison}.
The constants $C_\gamma$ may depend on the exponents and $\delta$ but
are independent of $h,N,k$ and time.

\emph{Step 1. A uniform estimate for the first marginal.}
We first extend the weighted integral estimate for the projected
force error in \eqref{ent:flux} to $[0,\infty)$.
We then estimate the first marginal uniformly in time in the norm
$\|\cdot\|_{2,M}$. Since
$|\Theta_B(E_{1,\delta})|\le|E_{1,\delta}|\le \|K_\delta\|_\infty$,
exchangeability, \eqref{marks:projection} and \eqref{cc:geometric-lp} give
\[
 \|\mathcal V_s\|_{q,M}
 \le C_q\delta^{1-3/q}\|Q_{2,h}(s)\|_{q,R_{2,\delta,h}}
 +\|K_\delta\|_\infty\|Q_{1,h}(s)\|_{q,M}\le C_\gamma.
\]
By \eqref{cc:absolute-field-bound} and \eqref{cc:mean-field-lp}, we obtain
\begin{equation}\label{ent:rough}
 \sup_{s\ge0}\big(\|\mathcal V_s-E_{g_s} Q_{1,h}(s)\|_{q,M}
 +\|\mathcal V_s-E_{g_s} g_s\|_{q,M}\big)\le C_\gamma.
\end{equation}
On $[0,T]$ we use \eqref{ent:flux} and the bound
$\|E_{g_s}(Q_{1,h}(s)-g_s)\|_{q,M}\le P\|Q_{1,h}(s)-g_s\|_{q,M}$. On $[T,\infty)$
we apply \eqref{ent:rough}. Since
$\int_T^\infty a(s)\,\mathrm{d}s=(2/5)(eN)^{-5/2}$ and $2\beta<2<5/2$,
the tail contributes at most $CN^{-2\beta}$. Thus we find
\begin{equation}\label{ent:flux-global}
 \begin{aligned}
 &\int_0^\infty a(s)\big(\|\mathcal V_s-E_{g_s} Q_{1,h}(s)\|_{q,M}^2
 +\|\mathcal V_s-E_{g_s} g_s\|_{q,M}^2\big)\,\mathrm{d}s\\
 &\qquad\le C_\gamma\left(N^{-2\beta}+N^{-2\beta}\int_0^T a(s)\,\mathrm{d}s+
 \int_T^\infty a(s)\,\mathrm{d}s\right)\le C_\gamma'N^{-2\beta}.
 \end{aligned}
\end{equation}
Subtracting \eqref{cc:rescaled-pde} from the first marginal equation,
we obtain
\[
 (\partial_s-\mathcal L_0^*)(Q_{1,h}(s)-g_s)
 =-a(s)\nabla_u\cdot(\mathcal V_s-E_{g_s} g_s).
\]
We apply \eqref{cc:relative-energy} with exponent two and weight $M$.
By $\|\cdot\|_{2,M}\le\|\cdot\|_{q,M}$, $a^2\le a$,
\eqref{ent:flux} and \eqref{ent:flux-global}, we have
\begin{align*}
 \|Q_{1,h}(\tau)-g_\tau\|_{2,M}^2
 &\le\|Q_{1,h}(0)-g_0\|_{2,M}^2
+\frac1\sigma\int_0^\tau a(s)^2\|\mathcal V_s-E_{g_s}g_s\|_{2,M}^2\,\mathrm{d}s\\
 &\le C_\gamma N^{-2\beta}.
\end{align*}
By \eqref{ent:m} and the second moment bound in Lemma~\ref{field:seed-lemma},
we also have
\[
 \int(1+|z|)|g_s-m_s|\,\mathrm{d}z
 \le\frac1{N+1}\int(1+|z|)(g_s+M)\,\mathrm{d}z\le\frac CN.
\]
Thus Cauchy--Schwarz with weight $M$ gives
\begin{equation}\label{ent:margin}
 \sup_{s\ge0}\left(\|Q_{1,h}(s)-g_s\|_{2,M}
+\int (1+|z|)|Q_{1,h}(s)-m_s|\,\mathrm{d}z\right)\le C_\gamma N^{-\beta}.
\end{equation}

\medskip\noindent\emph{Step 2. Relative entropy of the modified law.}
From
\eqref{cc:conditioning-domination} and \eqref{ent:m} we obtain
$G_N^0\le2g_0^{\otimes N}\le2(1+1/N)^Nm_0^{\otimes N}$.
Hence $H(G_N^0\mid m_0^{\otimes N})\le\log2+1$. By \eqref{ent:defect} and \eqref{ent:margin}, we have
\[
 \int_0^\infty\!\int |Q_{1,h}(s)-m_s|\frac{|r_s|}{m_s}\,\mathrm{d}z\,\mathrm{d}s
 \le C_\gamma N^{-\beta}\int_0^\infty a(s)\,\mathrm{d}s\le C_\gamma'N^{-\beta}.
\]
For the projected force we use Cauchy--Schwarz,
\eqref{ent:flux-global} and \eqref{ent:score} to get
\begin{align*}
 &\int_0^\infty a(s)
\left|\int(\mathcal V_s-E_{g_s} Q_{1,h}(s))\cdot\nabla_u\log m_s\,\mathrm{d}z\right|\mathrm{d}s\\
 &\qquad\le
 \left(\int_0^\infty a(s)\|\mathcal V_s-E_{g_s} Q_{1,h}(s)\|_{2,M}^2\,\mathrm{d}s\right)^{1/2}
 \left(\int_0^\infty a(s)\|\nabla_u\log m_s\|_{L^2(M)}^2\,\mathrm{d}s\right)^{1/2}\\
 &\qquad\le C_\gamma N^{-\beta}\sqrt{\log(eN)}.
\end{align*}
Inserting these estimates into \eqref{ent:identity} and using $\beta>\gamma$,
we obtain
\begin{equation}\label{ent:total-modified}
 \begin{aligned}
 \sup_{s\ge0}H(Q_{N,h}(s)\mid m_s^{\otimes N})
 \le\log2+1+C_\gamma N^{1-\beta}\sqrt{\log(eN)}
 \le C_\gamma' N^{1-\gamma}.
 \end{aligned}
\end{equation}

\medskip\noindent\emph{Step 3. Probability of reaching the far-field threshold.}
Along the solution
$\widetilde Z_N$ of \eqref{cc:modified-system} we set
\[
 E_\delta(s,x)=\frac1N\sum_{i=1}^N K_\delta(x-\widetilde Y_i(s)).
\]
Let $F(s)=\|E_\delta(s,\cdot)\|_\infty$ and
$S_\delta=1+\|K_\delta\|_\infty$. Since $K_\delta(0)=0$, the first time
the far field reaches the threshold is
\[
 \tau_B=\inf\{s\ge0:\max_{1\le i\le N}
 |E_\delta(s,\widetilde Y_i(s))|\ge B(s)\},
 \qquad\inf\varnothing=\infty.
\]
For $s\ge S_\delta$, \eqref{cc:threshold} gives
$F(s)\le \|K_\delta\|_\infty<B(s)$. Thus
$\{\tau_B<\infty\}\subset\{\sup_{s\le S_\delta}F(s)\ge P+2\}$.

Assume first that $T\ge S_\delta$. For $s\le S_\delta$ and
$\varphi\in\mathcal B$, we evaluate $D_0(\varphi)$ and $D_1(\varphi)$
from \eqref{marks:centered-empirical} along the modified particle flow.
Let $V(s)=N^{-1}\sum_i|\widetilde U_i(s)|$. Since
$|D_0(\varphi)-D_1(\varphi)|\le2/N$, we use exchangeability and
H\"older's inequality with $R_{1,\delta,h}=M$ to obtain
\begin{align*}
 \E[(1+V(s))|D_0(\varphi)|^2]
 &=\E[(1+|\widetilde U_1(s)|)|D_0(\varphi)|^2]\\
 &\le 2\int(1+|u|)\mathcal Z_{2,1}(\varphi)\,\mathrm{d}z
 +\frac8{N^2}\int(1+|u|)Q_{1,h}(s)\,\mathrm{d}z\\
 &\le C_q\left(x_{2,1}(s)^{1/q}+N^{-2}\|Q_{1,h}(s)\|_{q,M}\right)
 \le C_\gamma N^{-\beta}.
\end{align*}
In the last step we used \eqref{pair:marks} and \eqref{cc:geometric-lp}.
By Fourier inversion with the tests \eqref{marks:tests}, as in the
proof of \eqref{marks:fourier}, we find
\[
 \|E_\delta(s,\cdot)-E_{g,\delta}(s,\cdot)\|_\infty
 \le (2\pi)^{-3}\int\sum_{j=1}^2|D_0(\varphi_{\xi,j})|\,\nu_\delta(\mathrm{d}\xi).
\]
Here we used $|e^{\mathrm i\xi\cdot x}|=1$. By continuity we may
take the spatial supremum over $\mathbb Q^3$. On $\{F(s)>P+1\}$ we have
$\|E_\delta-E_{g,\delta}\|_\infty>1$ by \eqref{cc:mean-threshold-bound}.
Hence Cauchy--Schwarz and Tonelli's theorem give
\begin{align*}
 \E[(1+V(s))\ind_{\{F(s)>P+1\}}]
 &\le C\nu_\delta(\R^3)\int\sum_{j=1}^2
 \E[(1+V(s))|D_0(\varphi_{\xi,j})|^2]\,\nu_\delta(\mathrm{d}\xi)\\
 &\le C_\gamma N^{-\beta}.
\end{align*}
Let $L_\delta=\|\nabla K_\delta\|_\infty$. From the position equations,
we obtain for $\tau\ge s$
\[
 |F(\tau)-F(s)|\le L_\delta\int_s^\tau V(r)\,\mathrm{d}r.
\]
Thus $F$ is locally absolutely continuous and $|F'|\le L_\delta V$
almost everywhere. Define the bounded Lipschitz function
$\zeta(x)=\min\{1,(x-P-1)_+\}$. For every $0\le \tau\le S_\delta$
the chain rule for absolutely continuous functions gives
\[
 \zeta(F(\tau))\le \zeta(F(0))
+L_\delta\int_0^{S_\delta}\ind_{\{P+1<F(s)<P+2\}}V(s)\,\mathrm{d}s.
\]
The chain rule is unaffected by the two corners of $\zeta$, since
$F'=0$ almost everywhere on each of the corresponding level sets.
By continuity of $F$, we have
$\ind_{\{\sup_{\tau\le S_\delta}F(\tau)\ge P+2\}}\le\sup_{\tau\le S_\delta}\zeta(F(\tau))$.
Using $\zeta(F(0))\le\ind_{\{F(0)>P+1\}}$, we get
\begin{align*}
 \Pp(\tau_B<\infty)
 &\le \Pp\left(\sup_{0\le s\le S_\delta}F(s)\ge P+2\right)\\
 &\le \Pp(F(0)>P+1)
 +L_\delta\int_0^{S_\delta}\E\big[\ind_{\{F(s)>P+1\}}V(s)\big]\,\mathrm{d}s\\
 &\le C_\gamma(1+L_\delta S_\delta)N^{-\beta}.
\end{align*}
Increasing $C_\gamma$ covers the finitely many $N$ with $T<S_\delta$.

\medskip\noindent\emph{Step 4. Removal of the truncations.}
Take a maximal coupling of $Z_N(0)$ and $\widetilde Z_N(0)$
with laws $g_0^{\otimes N}$ and $G_N^0$. Independently of this coupling,
we choose the same Brownian motions in \eqref{cc:rescaled-particles}
and \eqref{cc:modified-system}. By \eqref{cc:conditioning-tv}, we have
\[
 \Pp(Z_N(0)\ne\widetilde Z_N(0))
 =\tfrac12\|g_0^{\otimes N}-G_N^0\|_1\le C/N.
\]
Along the original rescaled system, let
$\tau_h=\inf\{s\ge0:\min_{i<j}|Y_i(s)-Y_j(s)|\le2h\}$.
Up to $\tau_h$ the original process solves the regularized equation
with kernel $K_h$. Up to $\tau_B$ the far-field truncation is
inactive, so the modified process solves that same equation, since
$K_{\delta,h}+K_\delta=K_h$. On $\{Z_N(0)=\widetilde Z_N(0)\}$,
pathwise uniqueness and continuity therefore give equality of the
paths up to $\tau_h\wedge\tau_B$.

For $0<L<\infty$ we set $d_L=\min_{s\le L,\,i<j}|Y_i(s)-Y_j(s)|$ and
\[
 A_{h,L}=\{Z_N(0)\ne\widetilde Z_N(0)\}\cup
 \{\tau_B\le L\}\cup\{d_L\le2h\}.
\]
Thus $Z_N(s)=\widetilde Z_N(s)$ on $A_{h,L}^c$ for $0\le s\le L$.
Since $N^{-1}\le N^{-\beta}$, the preceding estimates give
\begin{equation}\label{ent:bad-coupling}
 \Pp(A_{h,L})\le C_\gamma N^{-\beta}+\Pp(d_L\le2h).
\end{equation}
By the coupling inequality and \eqref{ent:margin}, we obtain
\begin{align*}
 \sup_{s\le L}\|P_{N,1}(s)-g_s\|_{\TV}
 &\le2\Pp(A_{h,L})+\sup_{s\le L}\|Q_{1,h}(s)-g_s\|_1\\
 &\le C_\gamma N^{-\beta}+2\Pp(d_L\le2h).
\end{align*}
Here $\|Q_{1,h}-g_s\|_1\le\|Q_{1,h}-g_s\|_{2,M}$ since $M$ has unit mass.
By Proposition~\ref{cc:singular-dynamics}, $d_L>0$ almost surely.
At fixed $N,L$ we let $h\downarrow0$ and then let $L\to\infty$.
The constant $C_\gamma$ is independent of $L$, so
\begin{equation}\label{ent:original-first}
 \sup_{s\ge0}\|P_{N,1}(s)-g_s\|_{\TV}\le C_\gamma N^{-\beta},\qquad N\ge2.
\end{equation}

\subsection{Proof of the uniform marginal bounds}\label{sec:tv-proof}

\begin{proof}[Proof of Theorem~\ref{main:linear}]
Proposition~\ref{cc:singular-dynamics} gives the assertions on the
particle paths. When $N=1$, the left-hand sides of
\eqref{main:all} and \eqref{main:product} are at most two and zero,
respectively.
For $N\ge2$, \eqref{ent:original-first} proves the case $k=1$ of
\eqref{main:all}, and \eqref{main:product} is an identity at that level.

Let $2\le k\le N$. Write $Q_j=Q_{j,h}(s)$ for $1\le j\le N$.
The symmetry of the initial law and of \eqref{cc:modified-system}
implies that $Q_N$ is exchangeable. Apply Theorem~\ref{ent:univ} to $Q_N$
with $m=m_s$. By \eqref{ent:total-modified} we obtain the uniform bound
\[
 \|Q_k-Q_1^{\otimes k}\|_{\TV}
 \le C_\varepsilon\frac{k}{N}
     \big(N^{\varepsilon/2}+N^\varepsilon\big)
 \le C_\varepsilon' kN^{-1+\varepsilon}.
\]
Fix $L>0$ and put $p_{h,L}=\Pp(A_{h,L})$.
The coupling of the full paths on $[0,L]$ gives
$\|P_{N,j}(s)-Q_j\|_{\TV}\le 2p_{h,L}$ simultaneously for all $j$.
Using \eqref{ent:margin} and the product bound in
Remark~\ref{ent:reference-rem}, we obtain
\begin{align*}
 \|P_{N,k}(s)-g_s^{\otimes k}\|_{\TV}
 &\le 2p_{h,L}+C_\varepsilon kN^{-1+\varepsilon}
       + C_\gamma kN^{-\beta},\\
 \|P_{N,k}(s)-P_{N,1}(s)^{\otimes k}\|_{\TV}
 &\le 2(1+k)p_{h,L}+C_\varepsilon kN^{-1+\varepsilon}.
\end{align*}
Take the supremum over $s\le L$. By \eqref{ent:bad-coupling} and
$d_L>0$ almost surely, $\limsup_{h\downarrow0}p_{h,L}\le C_\gamma N^{-\beta}$
at fixed $N,L$. Since $\beta>1-\varepsilon$ and $1+k\le3(k-1)$
for $k\ge2$, the resulting bounds have the required powers of $N$ and
$k$. Their constants are independent of $L$. Letting $L\to\infty$
and using \eqref{cc:TV-invariance} and the same change of variables
for the product of the first marginals proves both assertions.
\end{proof}

\section{Relative entropy of the original particle law}\label{app:entropy}

The coupling controls expectations of bounded functions. To estimate
relative entropy, we also need to integrate unbounded logarithmic
densities on the exceptional event. We combine the relative entropy
bound \eqref{ent:total-modified} for the modified law and the coupling
estimate \eqref{ent:bad-coupling} with a bound on the initial interaction
energy. We retain the parameters $\gamma,\beta,\delta$ of
Section~\ref{ent:couple}.

\begin{proof}[Proof of Theorem~\ref{app:result}]
We work in self-similar time $s=\log(1+t)$ and use $Z_N(s)$ for the
solution of \eqref{cc:rescaled-particles} and $m_s$ from \eqref{ent:m}
as the one-particle reference density.

\medskip\noindent\emph{Step 1. Gaussian domination and joint entropy.}
For $\ell>0$ we use the weight $R_{N,\ell}=R_{N,N}[\phi_\ell]$ from
\eqref{cc:full-reference}. At time zero we also use the unregularized
weight $R_{N,N}[\phi](0)$, defined by the expression in
\eqref{cc:general-reference} off the collision set (and zero on it).
We set $W=R_{N,N}[\phi](0,Z_N(0))/g_0^{\otimes N}(Z_N(0))$, which is positive
and finite almost surely. It allows us to dominate the weighted law
by a Gaussian measure at every time; the cost of removing the weight
on the exceptional event is controlled in \eqref{app:cost}. We first
prove that
\begin{equation}\label{app:dominated}
 Z_N(s)_\#(W\,\mathrm{d}\Pp)\le M^{\otimes N}\,\mathrm{d}Z_N
 \qquad (s\ge0).
\end{equation}
Indeed, since $\phi_\ell\le\phi$, we have
\[
 Z_N(0)_\#(W\,\mathrm{d}\Pp)
 =\ind_{\{g_0^{\otimes N}>0\}}R_{N,N}[\phi](0)\,\mathrm{d}Z_N
 \le R_{N,\ell}(0)\,\mathrm{d}Z_N\le M^{\otimes N}\,\mathrm{d}Z_N.
\]
In particular $\E W\le1$.

For $s>0$ we let $Z_{N,\ell}$ solve the equation with force $K_\ell$,
the same initial state and the same Brownian motions. Given
$0\le\psi\in C_c^\infty(\R^{6N})$, let $v_r$ be the corresponding
backward solution with $v_s=\psi$. By \eqref{cc:full-reference-sign}
and $v_r\ge0$ we obtain
\[
 \frac{\mathrm d}{\mathrm{d}r}\int v_rR_{N,\ell}(r)
 =\int v_r(\partial_r-\mathcal L_{N,N,\phi_\ell}^*)R_{N,\ell}(r)\ge0.
\]
The Gaussian bound on $R_{N,\ell}$ and the derivative bounds in
Section~\ref{subsec:auxiliary-densities} justify the integration by
parts for fixed $N,\ell,s$. Conditioning on $Z_N(0)$ gives
\[
 \E[W\psi(Z_{N,\ell}(s))]=\E[Wv_0(Z_N(0))]
 \le\int v_0R_{N,\ell}(0)\le\int\psi R_{N,\ell}(s)\le\int\psi M^{\otimes N}.
\]
For $N\ge2$, Proposition~\ref{cc:singular-dynamics} gives
$d_s=\min_{0\le r\le s,\,i<j}|Y_i(r)-Y_j(r)|>0$ almost surely.
The paths agree on $[0,s]$ when $2\ell<d_s$. For $N=1$ they agree
identically. Since $W\|\psi\|_\infty$ is integrable, dominated
convergence gives the same inequality for $Z_N(s)$ as $\ell\downarrow0$.
Nonnegative smooth tests of compact support determine the order of
finite Borel measures on $\R^{6N}$, which proves \eqref{app:dominated}.

We now estimate the contribution of the exceptional event to the
entropy. Write $V_0=N^{-1}\sum_{i<j}\phi(Y_i(0)-Y_j(0))$.
Since $g_0/M$ is bounded, we have
\[
 \log(1/W)=\sum_{i=1}^N\log\frac{g_0}{M}(Z_i(0))
+\frac2\sigma V_0
 \le CN+\frac2\sigma V_0.
\]
By \eqref{cc:initial-potential-moments}, $\E V_0\le CN$.
Under the original product initial law, disjoint pairs are
independent regardless of the coupling with the modified law.
For any fixed unordered pair $\{i,j\}$, at most $2N-3$ unordered pairs
meet it, including the pair itself. Each corresponding covariance
is bounded in absolute value by Cauchy--Schwarz and
\eqref{cc:initial-potential-moments}. Writing
$\phi_{ij}=\phi(Y_i(0)-Y_j(0))$, we thus obtain
\[
 \operatorname{Var}(V_0)
 =\frac1{N^2}
 \sum_{\substack{i<j,\,l<m\\\{i,j\}\cap\{l,m\}\ne\varnothing}}
 \operatorname{Cov}(\phi_{ij},\phi_{lm})
 \le\frac{CN^3}{N^2}\sup_{i<j}\E\phi_{ij}^2\le CN
\]
for $N\ge2$. For $N=1$ the variance vanishes.
For an event $A$ of probability $p$, write
$\E[\ind_A V_0]=p\,\E V_0+\E[\ind_A(V_0-\E V_0)]$.
Cauchy--Schwarz applied to the centered term gives
\begin{equation}\label{app:cost}
 \E[\ind_A\log(1/W)]
 \le CNp+\frac2\sigma\big(p\,\E V_0+\sqrt{p\operatorname{Var}(V_0)}\big)
 \le C(Np+\sqrt{Np}).
\end{equation}
The negative part of $\log(1/W)$ is integrable because
$\log_+W\le W$ and $\E W\le1$. Thus $\log W\in L^1(\Pp)$.

Fix $s>0$ and $N\ge2$. We take $L=s$ and $A=A_{h,s}$ in
\eqref{ent:bad-coupling}. For a bounded measurable $\psi$ with
$\int e^\psi\,\mathrm{d}m_s^{\otimes N}\le1$ we have
$\int e^{\psi_+}\,\mathrm{d}m_s^{\otimes N}\le2$.
On $A^c$ the two processes agree at time $s$. By the entropy
inequality and \eqref{ent:total-modified} we get
\[
 \E[\ind_{A^c}\psi(Z_N(s))]
 \le\int\psi_+\,\mathrm{d}Q_{N,h}(s)
 \le H(Q_{N,h}(s)\mid m_s^{\otimes N})+\log2\le C_\varepsilon N^\varepsilon.
\]
On $A$, suppose that $p=\Pp(A)>0$. Since $W>0$ almost surely, we
can write $\psi(Z_N(s))=\log(1/W)+\log(W e^{\psi(Z_N(s))})$.
Both terms are integrable under $\Pp(\,\cdot\mid A)$. To apply
Jensen's inequality to the second term, we use \eqref{app:dominated}
and $M\le(N+1)m_s$ to obtain
\begin{align*}
 \E[\ind_A W e^{\psi(Z_N(s))}]
 \le\E[W e^{\psi(Z_N(s))}]
 \le\int e^\psi M^{\otimes N}\,\mathrm{d}Z_N
 \le(N+1)^N\int e^\psi\,\mathrm{d}m_s^{\otimes N}\le(N+1)^N.
\end{align*}
Combining this bound with \eqref{app:cost}, we find
\begin{align*}
 \E[\ind_A\psi(Z_N(s))]
 &\le\E[\ind_A\log(1/W)]
+p\log\!\left(\frac{\E[\ind_A W e^{\psi(Z_N(s))}]}{p}\right)\\
 &\le C(Np+\sqrt{Np})+Np\log(N+1)+p\log(1/p)\\
 &\le C\big(1+Np\log(eN)\big).
\end{align*}
This bound also holds for $p=0$. Adding the contributions of $A$
and $A^c$ and taking the supremum over the normalized tests gives
\[
 H(P_N(s)\mid m_s^{\otimes N})\le C_\varepsilon N^\varepsilon+C(1+Np\log(eN)).
\]
To justify this last step without assuming finite entropy, note that
\eqref{app:dominated}, $W>0$ and $m_s>0$ imply $P_N(s)\ll m_s^{\otimes N}$.
Put $w=\mathrm{d}P_N(s)/\mathrm{d}m_s^{\otimes N}$ and
$\psi_j=(-j)\vee(\log w\wedge j)$, with $\log0=-\infty$.
Use the test $\psi_j-\log\int e^{\psi_j}\,\mathrm{d}m_s^{\otimes N}$.
Since $e^{\psi_j}\le1+w$ and $e^{\psi_j}\to w$, the normalizing
logarithm tends to zero. Fatou's lemma applied to
$w\psi_j+1/e\ge0$ gives the stated entropy bound.

At fixed $N,s$ we let $h\downarrow0$. By \eqref{ent:bad-coupling}
we have $\limsup_{h\downarrow0}p\le C_\gamma N^{-\beta}$, with
$\beta>\gamma=1-\varepsilon$. Hence
$N^{1-\beta}\log(eN)\le C_\varepsilon N^\varepsilon$.
At $s=0$ we use $g_0\le(1+1/N)m_0$. For $N=1$ the free evolution
preserves $M$, so $P_{1,1}(s)\le\|g_0/M\|_\infty M
\le2\|g_0/M\|_\infty m_s$. We conclude that
\begin{equation}\label{app:mixture}
 \sup_{s\ge0} H(P_N(s)\mid m_s^{\otimes N})\le C_\varepsilon N^\varepsilon.
\end{equation}

\medskip\noindent\emph{Step 2. Passage to the marginals.}
Let $\lambda$ be a probability measure with
$H(P_N(s)\mid\lambda^{\otimes N})<\infty$. For $1\le j<N$,
the chain rule, projection onto the last $j$ coordinates and
exchangeability give
\begin{align*}
 &H(P_{N,j+1}(s)\mid\lambda^{\otimes(j+1)})
-H(P_{N,j}(s)\mid\lambda^{\otimes j})\\
 &\quad=H(P_{N,j+1}(s)\mid P_{N,j}(s)\otimes\lambda)\\
 &\quad\ge H(P_{N,j}(s)\mid P_{N,j-1}(s)\otimes\lambda)\\
 &\quad=H(P_{N,j}(s)\mid\lambda^{\otimes j})
-H(P_{N,j-1}(s)\mid\lambda^{\otimes(j-1)}),
\end{align*}
where $P_{N,0}(s)=\lambda^{\otimes0}$ is the unit mass on a singleton.
The projection in this inequality forgets the first coordinate and
preserves the last one, which carries the reference factor $\lambda$.
By exchangeability the remaining $j-1$ coordinates have law
$P_{N,j-1}(s)$. Thus the entropy increments form a nondecreasing
sequence. The average of its first $k$ terms is no larger than the
average of all $N$ terms, yielding
\begin{equation}\label{app:subadd}
 H(P_{N,k}(s)\mid\lambda^{\otimes k})
 \le\frac{k}{N}H(P_N(s)\mid\lambda^{\otimes N}).
\end{equation}
By \eqref{ent:product-chain} and \eqref{app:mixture}, we have
\[
 H(P_N(s)\mid P_{N,1}(s)^{\otimes N})
 \le H(P_N(s)\mid m_s^{\otimes N})\le C_\varepsilon N^\varepsilon.
\]
For $N\ge2$ take $\lambda=P_{N,1}(s)$ in the increment inequality.
The first increment vanishes, which gives the case $k=1$.
For $2\le k\le N$, the average of increments $2$ through $k$ is at
most the average of increments $2$ through $N$. Hence
\begin{equation}\label{app:correlation-subadd}
 \begin{aligned}
 H(P_{N,k}(s)\mid P_{N,1}(s)^{\otimes k})
 &\le\frac{k-1}{N-1}H(P_N(s)\mid P_{N,1}(s)^{\otimes N})\\
 &\le C_\varepsilon(k-1)N^{-1+\varepsilon},\qquad 1\le k\le N,
 \end{aligned}
\end{equation}
where we used $N/(N-1)\le2$. For $N=1$ the intrinsic entropy is zero.
By the invariance of relative entropy under \eqref{cc:change},
\eqref{app:correlation-subadd} gives \eqref{main:entropy-correlations}.

\medskip\noindent\emph{Step 3. Change of reference measure.}
It remains to prove \eqref{main:entropy-limit}. We compare $g_s$
to the free evolution and use this comparison to estimate
$\log(m_s/g_s)$ under the original particle law. The short-time
factor $t^{-3}$ comes from the order-$s^3$ position covariance of the
free process. Let $\bar g_s$ solve the free equation
$\partial_s\bar g_s=\mathcal L_0^*\bar g_s$ with $\bar g_0=g_0$.
For $s>0$ and a real $\psi\in C_c^\infty(\R^6)$, let $v_r$ solve
$(\partial_r+\mathcal L_0)v_r=0$ with $v_s=\psi$.
For $I(r)=\int v_r^2g_r$, we deduce from \eqref{cc:rescaled-pde} that
\begin{align*}
 I'(r)
 &=\int g_r\big(2\sigma|\nabla_u v_r|^2+
2a(r)v_r E_{g_r}\cdot\nabla_u v_r\big)\\
 &\ge-\frac{a(r)^2\|E_{g_r}\|_\infty^2}{2\sigma}I(r).
\end{align*}
We justify the integrations by parts as in
Section~\ref{subsec:auxiliary-densities}. By \eqref{cc:field-budget}
we obtain
\[
 \left|\int\psi\bar g_s\right|^2=\left|\int v_0g_0\right|^2
 \le I(0)\le e^{Q_E/(2\sigma)}\int\psi^2g_s.
\]
By density, $\psi\mapsto\int\psi\bar g_s$ extends to a bounded
linear functional on $L^2(g_s\,\mathrm{d}z)$. Its Riesz representative
$b_s$ satisfies $\int b_s^2g_s\le e^{Q_E/(2\sigma)}$. Testing against
$C_c^\infty(\R^6)$ identifies the measures
$\bar g_s\,\mathrm{d}z=b_sg_s\,\mathrm{d}z$. Thus $\bar g_s\ll g_s$
and $\int\bar g_s^2/g_s\le e^{Q_E/(2\sigma)}$.

For the covariance $\mathsf Q_s$ in
Section~\ref{subsec:similarity-semigroup}, let
$\mathsf J_s=\operatorname{diag}(s^{-3/2}I_3,s^{-1/2}I_3)$.
Since the two blocks of $e^{r\mathsf B}\mathsf D$ are
$rI_3+O(r^2)$ and $I_3+O(r)$ as $r\downarrow0$, we have
\[
 \mathsf J_s\mathsf Q_s\mathsf J_s\longrightarrow
 2\sigma\begin{pmatrix}1/3&1/2\\1/2&1\end{pmatrix}\otimes I_3
 \qquad(s\downarrow0).
\]
The limit is positive definite. For sufficiently small $s>0$ this
gives $\mathsf Q_s\ge c\mathsf J_s^{-2}
=c\operatorname{diag}(s^3 I_3,sI_3)$. Since $\mathsf Q_s$ increases
in the positive semidefinite order and is bounded above by $\Sigma$,
we obtain $c(s\wedge1)^3 I_6\le\mathsf Q_s\le\Sigma$ for all $s>0$.
Since $e^{s\mathsf B}$ is uniformly bounded and $g_0$ has compact
support, the Gaussian transition kernel \eqref{op:free-kernel} gives
\[
 \bar g_s(z)\ge c\exp\!\left(-\frac{C(1+|z|^2)}{(s\wedge1)^3}\right).
\]
Since $\bar g_s$ is strictly positive and $\bar g_s\ll g_s$, we
have $g_s>0$ almost everywhere. We take
$\alpha=c_*(s\wedge1)^3$ with $0<c_*<1/2$ sufficiently small.
By H\"older's inequality we obtain
\[
 \int M(M/g_s)^\alpha
 \le\left(\int\bar g_s^2/g_s\right)^\alpha
 \left(\int (M^{1+\alpha}\bar g_s^{-2\alpha})^{1/(1-\alpha)}\right)^{1-\alpha}
 \le C.
\]
Indeed, the free Gaussian lower bound and the definition of $M$ give
\[
 (M^{1+\alpha}\bar g_s^{-2\alpha})^{1/(1-\alpha)}
 \le C\exp\left(-\frac{c(1+\alpha)|z|^2}{1-\alpha}
    +\frac{C\alpha(1+|z|^2)}{(1-\alpha)(s\wedge1)^3}\right).
\]
Since $\alpha/(s\wedge1)^3=c_*$ and $\alpha<1/2$, taking $c_*$
sufficiently small makes the exponent at most $C-c'|z|^2$ uniformly in
$s$. This proves the required integrability. By H\"older's inequality,
$\int g_s^{1-\alpha}m_s^\alpha\le1$. Combining this with \eqref{ent:m}
and $(1+x)^\alpha\le1+x^\alpha$ for $x\ge0$ gives
\begin{align*}
 \int m_s(m_s/g_s)^\alpha
 &=\frac{N}{N+1}\int g_s^{1-\alpha}m_s^\alpha
    +\frac1{N+1}\int M(m_s/g_s)^\alpha\\
 &\le \frac{N}{N+1}+\frac1{N+1}\int M
    \left(1+\frac{(M/g_s)^\alpha}{(N+1)^\alpha}\right)\\
 &\le1+\frac{C}{N+1}.
\end{align*}
Hence for $L=\sum_{i=1}^N\log(m_s/g_s)(z_i)$ we get
\[
 \int e^{\alpha L}\,\mathrm{d}m_s^{\otimes N}
 =\left(\int m_s(m_s/g_s)^\alpha\right)^N\le e^C.
\]
Since $L\ge-N\log(1+1/N)\ge-1$, the entropy inequality applied to
$\alpha(L\wedge j)$ gives
\[
 \alpha\int (L\wedge j)\,\mathrm{d}P_N(s)
 \le H(P_N(s)\mid m_s^{\otimes N})+C.
\]
By monotone convergence after adding one to $L\wedge j$, we have
$L\in L^1(P_N(s))$ and the same bound with $L$ in place of $L\wedge j$.
The Radon--Nikodym chain rule now gives
\begin{align*}
 H(P_N(s)\mid g_s^{\otimes N})
 &=H(P_N(s)\mid m_s^{\otimes N})+\int L\,\mathrm{d}P_N(s)\\
 &\le (1+\alpha^{-1})H(P_N(s)\mid m_s^{\otimes N})+C/\alpha\\
 &\le C_\varepsilon(1+t^{-3})N^\varepsilon,
\end{align*}
where we used \eqref{app:mixture} and $(s\wedge1)^{-3}\le C(1+t^{-3})$.
Applying \eqref{app:subadd} with $\lambda=g_s$ and returning to the
original variables gives \eqref{main:entropy-limit}.
\end{proof}

\Needspace{7\baselineskip}
\section*{Declarations}
This work was supported in part by the National Natural
Science Foundation of China under Grant No.~12371180.\par
We declare that we have no competing financial or non-financial interests.\par
No datasets were generated or analyzed
in the course of this study.\par

\textbf{Declaration of generative AI use.}
We formulated the research problem and objectives, developed the main
ideas and proof strategy, and determined the structure of the paper.
We used generative AI to help work out details of the proofs, draft the
manuscript, identify and correct errors, and standardize the notation.
We take full responsibility for the content of the paper.

\Needspace{9\baselineskip}
\phantomsection

\end{document}